\documentclass[reqno, 11pt]{amsart}
\usepackage[T1]{fontenc}
\usepackage{lmodern,amsmath,amssymb,amsthm,mathtools,mathrsfs,microtype,xcolor,xurl,enumerate}
\usepackage{needspace}
\usepackage[normalem]{ulem}

\usepackage[margin=1.05in]{geometry}
\usepackage[colorlinks=true,linkcolor=blue,citecolor=blue,urlcolor=blue]{hyperref}
\numberwithin{equation}{section}
\newtheorem{theorem}{Theorem}[section]
\newtheorem{proposition}[theorem]{Proposition}
\newtheorem{lemma}[theorem]{Lemma}

\newtheorem{remark}[theorem]{Remark}

\newcommand{\T}{\mathbb T}
\newcommand{\HH}{\mathscr H}
\newcommand{\SN}{S_{\mathrm N}}
\newcommand{\OO}{\mathcal O}
\newcommand{\TT}{\mathcal T}

\newcommand{\JJ}{\mathcal J}
\newcommand{\tr}{\operatorname{tr}}

\newcommand{\ip}[2]{\langle #1,#2\rangle}

\newcommand{\Argm}{\operatorname{Arg}_{-}}
\newcommand{\ph}{\varphi}

\title[Strict Neumann P\'olya inequality]{Strict Neumann P\'olya Inequality for Simply Connected Planar Lipschitz Domains}
\date{\today}

\author{Quanyu Tang}
\thanks{Q. Tang is partially supported by National Key Research and Development Program of China 2023YFA1010201.}
\address{School of Mathematical Sciences\\
University of Science and Technology of China\\
Hefei 230026, P.R. China}
\email{tangquanyu@mail.ustc.edu.cn}

\author{Zuoqin Wang}
\thanks{Z. Wang is partially supported by the National Natural Science Foundation of China (Grant No. 12571064).}
\address{School of Mathematical Sciences\\
University of Science and Technology of China\\
Hefei 230026, P.R. China}
\email{wangzuoq@ustc.edu.cn}

\begin{document}

\begin{abstract}
We prove the strict Neumann P\'olya inequality $|\Omega|\mu_j(\Omega)<4\pi j$ for every $j\ge1$ on every bounded simply connected Lipschitz planar domain $\Omega$. Our proof introduces a one-sided phase-counting method that combines an exact energy-variation determinant identity, an antiholomorphic characterization of the observation kernel and a  Fredholm--Cayley control of resonances, and yields a positive remainder that survives under Lipschitz approximation.
\end{abstract}
\maketitle

\section{Introduction}

Let $\Omega\subset\mathbb R^2$ be a bounded Lipschitz
domain. The nonnegative Neumann Laplacian
$A_N=-\Delta_\Omega^N$ is the self-adjoint operator
associated with the quadratic form
\[
q_\Omega[u]=\int_\Omega|\nabla u|^2,
\qquad u\in H^1(\Omega).
\]
For a Lipschitz domain the embedding $H^1(\Omega)\hookrightarrow
L^2(\Omega)$ is compact, and the Neumann spectrum, with multiplicities,
may be written as
\[
0=\mu_0(\Omega)<\mu_1(\Omega)\le\mu_2(\Omega)\le\cdots.
\]
For the Neumann problem we use the strict counting function
\[
N_N^{<}(E)=\#\{j\ge0:\mu_j(\Omega)<E\}.
\]
Thus, at a positive eigenvalue $E=\mu$, the full multiplicity of $\mu$ is excluded from $N_N^{<}(E)$.

This paper  proves the Neumann counterpart of our strict Dirichlet result   \cite{TangWangDirichlet2026}; together, the two results give the
strict two-sided P\'olya counting inequality for bounded simply
connected planar Lipschitz domains. For related results, see  \cite{FilonovTiling, Filonov, FLPS, FLPS26, HeJiangLinWang26, HeWang26, HeWang26+, Kellner, Kroger, Li26, Polya54, Polya61}. We refer to  
\cite[Introduction]{TangWangDirichlet2026} for the history of the conjecture and the broader literature.

Our main result is the following strict Neumann inequality for simply connected planar domains.
\begin{theorem}
	\label{n:thm:main}
	Let $\Omega\subset\mathbb R^2$ be a bounded simply connected
	Lipschitz domain.  Then
	\begin{equation}\label{n:eq:main}
		|\Omega|\mu_j(\Omega)<4\pi j\qquad(j\ge1).
	\end{equation}
	Equivalently,
	\begin{equation}\label{n:eq:polya}
		N_N^{<}(E)>\frac{|\Omega|E}{4\pi}\qquad(E>0).
	\end{equation}
\end{theorem}

The result was announced in the Dirichlet paper 
\cite[Remark~1.3]{TangWangDirichlet2026}. 
The two proofs share the Herglotz realization and the abstract
Cayley correspondence, but the mechanisms controlling the spectral
phases are substantially different.
Our Neumann proof rests on four main ingredients.

\medskip
\noindent\emph{(i) An exact area law from energy variation.}
We first work with a smooth Jordan domain and construct a unitary
boundary-jet transport adapted to Neumann data
(Section~\ref{n:sec:transport}).
Unlike the Dirichlet transport, the Neumann weighted
shift $S_{\mathrm N}$ has the indefinite commutator
$[S_{\mathrm N}^*,S_{\mathrm N}]=2P_0-P_1$.  
Thus the positive radial-generator argument used in the
Dirichlet case is unavailable.
Instead, we differentiate the unitary transport with respect
to the energy to obtain an exact trace identity. Proposition~\ref{n:prop:energy} establishes the Fredholm determinant identity 
\begin{equation}\label{n:eq:intro-det}
	\det\nolimits_F U_E
	=\exp\!\left(\frac{iE|\Omega|}{2}\right).
\end{equation} 
The identity \eqref{n:eq:intro-det} determines the sum of the eigenphases (with a continuous choice of phase), without requiring each individual eigenphase to vary monotonically with the energy.

\medskip
\noindent\emph{(ii) An exact characterization of the observation kernel.}
The variation-of-constants formula connects the unitary transport
to the Neumann boundary problem through a boundary observation map
$\mathcal O_E$, which maps an initial transport vector to the zeroth
component of its homogeneous evolution along the boundary, and the
factorization
\[
\mathcal A_E
=-\mathcal O_E\mathcal K_E\mathcal O_E^*,
\qquad
\mathcal K_E
=i(I+U_E^*)(I-U_E^*)^{-1},
\]
valid on Herglotz normal data at nonresonant energies.
These relations follow from
Lemma~\ref{n:lem:volterra-identities} and
Lemma~\ref{n:lem:Cauchy}.
A major difficulty is that $\mathcal O_E^*$ has an
infinite-dimensional kernel, so the boundary form does not
 control all Cayley directions directly.
To overcome this obstruction,
Lemma~\ref{n:lem:transmutation} constructs an antiholomorphic
Vekua-type transmutation using single-valued primitives
on the simply connected domain, while
Lemma~\ref{n:lem:exact-kernel} identifies the kernel exactly as 
\[
\ker\mathcal O_E^*
=\{\mathcal J_Eh:
h\in\mathscr A^1,\ h(0)=0\}.
\]
This characterization identifies precisely the invisible
normal-data directions and makes it possible to remove them
in the subsequent analysis.

\medskip
\noindent\emph{(iii) A corrected boundary form and one-sided Cayley control.}
Cutting the closed boundary at a base point introduces an artificial
endpoint jump in the Volterra operator. Section~\ref{sec:neumann-fredholm}
constructs a finite-rank correction that cancels this jump and removes
the one-dimensional cut direction. Lemma~\ref{n:lem:principal}
identifies the principal Fourier part of the corrected boundary form
as $4\Pi_+$, gives the rank-$m$ pole at a Neumann eigenvalue of
multiplicity $m$, and establishes the regularity of the compact
remainders. Lemma~\ref{n:lem:cut} then proves the compact extension
and exact kernel identity for the projected observation, the injectivity
of $\mathcal J_E$, and the annihilation identity for the corrected
boundary form.

In Section~\ref{sec:fredholm-cayley} we construct the Fredholm coordinate chart and a fixed complementary subspace $Z\subset\mathcal H_+$ of codimension $m$, on which the rank-$m$ resonant pole vanishes. The injectivity of the reduced observation on $Z$, established in Lemma~\ref{n:lem:injective-reduced}, combines with the compact-ellipticity lemma of Arendt--ter Elst--Kennedy--Sauter \cite[Lemma~4.12]{ArendtTerElstKennedySauter2014} to yield Proposition~\ref{n:prop:rank-bound}: for all nonresonant energies sufficiently close to a resonance of multiplicity $m$, the Cayley transform $\mathcal K_E$ has at most $m$ eigenvalues above a fixed positive threshold, counted with multiplicity. This one-sided spectral bound provides the key input for the subsequent phase-counting argument.

\medskip
\noindent\emph{(iv) Quantitative phase counting and Lipschitz stability.}
Proposition~\ref{n:prop:abstract-count} develops an abstract
phase-counting principle combining the determinant identity,
the one-sided Cayley estimates, and the initial value
of an integer-valued negative-argument phase index. 
The remaining low-energy input is established in
Lemma~\ref{n:lem:initial}, using a Schur-complement argument
and the positive Fourier-block estimate of
Lemma~\ref{n:lem:positive-small}.
 These estimates show that the initial phase index equals one. 
Applying the abstract principle gives, for smooth domains,
the quantitative counting inequality
\begin{equation}\label{n:eq:intro-quantitative}
	N_N^{<}(E)\ge
	\frac{|\Omega|E}{4\pi}
	+\frac{\|U_E-I\|}{2\pi}.
\end{equation} 
Finally, we extend the result to bounded simply connected
Lipschitz domains through topology-preserving smooth approximation
and min--max convergence of Neumann eigenvalues.
Lemma~\ref{n:lem:curve-continuity} establishes
operator-norm continuity of the monodromy under this approximation,
while Lemma~\ref{n:lem:lipschitz-fixed} ensures that the limiting
monodromy is not the identity. 
Consequently, the eigenvalue-level remainder survives the limit:
\[
4\pi j-|\Omega|\mu_j(\Omega)
\ge 2\|U_\gamma(\mu_j(\Omega))-I\|>0,
\qquad j\ge1.
\]

\medskip
The paper is organized as follows. Section~\ref{sec:abs_counting}
establishes the abstract phase-counting principle, while
Sections~\ref{n:sec:transport}--\ref{n:sec:kernel-block}
develop the unitary transport, determinant identity, and exact
observation-kernel characterization. Section~\ref{sec:neumann-fredholm}
constructs the corrected boundary form and establishes its principal
Fourier structure; Section~\ref{sec:fredholm-cayley} carries out the
Fredholm reduction and proves the one-sided Cayley estimates.
Sections~\ref{sec:neumann-count} and~\ref{n:sec:lipschitz}
complete the phase-counting argument and the passage to Lipschitz domains.

Throughout, Hilbert-space inner products are linear
in the first variable and conjugate-linear in the
second. For a bounded self-adjoint operator $B$, write
\[
n_-(B):=
\dim\operatorname{ran}\mathbf1_{(-\infty,0)}(B),
\]
where the dimension is allowed to be infinite.
We write $\mathcal S_1$
and $\mathcal S_2$ for the trace-class and Hilbert--Schmidt spaces. 
Let $\nu$ be the outward unit normal and write
$\partial_\nu u=\nabla u\cdot\nu$. For a boundary parametrization
$\gamma$, we denote the boundary value and parametrized normal datum
of $u$ by
\[
h=u\circ\gamma,\qquad
g(\theta)=|\gamma'(\theta)|\partial_\nu u(\gamma(\theta)),
\]
so that $g(\theta)\,d\theta=\partial_\nu u\,ds$. 
We denote by $\gamma_D:H^1(\Omega)\longrightarrow
H^{1/2}(\partial\Omega)$ 
the Dirichlet trace operator, so that
$\gamma_Du=u|_{\partial\Omega}$. Similarly we denote by $\gamma_N$   the weak Neumann trace. 
Whenever boundary functions are regarded as functions
on $\mathbb T$, we use their pullbacks under the
boundary parametrization $\gamma$; in particular,
the parametrized boundary value is
$(\gamma_Du)\circ\gamma$. 
For $X=H^{-1/2}(\mathbb T)$ and $X^*=H^{1/2}(\mathbb T)$, we use
the duality pairing $\langle\cdot,\cdot\rangle_{X,X^*}$,
linear in the $X$ variable and conjugate-linear in the $X^*$ variable;
for smooth functions it is normalized by
$\langle g,h\rangle_{X,X^*}
=\int_0^{2\pi}g(\theta)\overline{h(\theta)}\,d\theta$.

\subsection*{Lean formalization}

A Lean~4 formalization of the main theorem is available in the Palomar Registry as entry  
\href{https://palomar-registry.org/entry?id=PALOMAR-2026-10-09-000007&version=1}
{PALOMAR-2026-10-09-000007}.

\subsection*{Statement on AI usage}

The authors acknowledge the use of AI tools for
exploratory discussions and language refinement
during the preparation of this work. ChatGPT assisted
in developing certain technical arguments in the
proof of the main theorem. Harmonic's Aristotle
and OpenAI's Codex assisted with the Lean~4
formalizations of the main theorem of this paper.
The authors have reviewed and revised all
AI-assisted material and take full responsibility
for all mathematical statements, proofs, and
conclusions in this paper.

\section{An abstract counting principle}
\label{sec:abs_counting}

We first prove an abstract phase-counting criterion. It combines the determinant identity, local phase bounds, and the initial phase index to give the quantitative counting inequality. 
The conceptual background for the criterion is the theory of spectral flow and its relation to winding numbers; see
\cite{PhillipsSpectralFlow,WahlWinding}.

For a trace-class operator $T$, the Fredholm determinant of $I+T$
is defined by
\[
\det\nolimits_F(I+T)
=\prod_j\bigl(1+\lambda_j(T)\bigr),
\]
where the nonzero eigenvalues $\lambda_j(T)$ are counted with
algebraic multiplicity.  
We refer to \cite{Simon} for the standard properties of the
Fredholm determinant used below.

\begin{proposition}\label{n:prop:abstract-count}
Let $\mathscr H$ be an infinite-dimensional separable Hilbert space,
let $a>0$, and let $\mathcal R\subset(0,\infty)$ be a discrete set,
finite in bounded intervals, with an assigned positive integer
$m(\mu)$ for every $\mu\in\mathcal R$.
Suppose $U:[0,\infty)\to\mathcal U(\mathscr H)$ satisfies the following
conditions:
\begin{enumerate}[(1)]
\item $U(0)=I$, the function $E\mapsto U(E)-I$
is continuous in $\mathcal S_1$, and
$\det_F U(E)=e^{iaE}$.

\item For every $E_0\in(0,+\infty)\setminus\mathcal R$,
\begin{enumerate}
\item $\ker(U(E_0)-I)=\{0\}$.
\item there exist an interval
$\mathcal J\subset(0,\infty)\setminus\mathcal R$ containing $E_0$
and a constant $A=A(E_0)$ such that
\[
K_E\leq AI,\qquad E\in\mathcal J,
\]
where $K_E=i(I+U(E)^*)(I-U(E)^*)^{-1}$ is the self-adjoint
Cayley transform of $U(E)$.
\end{enumerate}

\item For every  $\mu\in\mathcal R$, there are constants $B=B(\mu)$ and
$\varepsilon=\varepsilon(\mu)>0$ such that, for $0<|E-\mu|<\varepsilon$,
\[
\operatorname{rank}\mathbf1_{(B,\infty)}(K_E)\leq m(\mu).
\]

\item For all $E\in(0,+\infty)\setminus\mathcal R$ sufficiently small, we have
\[
\Phi_-(E):= \sum_{z\in\sigma_p(U(E))\setminus\{1\}}\Argm(z)=aE-2\pi,
\]
where the eigenvalues are counted with multiplicity and
$\Argm(e^{i\theta})=\theta-2\pi$ for $0<\theta<2\pi$.
\end{enumerate}
Then, setting $\mathfrak n(E)=1+\sum_{0<\mu<E}m(\mu)$, one has 
\begin{equation}\label{n:eq:abstract-count}
\mathfrak n(E)\geq\frac{aE}{2\pi}
+\frac{\|U(E)-I\|_{\mathcal S_1}}{2\pi},\qquad E>0.
\end{equation}
\end{proposition}
 \begin{proof} 
 		Fix $E_0\notin \mathcal R$. Let $\mathcal J$ and $A$ be as in  (2)(b).  
 	Choose	$0<\eta<\pi$ sufficiently small that
 		\[
 		\cot(\eta/2)>A,\qquad
 		e^{i\eta}\notin\sigma(U(E_0)).
 		\]
 		Since $U(E_0)$ is normal,
 		\[
 		\bigl\|(e^{i\eta}-U(E_0))^{-1}\bigr\|
 		=
 		\operatorname{dist}
 		\bigl(e^{i\eta},\sigma(U(E_0))\bigr)^{-1}>0.
 		\]
 		The $\mathcal S_1$-continuity in (1) implies
 		operator-norm continuity of $U(E)$. Hence, by the
 		Neumann series criterion, $e^{i\eta}-U(E)$ remains
 		invertible for $E$ in a sufficiently small neighborhood
 		of $E_0$.  Consequently, the point $e^{i\eta}$ remains in the resolvent set of $U(E)$ for $E$   sufficiently close to $E_0$. 
 		Thus the logarithm branch $\ell_\eta$ with argument
 		in $(\eta-2\pi,\eta)$ and normalized by $\ell_\eta(1)=0$ is well-defined throughout that neighborhood. Moreover, 
 		since $\ell_\eta'(1)=1$, the function
 		\[
 		F_\eta(z)=\frac{\ell_\eta(z)}{z-1},
 		\qquad F_\eta(1)=1,
 		\]
 		extends holomorphically across $1$. By the holomorphic
 		functional calculus,
 		\[
 		\ell_\eta(U(E))
 		=(U(E)-I)F_\eta(U(E)).
 		\] 		
 		Since $U(E)-I$ is trace class and $F_\eta(U(E))$ is bounded, the operator $\ell_\eta(U(E))$ is trace class.  Moreover, the
 		$\mathcal S_1$-continuity of $U(E)-I$, together with
 		the operator-norm continuity of $F_\eta(U(E))$ on
 		the common spectral neighborhood, implies that
 		$E\mapsto\ell_\eta(U(E))$ is continuous in
 		$\mathcal S_1$.
 		
 		By construction, $
 		e^{\ell_\eta(U(E))}=U(E)$. 
 		The Fredholm determinant identity therefore gives
 		\[
 		\exp\bigl(\operatorname{tr}\ell_\eta(U(E))\bigr)
 		=\det\nolimits_F U(E)=e^{iaE}.
 		\]
 		Consequently,
 		\[
 		J_\eta(E):=
 		\frac{aE-(1/i)\operatorname{tr}\ell_\eta(U(E))}
 		{2\pi}\in\mathbb Z.
 		\]
 		Since $J_\eta(E)$ is continuous, it is constant
 		on the connected neighborhood under
 		consideration.
 		
 		We next identify this integer with the phase index. For this purpose we first establish the absolute convergence of the phase sum $\Phi_-(E)$.  
        By (2)(a), the Cayley transform $K_E$
 		is self-adjoint for $E\notin\mathcal R$. Moreover, since $(K_E-i)^{-1}={(U(E)-I)}/{2i}$ 
 		is compact, $K_E$ has compact resolvent. Note that any eigenvalue $e^{i\theta}$ of $U(E)$, $0<\theta<2\pi$, corresponds to the eigenvalue $\lambda=\cot(\theta/2)$ 
 		of $K_E$. By (2)(b), the local upper bound
 		$K_E\leq AI$ and the choice $\cot(\eta/2)>A$, one has  		
 		\[ 
 		\sigma_p(U(E))\cap
 		\{e^{i\theta}:0<\theta\le\eta\}
 		=\varnothing. 
 		\]
	    for all $E$ in a sufficiently small neighborhood of $E_0$.  		
 		On the remaining arc $\eta\leq\theta<2\pi$,
 		there exists $C_\eta<\infty$ such that
 		\[
 		|\operatorname{Arg}_-(e^{i\theta})|
 		=2\pi-\theta
 		\leq C_\eta|e^{i\theta}-1|.
 		\]
 		Since $U(E)-I$ is normal and trace class,  
 		\[
 		\begin{aligned}
 			\sum_{z\in\sigma_p(U(E))\setminus\{1\}}
 			|\operatorname{Arg}_-(z)|
 			\leq C_\eta
 			\sum_{z\in\sigma_p(U(E))\setminus\{1\}}|z-1| 
 			=C_\eta\|U(E)-I\|_{\mathcal S_1}<\infty.
 		\end{aligned}
 		\]
 		Thus $\Phi_-(E)$ converges absolutely.
 		
 		On the other hand, the chosen logarithm branch $\ell_\eta$ agrees with $i\operatorname{Arg}_-$ on the spectrum, since
 		the arc $0<\theta<\eta$ contains no eigenvalues.
 		Therefore
 		\[
 		\frac1i\operatorname{tr}\ell_\eta(U(E))
 		=\Phi_-(E),
 		\]
 		and we may define 
 		\[
 		M(E):=\frac{aE-\Phi_-(E)}{2\pi}
 		=J_\eta(E)\in\mathbb Z.
 		\]
 		In particular, $M$ is locally constant on
 		$(0,\infty)\setminus\mathcal R$. 
 		
 		Note that for 
         $z=e^{i\theta}$, $0<\theta<2\pi$, we have
 		\[
 		-\operatorname{Arg}_-(z)
 		=2\pi-\theta
 		\geq 2\sin\bigl((2\pi-\theta)/2\bigr)
 		=|z-1|.
 		\]
 		Summing over the eigenvalues of $U(E)$ yields  
 		\[
 		-\Phi_-(E)
 		\geq
 		\sum_{z\in\sigma_p(U(E))\setminus\{1\}}|z-1|
 		=\|U(E)-I\|_{\mathcal S_1}.
 		\]
 		Thus we obtain a phase lower bound 
 		\begin{equation}\label{n:eq:abstract-phase-lower}
 			M(E)\geq
 			\frac{aE}{2\pi}
 			+\frac{\|U(E)-I\|_{\mathcal S_1}}{2\pi}.
 		\end{equation}
 		
 		Next we control  the jumps at each  $\mu \in\mathcal R$. Choose $B$ and  $\varepsilon>0$ as in (3). 
 		Shrinking $\varepsilon$ if necessary, we may assume
 		that $(\mu-\varepsilon,\mu+\varepsilon)$ contains
 		no other point of $\mathcal R$.  		
 		Since $U(\mu)-I$ is compact, we may choose
 		$0<\eta<\pi$ sufficiently small that
 		\[
 		\cot(\eta/2)>B,\qquad
 		e^{i\eta}\notin\sigma(U(\mu)).
 		\]
 		By the same local logarithm argument as above,
 		a single branch $\ell_\eta$ can be used throughout
 		a sufficiently small neighborhood of $\mu$.
 		The corresponding integer $J_\eta(E)$ is continuous
 		and hence constant on this neighborhood; denote its
 		value by $J_\eta$.
 		
 		For $E\in(\mu-\varepsilon,\mu+\varepsilon)
 		\setminus\{\mu\}$, the logarithm branch $\ell_\eta$
 		agrees with $i\operatorname{Arg}_-$ on the arc
 		$\eta<\arg z<2\pi$, whereas on the arc
 		$0<\arg z<\eta$ it differs from
 		$i\operatorname{Arg}_-$ by $2\pi i$.
 		Consequently,
 		\[
 		\frac1i\operatorname{tr}\ell_\eta(U(E))
 		=\Phi_-(E)+2\pi n_{(0,\eta)}(U(E)),
 		\]
 		where $n_{(0,\eta)}(U(E))$ counts eigenvalues,
 		with multiplicity, whose arguments lie in $(0,\eta)$.
 		Thus 
 		\[
 		M(E)=J_\eta+n_{(0,\eta)}(U(E)).
 		\] 		
 		By the eigenvalue relation 
 		$\lambda=\cot(\theta/2)$ and the choice
 		$\cot(\eta/2)>B$, together with (3), we have
 		\[
 		\begin{aligned}
 			n_{(0,\eta)}(U(E))
 			 =\operatorname{rank}
 			\mathbf1_{(\cot(\eta/2),\infty)}(K_E) 
 			 \leq
 			\operatorname{rank}\mathbf1_{(B,\infty)}(K_E)
 			\leq m(\mu).
 		\end{aligned}
 		\]  
 		Since $J_\eta$ is constant throughout the neighborhood,
 		the one-sided limits of $M$ at $\mu$ exist and satisfy
 		\[
 		M(\mu+)-M(\mu-)\leq m(\mu).
 		\]
 		
 		Now we are ready to prove the desired inequality. 
 		By (4), $M(E)=1$ for all sufficiently small
 		$E \not\in \mathcal R$. Since $\mathcal R$ is finite in bounded
 		intervals and $M$ is constant on each interval
 		between consecutive points of $\mathcal R$,
 		we may sum the preceding jump bounds to give, for every
 		$E\in(0,\infty)\setminus\mathcal R$,  
 		\[
 		\begin{aligned}
 			M(E)
 			 =1+\sum_{\substack{\mu\in\mathcal R\\0<\mu<E}}
 			\bigl(M(\mu+)-M(\mu-)\bigr) \leq 1+\sum_{0<\mu<E}m(\mu)
 			=\mathfrak n(E).
 		\end{aligned}
 		\]
 		Combining this with \eqref{n:eq:abstract-phase-lower},
 		we obtain the desired estimate \eqref{n:eq:abstract-count} for 
        all $E\notin\mathcal R$. 
 		Finally, for $E=\mu\in\mathcal R$, choose
 		$E_j\uparrow\mu$ with $E_j\notin\mathcal R$.
 		By local finiteness of $\mathcal R$ and the strict
 		endpoint convention in the definition of
 		$\mathfrak n$, we have $\mathfrak n(E_j)=\mathfrak n(\mu)$
 		for all sufficiently large $j$. Passing to the limit
 		in the estimate for $E_j$ and using the
 		$\mathcal S_1$-continuity of $U(E)-I$, we obtain \eqref{n:eq:abstract-count} for 
 		all $E\in\mathcal R$. 
 \end{proof}

\begin{remark}\label{n:rem:four-inputs}
	For the Neumann eigenvalue counting problem considered in this paper,
	Proposition~\ref{n:prop:energy} verifies (1).
	The absence of fixed vectors at nonresonant
	energies in (2) follows from
	Lemma~\ref{n:lem:Cauchy}(2), while
	Proposition~\ref{n:prop:rank-bound}
	establishes the local Cayley upper bound
	in (2) and the resonance rank bound in (3).
	Finally, Lemma~\ref{n:lem:initial}
	verifies (4).
\end{remark}

\section{Boundary derivatives and unitary Neumann transport}\label{n:sec:transport}

We first assume that $\Omega$ is a bounded smooth simply connected Jordan domain. All boundary differentiations in this section are classical, with the Helmholtz solutions assumed smooth up to $\partial\Omega$. The passage
to bounded Lipschitz domains is treated in Section~\ref{n:sec:lipschitz}.

\subsection{The normalized boundary derivative equations}
Choose a positively oriented smooth regular parametrization
$\gamma:[0,2\pi]\to\partial\Omega$. By translating we may assume  $\gamma(0)=0$.
As in \cite{TangWangDirichlet2026} we use   $\partial=(\partial_x-i\partial_y)/2$
and $\bar\partial=(\partial_x+i\partial_y)/2$,
so that $-\Delta=-4\partial\bar\partial$.

Fix $k>0$. For any solution $u$ of the Helmholtz
equation $-\Delta u=k^2u$ on $\Omega$, put
$h=u\circ\gamma$ and let $g$ be its parametrized
normal datum as defined above.
Since the outward unit normal is $-i\gamma'/|\gamma'|$, direct
tangential and normal differentiation gives
\begin{equation*}
	h'=\gamma'\partial u+\overline{\gamma'}\bar\partial u,
	\qquad
	g=-i\gamma'\partial u+i\overline{\gamma'}\bar\partial u.
\end{equation*}
Here and below, the derivatives $\partial u$ and $\bar\partial u$
on the right-hand sides are evaluated at $z=\gamma(\theta)$; the prime
on $h$ denotes differentiation with respect to $\theta$. Eliminating $\bar\partial u$ gives
\begin{equation}\label{n:eq:uprime-neumann}
	h'=2\gamma'\partial u-ig.
\end{equation}
The boundary jet for the Neumann problem that we need consists of  the normalized derivatives
\begin{equation*}
f_0=u/\sqrt2,\qquad f_n=(2i/k)^n\partial^n u \quad(n\ge1).
\end{equation*}

Note that a Dirichlet derivative sequence begins with a derivative, whereas the Neumann sequence begins with the boundary value itself.
In the differential equations below, we use the
same notation $f_n$ for the boundary restrictions
$f_n\circ\gamma$. In particular, 
\[
f_n'(\theta)
=\frac{d}{d\theta}
\big(f_n(\gamma(\theta))\big).
\]
Using \eqref{n:eq:uprime-neumann}, we obtain
\begin{equation}\label{n:eq:first-row}
	f_0'=h'/\sqrt{2} = \sqrt 2 \gamma' \partial u - \frac i{\sqrt2}g=-\frac{ik}{2}(\sqrt 2\gamma'f_1)-\frac i{\sqrt2}g.
\end{equation}
Similarly, using the fact   $\bar\partial\partial^{n+1} u=-(k^2/4)\partial^{n}u$ for $n\ge 0$ we get
\begin{align}\label{n:eq:higher-rows}
	f_1' =-\frac{ik}{2}(\gamma'f_2+\sqrt2\,\overline{\gamma'}f_0), \qquad \quad
	f_n' =-\frac{ik}{2}(\gamma'f_{n+1}+\overline{\gamma'}f_{n-1})
	\quad(n\ge2).
\end{align}
The differential equations \eqref{n:eq:first-row} and
\eqref{n:eq:higher-rows} form the basis of our boundary transport
formulation: they encode the Helmholtz equation and the Neumann
boundary data as a first-order system, which will be realized
as a unitary evolution on $\ell^2(\mathbb N_0)$.

For Neumann eigenfunctions the forcing $g$ vanishes. However, we still retain the forcing term in the transport equation, because the Herglotz waves used below generally have nonzero boundary flux, and this flux is needed when we compare their Cauchy data.

\subsection{Herglotz waves and the sequence space}
Following the Herglotz-wave construction in the
Dirichlet paper~\cite[Section~2.2]{TangWangDirichlet2026},
we realize the Neumann boundary jet as an
$\ell^2$-valued function. The difference lies in the
zeroth component: the Neumann jet includes the
boundary value $u_a/\sqrt2$, while its higher
components are the normalized $\partial$-derivatives.
Accordingly, Parseval's identity gives the uniform
$\ell^2$ estimate below, with a weight $1/2$ on the
zeroth Fourier mode. 

For
$a\in L^2(\T,d\phi/(2\pi))$ set
\begin{equation}\label{n:eq:herglotz}
 u_a(z)=\int_0^{2\pi}a(\phi)
 e^{-ik\operatorname{Re}(ze^{-i\phi})}\frac{d\phi}{2\pi}.
\end{equation}
Each $u_a$ solves $(-\Delta-k^2)u_a=0$.  To distinguish from the boundary jets for a general Helmholtz solution, we write
\[
 y_0(z)=\frac{u_a(z)}{\sqrt2},\qquad
 y_n(z)=\left(\frac{2i}{k}\right)^n\partial^n u_a(z),\quad n\ge1.
\]
As in \cite[Equation~(2.5)]{TangWangDirichlet2026}, consider the
Fourier coefficients of the function $a(\phi)
e^{-ik\operatorname{Re}(ze^{-i\phi})}$,
\[
 b_n(z)=\int_0^{2\pi}a(\phi)
       e^{-ik\operatorname{Re}(ze^{-i\phi})}e^{-in\phi}
       \frac{d\phi}{2\pi},\qquad n\in\mathbb Z.
\]
Then $y_0=b_0/\sqrt2$
and $y_n=b_n$ for $n\ge1$.
Parseval's identity therefore gives, 
uniformly in $z$,
\[
 \sum_{n\ge0}|y_n(z)|^2
 =\tfrac12|b_0(z)|^2+\sum_{n\ge1}|b_n(z)|^2
 \le \sum_{n\in\mathbb Z}|b_n(z)|^2
 =\|a\|_{L^2}^2.
\]
In particular,
\[
y(z) = (y_0(z), y_1(z), \cdots )  \in \HH:=\ell^2(\mathbb N_0).
\]

Conversely every $v=(v_0,v_1,\ldots)\in\HH$ occurs as the initial
sequence of a Herglotz wave after choosing Fourier coefficients\begin{equation}\label{n:eq:initial-surjectivity}
	a_0=\sqrt2v_0,\qquad
	a_n=v_n\quad(n\ge1),\qquad
	a_n=0\quad(n<0).
\end{equation}
Because $\gamma(0)=0$, the initial vector of the Herglotz jet is
precisely the sequence at the origin. This surjectivity will be used
to identify the full Cayley domain and to test all transport initial
vectors against Cauchy data.

\subsection{The weighted shift and the unitary propagator}
For clarity, in this subsection we write $y_n(\theta):=y_n(\gamma(\theta))$ and
$y(\theta):=(y_n(\theta))_{n\ge0}$ for the boundary jet.
For a Herglotz wave, the preceding Parseval estimate
shows that the boundary jet $y(\theta)$ belongs to
$\HH=\ell^2(\mathbb N_0)$. Moreover, differentiating
the plane-wave factor with respect to $\theta$ and
applying Parseval's identity again yields
\[
\|y'(\theta)\|_{\HH}
\le k|\gamma'(\theta)|\|a\|_{L^2(\mathbb T)}.
\]
Thus $y\in C^1([0,2\pi];\HH)$,
and the componentwise differential equations
define an ODE in $\HH$.

In view of \eqref{n:eq:first-row}--\eqref{n:eq:higher-rows}, define \begin{equation*}
 \SN e_0=\sqrt2e_1,\qquad \SN e_n=e_{n+1}\quad(n\ge1),
\end{equation*}
where $(e_n)_{n\ge0}$ is the standard orthonormal basis of $\ell^2(\mathbb N_0)$. Then for $y=(y_0, y_1, y_2, \cdots)$ we have
\[
\SN y = (0, \sqrt 2 y_0,  y_1, y_2, \cdots), \quad \SN^*y = (\sqrt 2 y_1, y_2, y_3, \cdots).
\]
In particular $(\SN^*y)_0=\sqrt2y_1$ and
$(\SN y)_1=\sqrt2y_0$.

As a result, setting $E=k^2>0$, we are led to study
\begin{equation}\label{n:eq:transport}
C_\theta=-\frac{ik}{2}(\gamma'\SN^*+\overline{\gamma'}\SN)
\end{equation}
and the propagator
\begin{equation}\label{n:eq:propagator}
 W_E'=C_\theta W_E,\quad W_E(0)=I.
\end{equation}

Since $S_{\mathrm N}$ is bounded and $C_\theta^*=-C_\theta$,
the operator-valued initial-value problem \eqref{n:eq:propagator} has a unique unitary solution $W_E(\theta)$. 
It propagates an initial
vector $v\in\HH$ according to
$y(\theta)=W_E(\theta)v$ for the homogeneous boundary
transport equation $y'=C_\theta y$. Set
\[V_E=W_E(2\pi)\quad \text{ and } \quad  U_E=V_E^*.\]
A direct computation gives the commutator of the Neumann weighted shift: 
\begin{equation}\label{n:eq:commutator}
 D_2=[\SN^*,\SN]=2P_0-P_1,
 \qquad \tr D_2=1,
\end{equation}
where $P_n$ is the orthogonal projection onto $\mathbb C e_n$.

\section{The determinant area identity and the Neumann boundary map}\label{n:sec:area-boundary}
\subsection{Energy differentiation and the area identity}

Now keep the domain fixed and vary $E$. We extend the propagator to $E=0$
by setting $W_0(\theta)=I$, so that
$V_0=U_0=I$.

We first establish the energy derivative of the weighted-shift evolution. The resulting trace identity replaces the sign-definite generator used in the Dirichlet case and yields the oriented boundary-area integral.

\begin{proposition}\label{n:prop:energy}
	The following statements hold.
	\begin{enumerate}[(1)]
		\item[(1)] Let
		$b(\theta)=\operatorname{Im}(\overline{\gamma(\theta)}\gamma'(\theta))$.
		Then for $E>0$,
		\begin{equation}\label{n:eq:energy-curvature}
			V_E^*\partial_E V_E=-iQ_E,\qquad
			Q_E:=\frac14\int_0^{2\pi}
			b(\theta)W_E(\theta)^*D_2W_E(\theta)\,d\theta.
		\end{equation}
		
		\item[(2)] The map $E\mapsto U_E-I$ is continuously differentiable in
		trace norm for $E\ge0$, with a right derivative at $E=0$.  		
		\item[(3)] Let $L_E=-iU_E^*\partial_EU_E$, using the right derivative
		at $E=0$. Then $L_0=\frac{|\Omega|}{2}D_2$ and
		$\tr L_E=\frac{|\Omega|}{2}$ for $E>0$. Moreover,
		\begin{equation}\label{n:eq:energy-det}
			\det\nolimits_F U_E=\exp\!\left(iE|\Omega|/2\right)
			\qquad(E\ge0).
		\end{equation}
	\end{enumerate}
\end{proposition}

\begin{proof}
(1) 
Write $\gamma(\theta)=x(\theta)+iy(\theta)$ and set
\[
G_x=-\frac i2(S_{\mathrm N}^*+S_{\mathrm N}),
\qquad
G_y=\frac12(S_{\mathrm N}^*-S_{\mathrm N}).
\]
Then the transport coefficient becomes
\[\begin{aligned}
	C_\theta =-\frac{ik}{2}\left[
	x_\theta(S_{\mathrm N}^*+S_{\mathrm N})
	+iy_\theta(S_{\mathrm N}^*-S_{\mathrm N})
	\right] =\sqrt E\left(x_\theta G_x+y_\theta G_y\right).
\end{aligned}
\]
By \eqref{n:eq:commutator}, $[G_x,G_y]=iD_2/2$.
Set
$\mathcal C_E=(xG_x+yG_y)/(2\sqrt E)$.
Using $\partial_\theta W_E=C_\theta W_E$ and
$\partial_\theta W_E^*=-W_E^*C_\theta$,
the product rule, together with the commutation of
$\partial_\theta$ and $\partial_E$, gives 
\[
\partial_\theta(W_E^*\partial_EW_E-W_E^*\mathcal C_EW_E)
=W_E^*(\partial_EC_\theta-\partial_\theta\mathcal C_E
+[C_\theta,\mathcal C_E])W_E.
\]

The auxiliary operator $\mathcal C_E$ is chosen so that the derivative terms $\partial_E C_\theta$ and $\partial_\theta\mathcal C_E$ cancel, leaving only the  finite rank commutator
\[
[C_\theta,\mathcal C_E]
=\tfrac12(x_\theta y-y_\theta x)[G_x,G_y]
=-\frac i4\operatorname{Im}(\overline\gamma\gamma')D_2
=-ibD_2/4.
\]
The normalization $\gamma(0)=\gamma(2\pi)=0$ gives 
$\mathcal C_E(0)=\mathcal C_E(2\pi)=0$.
Moreover, $W_E(0)=I$ for every $E$, so
$\partial_E W_E(0)=0$.
Integrating the preceding identity over $[0,2\pi]$
and recalling that $V_E=W_E(2\pi)$, we obtain
\[
V_E^*\partial_E V_E
=-\frac{i}{4}\int_0^{2\pi}
b(\theta)W_E(\theta)^*D_2W_E(\theta)\,d\theta,
\]
which proves \eqref{n:eq:energy-curvature}.

(2) 
As a consequence, $V_EQ_E=i\partial_E V_E$ and, writing
$L_E=-iU_E^*\partial_EU_E$, we have $L_E=V_EQ_EV_E^*$.
Since $D_2=2P_0-P_1$ is finite rank and
$W_E(\theta)$ is unitary, the integral defining
$Q_E$ converges in trace norm. In particular,
$L_E$ is trace class. 
Put
\[
B_\theta=x_\theta G_x+y_\theta G_y,
\qquad
M=\int_0^{2\pi}\|B_\theta\|\,d\theta<\infty.
\]
The Picard series
\[
\begin{aligned}
	W_E(\theta)=I
	+\int_0^\theta C_{s_1}\,ds_1 +\int_{0<s_2<s_1<\theta}
	C_{s_1}C_{s_2}\,ds_2ds_1+\cdots
\end{aligned}
\]
for the transport equation
converges in operator norm. The $n$-th term is
bounded, uniformly for $0\le\theta\le2\pi$, by $
\frac{(\sqrt E M)^n}{n!}$. Consequently,
\[
\sup_{0\le\theta\le2\pi}
\|W_E(\theta)-I\|
\le e^{\sqrt E M}-1=O(\sqrt E).
\]
Hence $U_E=W_E(2\pi)^*\to I$ in
operator norm.

By unitary invariance of the trace norm,
\[
\|Q_E\|_{\mathcal S_1}
\le\frac14\|D_2\|_{\mathcal S_1}
\int_0^{2\pi}|b(\theta)|\,d\theta.
\]
Moreover,
\[
\begin{aligned}
	\|Q_E-Q_0\|_{\mathcal S_1}
	\le\frac12\|D_2\|_{\mathcal S_1}
	\int_0^{2\pi}|b(\theta)|\,d\theta \cdot
	\sup_\theta\|W_E(\theta)-I\|
	=O(\sqrt E),
\end{aligned}
\]
where
\[
Q_0=\frac14\int_0^{2\pi}b(\theta)D_2\,d\theta
=\frac{|\Omega|}{2}D_2.
\]
Thus $Q_E\to Q_0$ in trace norm.

Since $V_E=W_E(2\pi)\to I$ in operator norm,
\[
L_E=V_EQ_EV_E^*
\longrightarrow Q_0
\quad\text{in }\mathcal S_1.
\]
We therefore set
\[
L_0=Q_0=\frac{|\Omega|}{2}D_2.
\]

For $0<a<E$, the identity
$\partial_EU_E=iU_EL_E$ gives
\[
U_E-U_a=\int_a^E iU_tL_t\,dt.
\]
Furthermore,
\[
\|U_tL_t-L_0\|_{\mathcal S_1}
\le
\|L_t-L_0\|_{\mathcal S_1}
+\|U_t-I\|\|L_0\|_{\mathcal S_1}
\longrightarrow0.
\]
Thus the integrand extends continuously to
$t=0$ in trace norm. Letting $a\downarrow0$,
we obtain
\[
U_E-I=\int_0^E iU_tL_t\,dt
\quad\text{in }\mathcal S_1.
\]
In particular,
\[
\frac{U_E-I}{E}\longrightarrow iL_0
\quad\text{in }\mathcal S_1.
\]
This establishes the one-sided $C^1$ regularity at $E=0$.

(3) 
 By unitary invariance of the trace,
 \[
 \begin{aligned}
 	\tr L_E =\tr Q_E =\frac14\int_0^{2\pi} b(\theta)
 	\tr\bigl(W_E(\theta)^*D_2W_E(\theta)\bigr)
 	\,d\theta =\frac14 \int_0^{2\pi} b(\theta)\,d\theta
 	=\frac{|\Omega|}{2}.
 \end{aligned}
 \]
 Here we used $\tr D_2=1$,
 $b(\theta)=\operatorname{Im}(\overline{\gamma}\gamma')
 =x(\theta)y'(\theta)-y(\theta)x'(\theta)$,
 and Green's formula. The expression for $L_0$ was obtained in (2).
 
 Finally, let $d(E)=\det_F U_E$.
 The Fredholm determinant differentiation formula
 gives
 \[
 d'(E)
 =d(E)\tr(U_E^{-1}\partial_EU_E)
 =i\tr(L_E)d(E)
 =\frac{i|\Omega|}{2}d(E).
 \]
 Since $U_0=I$, we have $d(0)=1$. Solving this
 scalar differential equation yields \eqref{n:eq:energy-det}.
\end{proof}

 In the Dirichlet paper~\cite[Sections~3 and~6]{TangWangDirichlet2026}, the area identity controls the total phase accumulated along the radial path. Here, the determinant identity \eqref{n:eq:energy-det} gives the corresponding exact total-phase formula along the energy path, modulo $2\pi$. 
To recover the  
actual phase count, one must also control the corresponding
integer branch index. This is achieved by the one-sided Cayley
estimate in Proposition~\ref{n:prop:rank-bound}, which bounds
the contribution of a resonance of multiplicity $m$ by $m$.

\subsection{Boundary observations and Cauchy data}
 \label{n:subsec:boundary-observations}

Recall  the boundary transport equation
\[
y'(\theta)=C_\theta y(\theta)
-\frac{i}{\sqrt2}g(\theta)e_0.
\]
Writing $v=y(0)$, the variation-of-constants
formula gives
\begin{equation}\label{eq:variation-of-constantsform}
y(\theta)=W_E(\theta)v
-\frac{i}{\sqrt2}\int_0^\theta
W_E(\theta)W_E(s)^*e_0\,g(s)\,ds.
\end{equation}
Taking the zeroth component of \eqref{eq:variation-of-constantsform} and using
$y_0=h/\sqrt2$, we obtain
\[
\begin{aligned}
	\frac{h(\theta)}{\sqrt2}
	=\ip{W_E(\theta)v}{e_0}
	-\frac{i}{\sqrt2}\int_0^\theta
	\ip{W_E(\theta)W_E(s)^*e_0}{e_0}
	g(s)\,ds.
\end{aligned}
\]
Thus, if we define  the operator $\OO_E:\ell^2(\mathbb N_0)\to L^2(0,2\pi)$ by
\[
(\OO_Ev)(\theta)
=\ip{W_E(\theta)v}{e_0},
\]
and define  the operator $\TT_E:L^2(0,2\pi)\to L^2(0,2\pi)$ by
\begin{align*}
	(\TT_Eg)(\theta)
	 =\int_0^\theta
	\ip{W_E(\theta)W_E(s)^*e_0}{e_0}
	g(s)\,ds,
\end{align*}
then we obtain
\[
h=\sqrt2\,\OO_Ev-i\TT_Eg.
\]
At this stage both  operators are initially defined on the  
interval $[0,2\pi]$, and their outputs are not required to be periodic. Periodicity is restored in Section~\ref{sec:neumann-fredholm}.

We next establish two useful operator identities:
\begin{lemma}\label{n:lem:volterra-identities}
	The operators $\OO_E$ and $\TT_E$ satisfy
	\begin{equation}\label{n:eq:volterra-identities}
		\begin{aligned}
			\OO_E^*g =\int_0^{2\pi}W_E(s)^*e_0g(s)\,ds,\qquad
			\TT_E+\TT_E^*=\OO_E\OO_E^*.
		\end{aligned}
	\end{equation}
	In particular, $\OO_E$ and $\TT_E$ are bounded.
\end{lemma}

\begin{proof}
For $v\in\ell^2(\mathbb N_0)$ and $g\in L^2(0,2\pi)$,
	we have, by the linear-first adjoint identity,
	\[
	\begin{aligned}
		\langle\mathcal O_Ev,g\rangle_{L^2}
		 =\int_0^{2\pi}(\mathcal O_Ev)(s)\overline{g(s)}\,ds =\left\langle v,
		\int_0^{2\pi}g(s)W_E(s)^*e_0\,ds\right\rangle_{\HH}.
	\end{aligned}
	\]
	This proves the formula for $\mathcal O_E^*$.

	Next, put
	\[
	K_E(\theta,s)
	=\ip{W_E(\theta)W_E(s)^*e_0}{e_0}.
	\]
	Since $W_E$ is unitary,
	\[
	K_E(\theta,s)=\overline{K_E(s,\theta)},
	\qquad |K_E(\theta,s)|\le1.
	\]
	The kernels of $\TT_E$ and $\TT_E^*$ are
	respectively
	\[
	\mathbf 1_{\{s<\theta\}}K_E(\theta,s),
	\qquad
	\mathbf 1_{\{s>\theta\}}K_E(\theta,s).
	\]
	Their sum agrees almost everywhere with
	$K_E(\theta,s)$, which is the kernel of
	$\OO_E\OO_E^*$. This proves the second identity in
\eqref{n:eq:volterra-identities}.
    The bound $|K_E| \le 1$ also gives the boundedness of $\TT_E$  on $L^2(0, 2\pi)$. 
\end{proof}

For the Herglotz wave $u_a$ of \eqref{n:eq:herglotz},
set $h_a=u_a\circ\gamma$ and
$g_a=|\gamma'|\partial_\nu u_a\circ\gamma$.
By the Hilbert-space realization in
Section~\ref{n:sec:transport}, its normalized
derivative sequence satisfies
\begin{equation}\label{n:eq:driven}
	y'=C_\theta y-\frac{i}{\sqrt2}g_ae_0,
	\qquad
	h_a'=-ig_a-ik\gamma'y_1.
\end{equation}
Applying the variation-of-constants formula
\eqref{eq:variation-of-constantsform} to the first
equation in \eqref{n:eq:driven}, and taking the
zeroth component using $h_a=\sqrt2y_0$, we obtain
\begin{equation}\label{n:eq:trace-driven}
	h_a=\sqrt2\OO_Ev-i\TT_Eg_a.
\end{equation}

Since $\gamma(0)=\gamma(2\pi)=0$ and $u_a$
is a globally defined smooth solution, every
component of its derivative sequence has matching
endpoint values. Thus $y(2\pi)=y(0)=v$.
Evaluating the variation-of-constants formula
at $\theta=2\pi$ and recalling that
$V_E=W_E(2\pi)$, we obtain
\[
(I-V_E)v=-\frac{i}{\sqrt2}V_E\OO_E^*g_a.
\]
Equivalently,
\begin{equation}\label{n:eq:endpoint}
	\OO_E^*g_a=\sqrt2\,i(V_E^*-I)v.
\end{equation}

Moreover, every $v\in\HH$ occurs as the initial
derivative sequence of a Herglotz wave. Indeed,
if $v=(v_0,v_1,\ldots)$, choose the Fourier
coefficients of $a$ as in \eqref{n:eq:initial-surjectivity}. 
These coefficients belong to $\ell^2(\mathbb Z)$
and hence determine an $L^2(\mathbb T)$ density.
The Fourier representation of the Herglotz wave
then gives $y(0)=v$.

For a Herglotz wave $u_a$, let
$g_a=|\gamma'|\partial_\nu u_a\circ\gamma$ be its
parametrized normal datum, and set
\[
\mathcal G_E=\{g_a:a\in L^2(\mathbb S^1)\}\subset X,
\qquad
\mathcal G_E^\circ=
\left\{q\in X^*:
\langle g_a,q\rangle_{X,X^*}=0
\text{ for every }a\in L^2(\mathbb S^1)
\right\}.
\]
Here a function on $\mathbb T$ is identified with the
corresponding function on $\partial\Omega$ through $\gamma$.

Let $\mathcal E_E(\Omega)=\{u\in H^1(\Omega):(-\Delta-E)u=0\}$. Since $\Omega$ is a bounded smooth Jordan domain, its exterior is connected. After translating an interior point to the origin (which only multiplies the Herglotz density by a unit-modulus function) and, if necessary, reversing the direction variable, the hypotheses of Colton--Sleeman \cite[Theorem~2.3]{ColtonSleeman2001} are satisfied. Hence  Herglotz waves are dense in $\mathcal E_E(\Omega)$ in the $H^1(\Omega)$ norm. On the other hand, the weak Neumann trace is continuous from $\mathcal E_E(\Omega)$ to $X=H^{-1/2}(\mathbb T)$: by Green's formula its norm is bounded by $C(\|u\|_{H^1}+\|\Delta u\|_{L^2})$, hence by $C_E\|u\|_{H^1}$ on $\mathcal E_E(\Omega)$. Thus the corresponding parametrized normal data are dense in the range of the Neumann trace map. By the Fredholm alternative for the Neumann problem \cite[Theorem~4.10]{McLean}, this range is  the   space
\begin{equation}\label{n:eq:herglotz-density}
	\overline{\mathcal G_E}^{\,X}=\begin{cases}X,&E\notin\sigma(A_N),\\X_\mu,&E=\mu\in\sigma(A_N),\end{cases}  
\end{equation}
where for a Neumann eigenvalue $\mu$ of multiplicity $m$,  if we choose an orthonormal basis $\phi_1,\ldots,\phi_m$ of its eigenspace and put $h_j=\phi_j\circ\gamma$, then $X_\mu$ is the space 
\[	X_\mu:=\left\{g\in X:\langle g,h_j\rangle_{X,X^*}=0,\quad 1\le j\le m\right\}.\] 

The boundary values $h_1,\ldots,h_m$ are linearly independent: a Neumann eigenfunction with zero Dirichlet boundary value has zero Cauchy data and hence vanishes. Consequently, $\mathcal G_E^\circ=\{0\}$ off the Neumann spectrum and $\mathcal G_\mu^\circ=\operatorname{span}\{h_1,\ldots,h_m\}$ at $E=\mu$.

Next lemma records the Cauchy-data reconstruction and fixed-vector estimate needed below. In the proof we need some standard facts for the single- and double-layer potentials that we recall first. 
Let $J_0$ and $Y_0$ denote the Bessel functions of order
zero of the first and second kinds, and let
\[
H_0^{(1)}(t)=J_0(t)+iY_0(t)
\]
be the Hankel function of order zero and first kind. Set
\[
\Phi_k(x-y)=\frac{i}{4}H_0^{(1)}(k|x-y|).
\]
The Bessel equation shows that $\Phi_k(x-y)$ solves the
Helmholtz equation away from $y$. Moreover, its logarithmic
singularity
\[
\Phi_k(x-y)=-\frac{1}{2\pi}\log|x-y|+O(1)
\quad\text{as }x\to y
\]
gives the distributional identity
$(-\Delta_x-k^2)\Phi_k(x-y)=\delta_y$. Thus $\Phi_k$ is the
outgoing fundamental solution of $-\Delta-k^2$ in $\mathbb R^2$.

For a sufficiently regular boundary function $q$, define the
single- and double-layer potentials by
\[
(Sq)(x)=\int_{\partial\Omega}\Phi_k(x-y)q(y)\,ds_y,
\]
and
\[
(Hq)(x)=\int_{\partial\Omega}
\partial_{\nu_y}\Phi_k(x-y)q(y)\,ds_y,
\qquad x\notin\partial\Omega,
\]
where $\nu_y$ is the outward unit normal at $y$. For $x$ away
from $\partial\Omega$, differentiation under the integral shows
that both potentials solve
\[
(-\Delta-k^2)Sq=0,
\qquad
(-\Delta-k^2)Hq=0.
\]
Moreover, the Hankel asymptotics
\begin{equation}\label{eq:large-arg_asymp}
H_0^{(1)}(t)
=\sqrt{\frac2{\pi t}}e^{i(t-\pi/4)}(1+O(t^{-1}))
\qquad(t\to+\infty)
\end{equation}
imply that both potentials satisfy the Sommerfeld radiation
condition
\[
\lim_{r\to\infty}\sqrt r\,(\partial_r w-ikw)=0.
\]

For a function $w$ defined on both sides of $\partial\Omega$,
write $w_-$ and $w_+$ for its boundary limits as $x$ approaches
the boundary from inside and outside $\Omega$, respectively. We
use the same notation for normal derivatives, always with the
outward normal of $\Omega$. For
$\rho\in H^{-1/2}(\partial\Omega)$ and
$h\in H^{1/2}(\partial\Omega)$, the standard mapping properties
and jump relations for layer potentials (see
\cite[Theorem~6.11]{McLean}) give
\begin{align}
(S\rho)_--(S\rho)_+&=0
&&\text{in }H^{1/2}(\partial\Omega),\notag\\
\partial_\nu(S\rho)_--\partial_\nu(S\rho)_+&=\rho
&&\text{in }H^{-1/2}(\partial\Omega),
\label{n:eq:single-jumps}\\
(Hh)_--(Hh)_+&=-h
&&\text{in }H^{1/2}(\partial\Omega),\notag\\
\partial_\nu(Hh)_--\partial_\nu(Hh)_+&=0
&&\text{in }H^{-1/2}(\partial\Omega).
\label{n:eq:double-jumps}
\end{align}

\begin{lemma}
	\label{n:lem:Cauchy}
	Fix $E=k^2>0$. Let $
	h_a=u_a\circ\gamma$, 
	$g_a=|\gamma'|\,\partial_\nu u_a\circ\gamma$ 
	be the boundary value and parametrized Neumann datum
	of the Herglotz wave $u_a$.
	\begin{enumerate}[(1)]
		\item[(1)] If $h\in H^1(\mathbb T)$ and
		$g\in L^2(\mathbb T)$ satisfy
		\begin{equation}\label{n:eq:Cauchy-test}
			\langle h_a,g\rangle_{L^2}
			-\langle g_a,h\rangle_{L^2}=0
			\qquad\text{for every }a\in L^2(\mathbb S^1),
		\end{equation}
		then there exists a unique solution
		$u\in H^{3/2}(\Omega)$ of $
		-\Delta u=Eu$ in $\Omega$ such that
		\[
		u\circ\gamma=h,\qquad
		|\gamma'|\,\partial_\nu u\circ\gamma=g.
		\]
		
		\item[(2)] The observation operator $\mathcal O_E$
		is injective, and
		\begin{equation}\label{n:eq:fixed}
			\dim\ker(V_E-I)
			\le
			\dim\ker(-\Delta_\Omega^N-E).
		\end{equation}
	\end{enumerate}
\end{lemma}

\begin{proof}
	
	(1)
	Suppose that $h\in H^1(\mathbb T)$ and
	$g\in L^2(\mathbb T)$ satisfy
	\eqref{n:eq:Cauchy-test}. Define $\rho$ on
	$\partial\Omega$ by
	\[
	\rho(\gamma(\theta))
	=\frac{g(\theta)}{|\gamma'(\theta)|}.
	\]
	Then $\rho\in L^2(\partial\Omega)$ and
	$g(\theta)d\theta=\rho\,ds$. The assumed Cauchy-data 
	condition and the change of variables give
	\[
	\int_{\partial\Omega}
	\left(
	\overline\rho\,u_a
	-\overline h\,\partial_\nu u_a
	\right)ds=0
	\qquad\text{for every }a\in L^2(\mathbb S^1).
	\]
	Substituting the Herglotz representation, we obtain
	\[
	\int_{\mathbb S^1}a(\omega)F(\omega)
	\,d\sigma(\omega)=0
	\qquad\text{for every }a\in L^2(\mathbb S^1),
	\]
	where $d\sigma$ is the normalized arclength measure
on $\mathbb S^1$, and
	\[
	F(\omega)=
	\int_{\partial\Omega}
	\left(
	\overline\rho\,p_\omega
	-\overline h\,\partial_\nu p_\omega
	\right)ds,
	\qquad
	p_\omega(x)=e^{-ik\omega\cdot x}.
	\]
	Since $F$ is continuous, taking $a=\overline F$
	shows that $F=0$ on $\mathbb S^1$. Complex
	conjugation and the substitution $\omega\mapsto-\omega$
	therefore give
	\[
	\int_{\partial\Omega}
	\left(
	\rho\,p_\omega-h\,\partial_\nu p_\omega
	\right)ds=0
	\qquad(\omega\in\mathbb S^1).
	\]
    Using \eqref{eq:large-arg_asymp}, we obtain
    \[
    (S\rho-Hh)(r\omega)
    =\frac{e^{i\pi/4}}{\sqrt{8\pi k}}\frac{e^{ikr}}{\sqrt r}
    \int_{\partial\Omega}
    \bigl(\rho(y)e^{-ik\omega\cdot y}
    -h(y)\partial_{\nu_y}e^{-ik\omega\cdot y}\bigr)\,ds_y
    +O(r^{-3/2}),
    \]
    uniformly in $\omega\in\mathbb S^1$. The integral vanishes by
    the preceding identity. Hence
    $(S\rho-Hh)(r\omega)=O(r^{-3/2})$ uniformly in $\omega$, and
    \[
    \int_{|x|=r}|S\rho-Hh|^2\,ds=O(r^{-2})\longrightarrow0.
    \]
    Since $S\rho-Hh$ is an outgoing solution in the exterior,
    Rellich's uniqueness theorem \cite{CKBook} implies that
    $S\rho-Hh=0$ outside $\overline\Omega$. 
    Define $u=S\rho-Hh$ inside  $\Omega$. The jump relations
    \eqref{n:eq:single-jumps}--\eqref{n:eq:double-jumps}
    then give  the prescribed Dirichlet and Neumann traces
	\[
	u\circ\gamma=h,
	\qquad
	|\gamma'|\partial_\nu u\circ\gamma=g.
	\]
	The standard mapping properties of the layer potentials \cite[Theorem~6.11]{McLean} imply $u\in H^1(\Omega)$.  Since $u$ solves
	$(-\Delta-E)u=0$ and its Dirichlet boundary value belongs
	to $H^1(\mathbb T)$, elliptic boundary regularity gives
	$u\in H^{3/2}(\Omega)$. Uniqueness follows from uniqueness for the Cauchy problem with   zero Dirichlet and Neumann data.
	
	(2)
	We first prove that $\mathcal O_E$ is injective. Let
	\[
	f(\theta)=W_E(\theta)v
	=(f_0(\theta),f_1(\theta),\ldots).
	\]
	If $\mathcal O_Ev=0$ in $L^2(0,2\pi)$, then $f_0=0$
	identically, since $f_0$ is continuous. The first component
	of the homogeneous transport equation gives $
	0=f_0'=-\frac{ik}{\sqrt2}\gamma'f_1$ and thus $f_1=0$.
	The next component equation then gives $f_2=0$.
	Continuing inductively, all components vanish, so
	$v=f(0)=0$. Thus $\mathcal O_E$ is injective.
	
	Now suppose that $V_Ev=v$ and again put $f=W_Ev$.
	Then $f(2\pi)=f(0)$, so $f$ is periodic. For every
	Herglotz wave, its derivative sequence $y_a$ is also
	periodic, since each component is obtained by evaluating
	a derivative of the globally defined smooth function $u_a$
	at the closed curve $\gamma$. The transport equations are
	\[
	f'=C_\theta f,
	\qquad
	y_a'=C_\theta y_a-\frac{i}{\sqrt2}g_ae_0.
	\]
	Using $C_\theta^*=-C_\theta$ and the convention that
	inner products are linear in the first variable, we obtain
	\[
	\frac{d}{d\theta}\langle y_a,f\rangle_{\HH}
	=-\frac{i}{\sqrt2}g_a\overline{f_0}.
	\]
	Integration over one period gives
	\[
	\langle g_a,f_0\rangle_{X,X^*}
	=\int_0^{2\pi}g_a(\theta)\overline{f_0(\theta)}\,d\theta=0
	\qquad\text{for every }a.
	\]
    Since $f_0\in H^1(\mathbb T)\subset X^*$,
    we have $f_0\in\mathcal G_E^\circ$. The density statement
    \eqref{n:eq:herglotz-density} implies that $f_0=0$ if $E$ is
    nonresonant, while at $E=\mu$ it gives unique coefficients
    $c_1,\ldots,c_m$ such that $f_0=\sum_{j=1}^m c_jh_j$.
    In the latter case set $u_v=\sum_{j=1}^m c_j\phi_j$; in the
    nonresonant case set $u_v=0$. Then
    $u_v\in\ker(-\Delta_\Omega^N-E)$ and
    $u_v\circ\gamma=f_0=\mathcal O_Ev$.
    Thus we obtain a linear map
	\[
	\mathscr I:\ker(V_E-I)\longrightarrow
	\ker(-\Delta_\Omega^N-E),
	\qquad v\longmapsto u_v.
	\]
	It is injective: if $u_v=0$, its boundary value gives
	$\mathcal O_Ev=f_0=0$, and the injectivity of $\mathcal O_E$
	then implies $v=0$. Therefore $\dim\ker(V_E-I)
	\le\dim\ker(-\Delta_\Omega^N-E)$.
\end{proof}

\subsection{Cayley transform and Neumann boundary factorization}
\label{n:subsec:cayley-factorization}

Lemma~\ref{n:lem:Cauchy} supplies the
fixed-vector and density statements needed to
relate the monodromy to the Neumann boundary problem.
 We now apply the abstract Cayley-transform result in  \cite[Lemma~5.1]{TangWangDirichlet2026}.
If $V$ is unitary, $V-I$ is compact, and
$\ker(I-V)=\{0\}$, then
\[
\mathcal K(V)=i(I+V)(I-V)^{-1},
\qquad
\operatorname{Dom}\mathcal K(V)
=\operatorname{ran}(I-V),
\]
is self-adjoint with compact resolvent.
Here $(I-V)^{-1}$ is understood only as the
inverse from $\operatorname{ran}(I-V)$ to
$\mathscr H$.
Moreover, if $U=V^*$, then for $0<\theta<2\pi$, 
\[
Uv=e^{i\theta}v  \Longleftrightarrow 
\mathcal K(V)v
=\cot(\theta/2)v,
\]
with multiplicities preserved.  
In our setting, $V_E-I$ is trace class by
Proposition~\ref{n:prop:energy}. At a
Neumann-nonresonant energy, \eqref{n:eq:fixed}
gives
\[
\ker(I-V_E)=\{0\}.
\]
We may therefore apply the preceding result
and define
\[
\mathcal K_E=i(I+V_E)(I-V_E)^{-1},
\qquad
\operatorname{Dom}\mathcal K_E
=\operatorname{ran}(I-V_E).
\]
Thus $\mathcal K_E$ is self-adjoint with
compact resolvent.
 
To compare this operator with the boundary problem, we use the
Neumann-to-Dirichlet map
\[
\mathcal N(E):X\longrightarrow X^*
\]
that maps Neumann data to the
corresponding Dirichlet boundary values. More precisely, at a Neumann-nonresonant energy $E\notin\sigma(-\Delta_\Omega^N)$,   let $u_g\in H^1(\Omega)$
be the unique weak solution of
\[
(-\Delta-E)u_g=0\quad\text{in }\Omega,
\qquad
|\gamma'|\partial_\nu u_g\circ\gamma=g \in X,
\]
and set $\mathcal N(E)g=u_g\circ\gamma$.  

By continuity of the embeddings  $L^2(\mathbb T)\hookrightarrow X$  and $X^*\hookrightarrow L^2(\mathbb T)$, $\mathcal N(E)$ induces a bounded
operator on $L^2(\mathbb T)$. 
Moreover, Green's second identity shows that
this operator is self-adjoint. 
Since $\mathcal T_E$ is Hilbert--Schmidt,
the operator
\[
\mathcal A_E
=2\mathcal N(E)+i(\mathcal T_E-\mathcal T_E^*)
\]
is consequently a bounded self-adjoint
operator on $L^2(\mathbb T)$.

To connect $\mathcal A_E$ with $\mathcal K_E$, we first identify
the Cayley domain using Herglotz data. 
For every Herglotz wave, the endpoint identity
\eqref{n:eq:endpoint} gives
\[
\mathcal O_E^*g_a
=\sqrt2\,i(V_E^*-I)v.
\]
Since
\[
V_E^*-I=V_E^*(I-V_E)
=(I-V_E)V_E^*,
\]
and $V_E^*$ is invertible, we have
\[
\operatorname{ran}(V_E^*-I)
=\operatorname{ran}(I-V_E).
\]
Furthermore, by \eqref{n:eq:initial-surjectivity}, every $v\in\mathscr H$ is realized
by a Herglotz wave.
Consequently,
\begin{equation}\label{n:eq:range-K}
	\{\mathcal O_E^*g_a:
	a\in L^2(\mathbb T)\}
	=\operatorname{ran}(I-V_E)
	=\operatorname{Dom}\mathcal K_E.
\end{equation}
Thus every Herglotz datum $g_a$ produces an element $\mathcal O_E^*g_a$ of $\operatorname{Dom}\mathcal K_E$.  Since $V_E$ commutes with $I-V_E$,
the vector $V_E\mathcal O_E^*g_a$ also belongs
to this domain. We may therefore solve
\eqref{n:eq:endpoint} for $v$ to get 
\[
v=-\frac{i}{\sqrt2}
(I-V_E)^{-1}V_E\mathcal O_E^*g_a.
\]
Substituting this into
\eqref{n:eq:trace-driven}, and using
$\mathcal N(E)g_a=h_a$, gives
\[
2\mathcal N(E)g_a
=-2i\mathcal O_E(I-V_E)^{-1}
V_E\mathcal O_E^*g_a
-2i\mathcal T_Eg_a.
\]

On $\operatorname{Dom}\mathcal K_E$, the
Cayley transform satisfies
\[
\begin{aligned}
	i(I-V_E)^{-1}V_E =\frac i2\bigl((I+V_E)(I-V_E)^{-1}-I\bigr) =\frac12\mathcal K_E-\frac i2I.
\end{aligned}
\]
Hence
\[
\begin{aligned}
	2\mathcal N(E)g_a
	= -\mathcal O_E\mathcal K_E
	\mathcal O_E^*g_a +i\mathcal O_E\mathcal O_E^*g_a
	-2i\mathcal T_Eg_a.
\end{aligned}
\]
Using the Volterra identity $\mathcal T_E+\mathcal T_E^*
=\mathcal O_E\mathcal O_E^*$ 
we obtain
\[
2\mathcal N(E)g_a
=-\mathcal O_E\mathcal K_E
\mathcal O_E^*g_a
-i(\mathcal T_E-\mathcal T_E^*)g_a.
\]
Thus
\begin{equation}\label{n:eq:factor}
	\mathcal A_Eg_a
	=-\mathcal O_E\mathcal K_E\mathcal O_E^*g_a,
	\qquad
	\mathcal O_E^*g_a\in\operatorname{Dom}\mathcal K_E.
\end{equation}

\section{Characterization of the observation kernel}
\label{n:sec:kernel-block}

Let $\{\varphi_n\}_{n\in\mathbb Z}$ be the standard
Fourier basis of $L^2(\mathbb T)$, given by $
\varphi_n(\theta)=(2\pi)^{-1/2}e^{in\theta}$. 
Define 
\[
D\ph_n=n\ph_n,\qquad \Lambda\ph_n=(1+|n|)\ph_n,
\qquad \|g\|_{H^s}=\|\Lambda^s g\|_{L^2}.
\]
Write $\mathcal H_+$ and $\mathcal H_-$ for the positive
and negative Fourier modes, and
$\mathcal H_{\le0}=\mathcal H_+^\perp$.
Let $\Pi_+,\Pi_-$ be the corresponding orthogonal
projections, let $\Pi_0$ be the orthogonal projection
onto the constants, and set $\Pi_{\le0}=\Pi_-+\Pi_0$.
Set $D_+=D|_{\mathcal H_+}$ and define
\[
D^{-1}\varphi_0=|D|^{-1}\varphi_0=0.
\]
Consequently, antiholomorphic boundary values contain 
only Fourier frequencies $n\le0$ and, for mean-zero
such data, their harmonic normal derivative operator is $|D|$.

\subsection{Antiholomorphic transmutation and boundary normal traces}

Let $\mathbb D=\{z\in\mathbb C:|z|<1\}$ and choose a Riemann
map $F:\mathbb D\to\Omega$ with $F(1)=0$. We use conformal
boundary parametrization $\gamma(\theta)=F(e^{i\theta})$. The map
$F$ is a smooth diffeomorphism on the closures
and $F'$ has no boundary zero \cite{Pommerenke}.  This reparametrization does
not change $V_E$. For $s\ge1/2$, define
\[
\mathscr A^s
=\bigl\{h\in C^\infty(\Omega):\partial h=0,
\ (h\circ F)|_{\T}\in H^s(\T)\bigr\},
\qquad
\|h\|_{\mathscr A^s}
=\|(h\circ F)|_{\T}\|_{H^s(\T)}.
\]
The boundary trace is understood in the Sobolev sense. In conformal
coordinates, $h\circ F(w)=\sum_{k\ge0}a_k\bar w^k$; hence the trace map
identifies $\mathscr A^s$ with $H^s(\T)\cap\mathcal H_{\le0}$.

For $h\in\mathscr A^s$, we define
its antiholomorphic primitive $Jh$ by
\[
\bar\partial Jh=h,\qquad \partial Jh=0,
\qquad (Jh\circ\gamma)(0)=0.
\]
To see that these conditions have a solution, write
\[
q(w)=h(F(w))\overline{F'(w)}
=\sum_{k\ge0}b_k\bar w^k,
\qquad
P(w)=\sum_{k\ge0}\frac{b_k}{k+1}\bar w^{k+1}.
\]
Multiplication by $\overline{F'}$ preserves boundary $H^s$ regularity,
and division of the Fourier coefficients by $k+1$ gains one derivative.
Thus $P|_{\T}\in H^{s+1}(\T)$, and $P(1)$ is defined since
$s+1>1/2$. Set
\[
(Jh)(z)=P(F^{-1}(z))-P(1).
\]
The chain rule gives $\bar\partial Jh=h$ and $\partial Jh=0$,
while $F(1)=0$ gives $(Jh\circ\gamma)(0)=0$.
Any two solutions differ by a constant, so the normalization
also makes $Jh$ unique. In other words, $J$ is a primitive in the variable $\bar z$. Since
$(Jh\circ\gamma)(\theta)=P(e^{i\theta})-P(1)$,
the same Fourier estimate and Sobolev embedding give
\begin{equation}\label{n:eq:J-bound}
	\|Jh\circ\gamma\|_{H^{s+1}}
	\le C_s\|h\circ\gamma\|_{H^s}.
\end{equation}

Iterating $J$ gives a simple mixed-derivative identity. Since
\[
\bar\partial J^jh=J^{j-1}h,
\qquad \partial J^jh=0,
\]
we have, for every $j\ge1$,
\[
\bar\partial(z^jJ^jh)=z^jJ^{j-1}h,
\qquad
\partial\bar\partial(z^jJ^jh)
=jz^{j-1}J^{j-1}h.
\]
In particular,
\[
\partial\bar\partial(zJh)=h.
\]

With $J^0h=h$, we seek a solution of the Helmholtz
equation in the form
\[
u=\sum_{j=0}^\infty c_jz^jJ^jh.
\]
Formally differentiating term by term gives
\[
\partial\bar\partial u
=\sum_{j=0}^\infty
(j+1)c_{j+1}z^jJ^jh.
\]
Thus the equation $-\Delta u=Eu$, with
$-\Delta=-4\partial\bar\partial$, is satisfied
provided
\[
4(j+1)c_{j+1}=-Ec_j.
\]
Taking $c_0=1$ yields $c_j= {(-E/4)^j}/{j!}$. 
This motivates the definition
\begin{equation}\label{n:eq:Vekua}
	\mathcal V_Eh(z)
	=\sum_{j=0}^\infty
	\frac{(-E/4)^j}{j!}z^jJ^jh(z),
	\qquad
	\mathcal J_Eh
	=|\gamma'|(\partial_\nu\mathcal V_Eh)\circ\gamma.
\end{equation}
 
 This construction is a primitive-based,
 antiholomorphic version of Vekua's
 harmonic-to-Helmholtz transmutation
 \cite{Vekua}. Related Vekua operators and their
 Sobolev continuity on star-shaped Lipschitz
 domains have been studied in \cite{MHP}.
 Our construction, based on repeated
 antiholomorphic primitives, applies to general
 smooth simply connected planar domains.
 
	We first justify the convergence of the series in
	\eqref{n:eq:Vekua} and record the mapping properties needed
	below. For every $s\ge1/2$, the primitive estimate
	\eqref{n:eq:J-bound} gives $J:\mathscr A^s\longrightarrow\mathscr A^{s+1}$
	boundedly. Iterating $j$ times yield
	\[
	\|J^jh\circ\gamma\|_{H^{s+1}}
	\le C_s^j\|h\|_{\mathscr A^s},
	\qquad j\ge1.
	\]
	Using the standard multiplication estimates for $\gamma^j$
	and $z^j$, together with the harmonic extension estimate, we
	obtain, for some $R>0$ and $N_s\in\mathbb N$,
	\[
	\begin{aligned}
	 \|z^jJ^jh\|_{H^{s+3/2}(\Omega)}
		+\|\gamma^j(J^jh)\circ\gamma\|_{H^{s+1}(\mathbb T)}
	 \le
		C_s(1+j)^{N_s}(RC_s)^j
		\|h\|_{\mathscr A^s}.
	\end{aligned}
	\]
	The factorial in \eqref{n:eq:Vekua} then ensures that the series defining $\mathcal V_E$ converges
locally uniformly in $E$ in the corresponding Sobolev
operator norms. Consequently, $\mathcal V_E:\mathscr A^s\longrightarrow
H^{s+1/2}(\Omega)$
is bounded, locally uniformly in $E$. Moreover, for every
$E_*>0$ and $0<E\le E_*$, we have
\begin{equation}\label{n:eq:Vekua-boundary}
    \|(\mathcal V_Eh)\circ\gamma-h\circ\gamma\|_{H^{s+1}}
    \le C_{s,E_*}|E|\|h\|_{\mathscr A^s}.
\end{equation}

	We next consider the normal derivative. For $j\ge1$, put
	\[
	\begin{aligned}
		R_jh= -ij\gamma'\gamma^{j-1}(J^jh)\circ\gamma +i\overline{\gamma'}\gamma^j(J^{j-1}h)\circ\gamma.
	\end{aligned}
	\]
	The normal derivative formula and the preceding estimates
	give
	\[
	\|R_jh\|_{H^s}
	\le C_s(1+j)^{N_s}(RC_s)^j
	\|h\|_{\mathscr A^s}.
	\]
	Since $h$ is antiholomorphic, its harmonic normal derivative is 
	\[
	|\gamma'|\partial_\nu h\circ\gamma
	=|D|(h\circ\gamma).
	\]
	Therefore
	\[
	\mathcal J_Eh
	=
	|D|(h\circ\gamma)
	+\sum_{j=1}^\infty
	\frac{(-E/4)^j}{j!}R_jh.
	\]
The series converges locally uniformly in $E$ in
$H^s(\mathbb T)$. Consequently, for every $E_*>0$
and $0<E\le E_*$, we have
\begin{equation}\label{n:eq:Jek-bound}
    \|\mathcal J_Eh-|D|(h\circ\gamma)\|_{H^s}
    \le C_{s,E_*}|E|\|h\|_{\mathscr A^s}.
\end{equation}
Hence  $\mathcal J_E:\mathscr A^s\longrightarrow H^{s-1}(\mathbb T)$
is bounded and depends continuously on $E$ in operator norm.

 When $s=1/2$, we have
 $\mathcal V_Eh\in H^1(\Omega)$, and
 $\mathcal J_Eh$ is understood as its weak
 parametrized Neumann trace in $H^{-1/2}(\mathbb T)$.
 More precisely, the identity
 \[
 \mathcal J_Eh
 =|D|(h\circ\gamma)
 +\bigl(\mathcal J_Eh-|D|(h\circ\gamma)\bigr)
 \]
 holds in $H^{-1/2}(\mathbb T)$, with the first
 term in $H^{-1/2}(\mathbb T)$ and the correction
 term in $H^{1/2}(\mathbb T)$.
 The identity is first proved for smooth antiholomorphic data and then extended by density and continuity to $h \in \mathscr A^{1/2}$.  
 We now record the three properties of the transmutation that will be used below.

\begin{lemma}
	\label{n:lem:transmutation}
	Fix $E>0$. Then the following statements hold.
	
	\begin{enumerate}[(1)]
		\item For every $h\in\mathscr A^{1/2}$,
		\[
		(-\Delta-E)\mathcal V_Eh=0
		\quad\text{in }\Omega.
		\]
		
		\item The operator $\mathcal V_E:\mathscr A^{1/2}
		\longrightarrow H^1(\Omega)$ 
		is injective.
		
		\item For $h\in\mathscr A^1$, put $h_0=(h\circ\gamma)(0)=h(\gamma(0))$. 
		Then
		\begin{equation}\label{n:eq:anti-endpoint}
			\begin{aligned}
				\mathcal O_E^*\mathcal J_Eh
				 =i(V_E^*-I)e_0\,h_0,\qquad 
				(\mathcal V_Eh)\circ\gamma
				=h_0\mathcal O_Ee_0
				-i\mathcal T_E\mathcal J_Eh.
			\end{aligned}
		\end{equation}
	\end{enumerate}
\end{lemma}

\begin{proof}

		The convergence estimates established above justify
		termwise differentiation throughout the proof.
		
		(1) Since $\partial J^jh=0$ and
		$\bar\partial J^jh=J^{j-1}h$ for $j\ge1$, 
	the product rule gives
	\[
	\partial\bar\partial(z^jJ^jh)
	=jz^{j-1}J^{j-1}h.
	\]
	The convergence established in Step 1 permits
	termwise differentiation. Therefore
	\[
	\begin{aligned}
		\partial\bar\partial\mathcal V_Eh
		=\sum_{j=1}^\infty
		\frac{(-E/4)^j}{j!}
		jz^{j-1}J^{j-1}h =\sum_{\ell=0}^\infty
		\frac{(-E/4)^{\ell+1}}{\ell!}
		z^\ell J^\ell h =-\frac E4\mathcal V_Eh.
	\end{aligned}
	\]
	Since $-\Delta=-4\partial\bar\partial$, this gives
	\[
	(-\Delta-E)\mathcal V_Eh=0.
	\]

(2) For every $n\ge0$, termwise differentiation gives
	\[
	\begin{aligned}
		\partial^n\mathcal V_Eh
		=\sum_{j=n}^\infty
		\frac{(-E/4)^j}{j!}
		\frac{j!}{(j-n)!}z^{j-n}J^jh
		=\left(-\frac E4\right)^n
		\mathcal V_E(J^nh).
	\end{aligned}
	\]
	Thus
	\begin{equation}\label{n:eq:V-derivative-identity}
		\partial^n\mathcal V_Eh
		=\left(-\frac E4\right)^n
		\mathcal V_E(J^nh).
	\end{equation}
	We claim that the following series converges in
	$H^s(\mathbb T)$ after taking boundary values,
	and also in $H^{s+1/2}(\Omega)$:
	\begin{equation}\label{n:eq:V-inverse}
		h=\sum_{n=0}^\infty
		\frac{(-z)^n}{n!}\partial^n(\mathcal V_Eh).
	\end{equation}
	To justify the convergence, observe that the
	estimates in Step 1 imply, for some $A_s>0$
	and integer $N_s$,
	\[
	\begin{aligned}
		\|z^\ell J^\ell h\|_{H^{s+1/2}(\Omega)}
		+\|\gamma^\ell(J^\ell h)\circ\gamma\|_{H^s(\mathbb T)}
		\le
		C_s(1+\ell)^{N_s}A_s^\ell
		\|h\|_{\mathscr A^s}.
	\end{aligned}
	\]
	Using \eqref{n:eq:V-derivative-identity} and
	expanding $\mathcal V_E(J^nh)$, the double series
	on the right-hand side of \eqref{n:eq:V-inverse}
	is dominated, on every compact set of $E$-values,
	by
	\[
	C_s\|h\|_{\mathscr A^s}
	\sum_{n,j\ge0}
	\frac{(1+n+j)^{N_s}A_s^{n+j}|E|^{n+j}}
	{4^{n+j}n!j!},
	\]
	which converges. Hence the rearrangement and
	grouping by total degree are justified in both
	Sobolev spaces.
	
	Substituting \eqref{n:eq:V-derivative-identity}
	into the right-hand side of \eqref{n:eq:V-inverse},
	we obtain
	\[
	\begin{aligned}
		\sum_{n=0}^\infty
		\frac{(-z)^n}{n!}\partial^n(\mathcal V_Eh) =
		\sum_{n,j\ge0}
		\frac{(Ez/4)^n(-Ez/4)^j}{n!j!}
		J^{n+j}h.
	\end{aligned}
	\]
	Grouping the terms with $n+j=\ell$, this becomes
	\[
	\sum_{\ell=0}^\infty
	\frac{(Ez/4)^\ell}{\ell!}
	\left(
	\sum_{j=0}^\ell
	\binom{\ell}{j}(-1)^j
	\right)J^\ell h.
	\]
	The inner sum is zero for $\ell\ge1$ and equals
	one for $\ell=0$. Thus the entire expression equals
	$h$, proving \eqref{n:eq:V-inverse}. 	
	In particular, if $\mathcal V_Eh=0$, then
	\eqref{n:eq:V-inverse} gives $h=0$. Therefore
	$\mathcal V_E$ is injective.

(3)	We first show that antiholomorphic polynomials are dense in
	$\mathscr A^1$ in the boundary $H^1$ norm. 
	Indeed, let $F:\mathbb D\to\Omega$ be the fixed
	conformal map associated with $\gamma$,  and put
	\[
	H(\zeta)=\overline{h(F(\zeta))}.
	\]
	Then $H$ is holomorphic in $\mathbb D$ and
	has boundary values in $H^1(\mathbb T)$.
	Its radial dilations $H_r(\zeta)=H(r\zeta)$
	converge to $H$ in $H^1(\mathbb T)$ as
	$r\uparrow1$. 
	For fixed $r<1$, define
	\[
	h_r(z)=\overline{H(rF^{-1}(z))}.
	\]
	Then $h_r$ is antiholomorphic and smooth
	on $\overline\Omega$. 
	Since $\Omega$ is simply connected with smooth
	boundary, $\mathbb C\setminus\overline\Omega$
	is connected. Applying the Mergelyan theorem to the function $(\overline{h_r})'$, one obtains holomorphic
	polynomials $p_n$ such that
	\[
	\|p_n-(\overline{h_r})'\|_{C(\overline\Omega)}
	\longrightarrow0.
	\]
	Fix $z_*\in\Omega$ and define the holomorphic
	polynomials
	\[
	P_n(z)=\overline{h_r(z_*)}
	+\int_{z_*}^z p_n(\zeta)\,d\zeta.
	\]
	Since $\Omega$ is a bounded smooth connected
	domain, paths from $z_*$ to points of
	$\overline\Omega$ can be chosen with uniformly
	bounded lengths. Hence
	\[
	\|P_n-\overline{h_r}\|_{C^1(\overline\Omega)}
	\longrightarrow0.
	\]
	Taking complex conjugates gives antiholomorphic
	polynomials converging to $h_r$ in $C^1$.
	Combining this with the radial convergence
	proves the asserted density in $\mathscr A^1$.
	
Now we establish the identities for antiholomorphic
 polynomials and then extend them to $\mathscr A^1$. 	
Consider $h(z)=\overline z^{\,m}$, $m\ge0$.
	The normalization of the primitive gives
	\[
	J^jh(z)=\frac{m!}{(m+j)!}\overline z^{\,m+j}.
	\]
	Consequently,
	\[
	\mathcal V_E(\overline z^{\,m})
	=\sum_{j=0}^\infty
	\frac{(-E/4)^jm!}{j!(m+j)!}
	z^j\overline z^{\,m+j}.
	\]
	
	Let $a_m(\phi)=e^{-im\phi}$ and let $u_{a_m}$
	be its Herglotz wave. Expanding the plane wave,
	we obtain
	\[
	\begin{aligned}
		u_{a_m}(z)
		=\sum_{j=0}^\infty
		\frac{(-ik/2)^{2j+m}}{j!(m+j)!}
		z^j\overline z^{\,m+j}
		=\frac{(-ik/2)^m}{m!}
		\mathcal V_E(\overline z^{\,m}).
	\end{aligned}
	\]
	Thus its boundary value and parametrized
	Neumann datum are respectively
	\[
	h_{a_m}
	=\frac{(-ik/2)^m}{m!}
	(\mathcal V_E\overline z^{\,m})\circ\gamma,
	\qquad
	g_{a_m}
	=\frac{(-ik/2)^m}{m!}
	\mathcal J_E(\overline z^{\,m}).
	\]
	
	We next determine the initial vector of this Herglotz
	wave. By the definition of the normalized derivative
	sequence, its components at the origin are
	\[
	(y_{a_m})_0(0)
	=\frac1{\sqrt2}\int_0^{2\pi}
	e^{-im\phi}\frac{d\phi}{2\pi},
	\]
	and, for $n\ge1$,
	\[
	(y_{a_m})_n(0)
	=\int_0^{2\pi}
	e^{-i(m+n)\phi}\frac{d\phi}{2\pi}.
	\]
	Hence the initial vector is
	\[
	v_m=
	\begin{cases}
		e_0/\sqrt2,&m=0,\\
		0,&m\ge1.
	\end{cases}
	\]
	
	Recall the two identities already established for
	Herglotz waves:
	\[
	\mathcal O_E^*g_a
	=\sqrt2\,i(V_E^*-I)v,
	\qquad
	h_a=\sqrt2\,\mathcal O_Ev-i\mathcal T_Eg_a.
	\]
	Applying them to $a_m$ and cancelling the
	nonzero scalar $(-ik/2)^m/m!$, we obtain, for
	$m\ge1$,
	\[
	\mathcal O_E^*\mathcal J_E(\overline z^{\,m})=0,
	\qquad
	(\mathcal V_E\overline z^{\,m})\circ\gamma
	=-i\mathcal T_E\mathcal J_E(\overline z^{\,m}).
	\]
	For $m=0$, the initial vector is $e_0/\sqrt2$,
	and the same identities give
	\[
	\mathcal O_E^*\mathcal J_E1
	=i(V_E^*-I)e_0,
	\qquad
	(\mathcal V_E1)\circ\gamma
	=\mathcal O_Ee_0-i\mathcal T_E\mathcal J_E1.
	\]
	By linearity, for every antiholomorphic polynomial
	$h$, these formulas combine into \eqref{n:eq:anti-endpoint}. 
	
	Finally, we pass to an arbitrary $h\in\mathscr A^1$
	by the density established above. The first identity
	passes to the limit because
	\[
	\mathcal J_E:\mathscr A^1\to L^2(\mathbb T),
	\qquad
	\mathcal O_E^*:L^2(\mathbb T)\to\mathscr H
	\]
	are bounded, and evaluation at $0$ is continuous
	on $H^1(\mathbb T)$. The second identity passes
	to the limit because
	\[
	h\longmapsto(\mathcal V_Eh)\circ\gamma
	\quad\text{and}\quad
	h\longmapsto\mathcal T_E\mathcal J_Eh
	\]
	are continuous into $L^2(\mathbb T)$.
	This proves \eqref{n:eq:anti-endpoint} for every 	$h\in\mathscr A^1$ and thus completes the proof.
\end{proof}

\subsection{Reconstruction and exactness of the observation kernel}

We  now determine the kernel of the observation adjoint.
Lemma~\ref{n:lem:transmutation} gives one inclusion.
We prove the reverse inclusion in four steps: a periodic
driven transport yields compatible Cauchy traces;
Lemma~\ref{n:lem:Cauchy} reconstructs an interior
Helmholtz solution; the uniform estimate in
Appendix~\ref{n:app:traces} controls all its normalized
complex derivatives in $H^{3/2}$; and a factorially
convergent series recovers the antiholomorphic input.

\begin{lemma}
	\label{n:lem:exact-kernel}
	For every $E>0$,  	\begin{equation}\label{n:eq:exact-kernel}
		\ker\OO_E^*=
		\{\JJ_Eh:h\in\mathscr A^1,\ h(0)=0\}\quad\hbox{in }L^2(\T).
	\end{equation}
\end{lemma}\begin{proof}
If $h\in\mathscr A^1$ and $h(0)=0$, the endpoint
identity \eqref{n:eq:anti-endpoint} gives
\[
\OO_E^*\JJ_Eh=0.
\]
This proves one inclusion.
	We divide the proof of the reverse inclusion into four steps.
	
	\medskip
	\noindent\textbf{Step 1. The construction
		of an interior solution.}
		
	Let $g\in L^2(\mathbb T)$ satisfy
	$\OO_E^*g=0$. Solve the transport equation
	\[
	y'=C_\theta y-\frac{i}{\sqrt2}ge_0,
	\qquad y(0)=0.
	\]
	The variation-of-constants formula gives
	\[
	y(\theta)=-\frac{i}{\sqrt2}W_E(\theta)
	\int_0^\theta W_E(s)^*e_0g(s)\,ds.
	\]
	In particular,
	\[
	y(2\pi)=-\frac{i}{\sqrt2}V_E\OO_E^*g=0.
	\]
	Thus $y(0)=y(2\pi)$ and $y\in H^1(\mathbb T;\HH)$. 
	
	Put
	\[
	f_0=\sqrt2\,y_0,\qquad f_n=y_n\quad(n\ge1).
	\]
	Pairing $y$ with the sequence $y_a$ of an
	arbitrary Herglotz wave and using $C_\theta^*=-C_\theta$,
	we obtain
	\[
	\frac{d}{d\theta}\langle y_a,y\rangle_{\HH}
	=\frac i2\left(\overline g\,h_a
	-\overline{f_0}\,g_a\right).
	\]
	Both sequences are periodic. Integration over one
	period therefore yields
	\[
	\langle h_a,g\rangle_{L^2}
	-\langle g_a,f_0\rangle_{L^2}=0
	\qquad\text{for every }a.
	\]
	Since $f_0\in H^1(\mathbb T)$,  Lemma~\ref{n:lem:Cauchy} gives a solution
	$u_0\in H^{3/2}(\Omega)$ of the Helmholtz equation 
	$(-\Delta-E)u_0=0$ 	whose boundary value and parametrized Neumann datum
	are respectively $f_0$ and $g$.
	
	\medskip
	\noindent\textbf{Step 2. Reconstruction of all higher
		complex derivatives.}
	
	For $n\ge0$, define
	\[
	u_n=\left(\frac{2i}{k}\right)^n\partial^nu_0.
	\]
	We shall prove inductively that
	\[
	u_n\in H^{3/2}(\Omega),\qquad
	u_n\circ\gamma=f_n,
	\]
	and that its parametrized Neumann datum $g_n$
	belongs to $L^2(\mathbb T)$.
	
	The case $n=0$ is precisely the construction of $u_0$.
	
	The first row of the system reads $
	f_0'+ig=-ik\gamma'f_1$. 
	Applying the generalized trace identities to $u_0$,
	we obtain
	\[
	\gamma_D(\partial u_0)\circ\gamma
	=\frac{f_0'+ig}{2\gamma'}
	=-\frac{ik}{2}f_1.
	\]
	Consequently, the generalized Dirichlet trace of $u_1=\frac{2i}{k}\partial u_0$
	is $f_1$. Since $f_1\in H^1(\mathbb T)$ and
	$u_1$ is an $L^2$ distributional solution of the
	same Helmholtz equation, Lemma~\ref{n:lem:generalized-traces}
	implies
	\[
	u_1\in H^{3/2}(\Omega),
	\qquad g_1\in L^2(\mathbb T).
	\]
	
	Assume now that the assertion has been established
	up to $u_n$, where $n\ge1$. The Helmholtz equation
	gives
	\[
	\bar\partial u_n
	=-\frac{ik}{2}u_{n-1}.
	\]
	Thus the generalized Dirichlet trace of
	$\bar\partial u_n$ is
	\[
	\gamma_D(\bar\partial u_n)\circ\gamma
	=-\frac{ik}{2}f_{n-1}.
	\]
	Applying the tangential trace identity to $u_n$,
	and using the $n$-th row of the  system, gives
	\[
	\begin{aligned}
		\gamma'\gamma_D(\partial u_n)\circ\gamma
		=f_n'+\frac{ik}{2}\overline{\gamma'}f_{n-1}
		=-\frac{ik}{2}\gamma'f_{n+1}.
	\end{aligned}
	\]
	Since $\gamma'$ never vanishes,
	\[
	\gamma_D(\partial u_n)\circ\gamma
	=-\frac{ik}{2}f_{n+1}.
	\]
	It follows that the generalized Dirichlet trace
	of $u_{n+1}=(2i/k)\partial u_n$ is $f_{n+1}$.
	Because $f_{n+1}\in H^1(\mathbb T)$, the
	generalized trace lemma again gives
	\[
	u_{n+1}\in H^{3/2}(\Omega),
	\qquad g_{n+1}\in L^2(\mathbb T).
	\]
	This completes the induction.
	
	The normal trace identity also gives, for every $n\ge1$,
	\[
	g_n=\frac{k}{2}
	\left(\overline{\gamma'}f_{n-1}
	-\gamma'f_{n+1}\right).
	\]
	In particular,
	\[
	\sum_{n\ge1}\|g_n\|_{L^2}^2
	\le C_{\gamma,k}
	\sum_{n\ge0}\|f_n\|_{L^2}^2.
	\] 	
	We now apply the Cauchy estimate
	\eqref{n:eq:app-cauchy-estimate} to each $u_n$.
	Its constant $C_{\Omega,E,\gamma}$ is independent
	of the solution, and hence is the same for every $n$.
	Summing the resulting estimates, we obtain
	\[
	\begin{aligned}
		\sum_{n\ge0}\|u_n\|_{H^{3/2}(\Omega)}^2
		\le C\sum_{n\ge0}
		\left(\|f_n\|_{H^1}^2+\|g_n\|_{L^2}^2\right) \le C\left(
		\|y\|_{H^1(\mathbb T;\HH)}^2
		+\|g\|_{L^2}^2\right)<\infty,
	\end{aligned}
	\] 
	where we used the fact that $g_n=\frac{k}{2}
	\bigl(\overline{\gamma'}f_{n-1}
	-\gamma'f_{n+1}\bigr)$ for $n\ge1$, and thus	
	\[
	\sum_{n\ge1}\|g_n\|_{L^2}^2
	\le C_{\gamma,k}
	\sum_{n\ge0}\|f_n\|_{L^2}^2
	\le C_{\gamma,k}
	\|y\|_{L^2(\mathbb T;\mathscr H)}^2.
	\]
	Since $
	\partial^nu_0=\left(\frac{k}{2i}\right)^nu_n$, 
	we conclude that there exists $C>0$ independent of $n$, such that
	\begin{equation}\label{n:eq:derivative-bound}
		\|\partial^nu_0\|_{H^{3/2}(\Omega)}
		\le C\left(\frac{k}{2}\right)^n,
		\qquad n\ge0.
	\end{equation}

	\medskip
	\noindent\textbf{Step 3. Construction of the antiholomorphic
		input.}

	For every $j\ge0$, define
	\[
	H_j(z)=\sum_{\ell=0}^\infty
	\frac{(-z)^\ell}{\ell!}
	\partial^{j+\ell}u_0(z).
	\]
	By the multiplication estimates for powers of $z$,
    for some $C,N,R>0$,
    \[
    \|z^\ell v\|_{H^{3/2}(\Omega)} \le C(1+\ell)^N R^\ell
    \|v\|_{H^{3/2}(\Omega)}, \qquad \ell\ge0.
    \]
    Together with \eqref{n:eq:derivative-bound}, this
    ensures convergence of the series defining $H_j$
    in $H^{3/2}(\Omega)$.  More precisely, for some
	$C,R>0$ and integer $r$,
	\[
	\begin{aligned}
		\|H_j\|_{H^{3/2}(\Omega)}
		\le C\left(\frac{k}{2}\right)^j
		\sum_{\ell=0}^\infty
		\frac{(1+\ell)^r(Rk/2)^\ell}{\ell!}
		\le C_E\left(\frac{k}{2}\right)^j.
	\end{aligned}
	\]
	The same estimates justify termwise differentiation.
	
	Using
	\[
	\partial\partial^nu_0=\partial^{n+1}u_0,
	\qquad
	\bar\partial\partial^nu_0
	=-\frac E4\partial^{n-1}u_0
	\quad(n\ge1),
	\]
	we obtain
	\[
	\partial H_j=0,
	\qquad
	\bar\partial H_j=-\frac E4H_{j-1}
	\quad(j\ge1).
	\]
	Thus every $H_j$ is antiholomorphic.
	
	Since $y(0)=0$, all $f_n(0)$ vanish. As
	$\gamma(0)=0$ and $u_n\circ\gamma=f_n$,
	we have
	\[
	\partial^ju_0(0)
	=\left(\frac{k}{2i}\right)^jf_j(0)=0.
	\]
	Therefore $
	H_j(0)=\partial^ju_0(0)=0$.  
	By the normalization of the primitive $J$, the
	identities for the antiholomorphic functions $H_j$
	imply
	\[
	H_j=-\frac E4JH_{j-1}
	=\left(-\frac E4\right)^jJ^jH_0.
	\]
	In particular, $H_0\in\mathscr A^1$ and $H_0(0)=0$.
	
	\medskip
	\noindent\textbf{Step 4. Recovery of the original solution.}
	
	We claim that $
	u_0=\sum_{j=0}^\infty\frac{z^j}{j!}H_j$. 
	Indeed, the double series obtained by substituting
	the definition of $H_j$ converges absolutely in
	$H^{3/2}(\Omega)$, since
	\eqref{n:eq:derivative-bound} gives
	\[
	\sum_{j,\ell\ge0}
	\left\|
	\frac{(-1)^\ell z^{j+\ell}}{j!\ell!}
	\partial^{j+\ell}u_0
	\right\|_{H^{3/2}}
	<\infty.
	\]
	We may therefore rearrange it according to
	$N=j+\ell$:
	\[
	\begin{aligned}
		\sum_{j=0}^\infty\frac{z^j}{j!}H_j
		 =\sum_{N=0}^\infty z^N\partial^Nu_0
		\sum_{\ell=0}^N
		\frac{(-1)^\ell}{(N-\ell)!\ell!}
		=u_0,
	\end{aligned}
	\]
	where we used the binomial identity $
	\sum_{\ell=0}^N
	\frac{(-1)^\ell}{(N-\ell)!\ell!}
	=\frac{(1-1)^N}{N!}
	=0$
	 for $N\ge1$ and equals $1$ for $N=0$.
	
	Substituting the formula for $H_j$, we obtain
	\[
	\begin{aligned}
		u_0 =\sum_{j=0}^\infty
		\frac{(-E/4)^j}{j!}z^jJ^jH_0 =\mathcal V_EH_0.
	\end{aligned}
	\]
	Taking the parametrized Neumann trace of both
	sides gives $
	g=\mathcal J_EH_0$. 
	Since $H_0\in\mathscr A^1$ and $H_0(0)=0$,
	this proves the reverse inclusion and hence
	\eqref{n:eq:exact-kernel}.
\end{proof}

\section{The corrected boundary form and its principal structure}\label{sec:neumann-fredholm}

The exact observation-kernel identity determines the null directions that must be removed from the boundary analysis. In this section,
we correct the endpoint mismatch caused by cutting the
closed boundary, analyze the resulting boundary form,
and determine its principal Fourier structure and 
finite-rank singularity at Neumann eigenvalues. We also
determine the kernel of the projected observation and show
that the normalized transmutation is a compact perturbation
of the natural inclusion. These properties provide the
analytic and Fredholm framework for the reduction carried
out in the next section.

\subsection{Removing the boundary cut by a finite-rank correction}

By \eqref{n:eq:anti-endpoint}, projecting the
observation away from $(V_E^*-I)e_0$ makes all
transmuted antiholomorphic data invisible.
We add a finite-rank correction to the boundary form so that the endpoint jump cancels, after which periodic Sobolev estimates apply.

For each reference energy $E_0>0$, we choose the
boundary base point (and hence the cut) locally
near $E_0$. Changing the base point conjugates
$V_E$, $U_E$, and $\mathcal K_E$ unitarily;
hence the spectrum of $\mathcal K_E$ and the
Fredholm determinant $\det_F U_E$ are unchanged.
We use $B_E$ for the finite-rank cut correction,
$\mathfrak B_E$ for the Fredholm coordinate chart
constructed below, and $\mathcal K_E$ for the
generally unbounded self-adjoint Cayley operator.

By choosing the boundary base point appropriately,
we may arrange that
\[
c_{E_0}:=(V_{E_0}^*-I)e_0\ne0.
\]
Indeed, if every choice of boundary origin gave
$c_{E_0}=0$, then $V_{E_0}$ would fix
$W_{E_0}(t)^*e_0$ for every $t$. Since
$\mathcal O_{E_0}$ is injective, these vectors have
dense linear span in $\HH$, forcing
$V_{E_0}=I$, contrary to \eqref{n:eq:fixed}.
After shrinking the energy neighborhood $I$
of $E_0$, we may assume   $c_E\ne0$
throughout $I$.

For $E\in I$, put
\begin{equation}\label{eq:n:cEsEdE}
c_E=(V_E^*-I)e_0,\qquad
s_E=(I+V_E^*)e_0,\qquad d_E=is_E,
\end{equation}
and define
\[
\Pi_E^c=I-\frac{c_E\ip{\,\cdot\,}{c_E}}
{\|c_E\|^2},
\]
together with the finite-rank operator
\begin{equation}\label{n:eq:Bcut}
	B_E=
	\frac{d_E\ip{\,\cdot\,}{c_E}
		+c_E\ip{\,\cdot\,}{d_E}}{\|c_E\|^2}
	-\frac{\ip{d_E}{c_E}}{\|c_E\|^4}
	c_E\ip{\,\cdot\,}{c_E}.
\end{equation}
Since
\[
\ip{d_E}{c_E}
=-2\operatorname{Im}\ip{V_Ee_0}{e_0}
\in\mathbb R,
\]
a direct calculation using \eqref{n:eq:Bcut} shows that $B_E$ is
self-adjoint, has rank at most two, and satisfies
\begin{equation}\label{n:eq:BEcEisE}
B_Ec_E=d_E=is_E.
\end{equation}
The families $B_E$ and $\Pi_E^c$ are
operator-norm continuous on $I$.

Let $T_E^\sharp=\Pi_E^c\mathcal O_E^*$ be the projected observation operator. 
At nonresonant energies, we also put
\[
\mathcal P_E=\mathcal A_E+\mathcal O_EB_E\mathcal O_E^*.
\]
The finite-rank term is chosen to cancel the
endpoint jump of the Volterra contribution. Indeed, 
the relation $B_Ec_E=is_E$ is precisely what cancels the endpoint jump.
For $v\in\HH$, the endpoint difference of
$\mathcal O_Ev$ is
\[
\begin{aligned}
	(\mathcal O_Ev)(2\pi)-(\mathcal O_Ev)(0)
	=\langle (V_E-I)v,e_0\rangle
	=\langle v,c_E\rangle.
\end{aligned}
\]

For $g\in L^2(\mathbb T)$, put
$x=\mathcal O_E^*g$. Directly from the definitions
of $\mathcal T_E$ and $\mathcal T_E^*$, we have
\[
\begin{aligned}
	(\mathcal T_Eg)(0)&=0,\\
	(\mathcal T_Eg)(2\pi)&=\langle x,V_E^*e_0\rangle,\\
	(\mathcal T_E^*g)(0)&=\langle x,e_0\rangle,\\
	(\mathcal T_E^*g)(2\pi)&=0.
\end{aligned}
\]
At nonresonant energies, $\mathcal N(E)g$ is a boundary
value on the closed boundary, so its endpoint values agree
for smooth data. Writing $[f]:=f(2\pi)-f(0)$ for the endpoint
difference, we obtain
\[
\begin{aligned}
	[\mathcal A_Eg]
	=i[\mathcal T_Eg-\mathcal T_E^*g]
	=i\langle x,(I+V_E^*)e_0\rangle
	=i\langle x,s_E\rangle.
\end{aligned}
\]
On the other hand,
\[
\begin{aligned}
	[\mathcal O_EB_Ex]
	=\langle B_Ex,c_E\rangle
	=\langle x,B_Ec_E\rangle
	=\langle x,is_E\rangle
	=-i\langle x,s_E\rangle.
\end{aligned}
\]
Thus the two endpoint differences cancel:
\[
[\mathcal P_Eg]=0.
\]
This identity explains the choice of the
constraint $B_Ec_E=is_E$. The calculation is
initially understood for smooth data; its Sobolev
extension is established below in
Lemma~\ref{n:lem:principal}.

\subsection{The principal Fourier structure and resonant singularity}

The principal Fourier terms of the corrected boundary form are $2|D|^{-1}$ and $2D^{-1}$. Their cancellation on negative modes and addition on positive modes produce the principal operator $4\Pi_+$ after Sobolev normalization. The next lemma records this structure, its resonant singularity, and the regularity of the compact remainders.

\begin{lemma}\label{n:lem:principal}
    Fix $E_0>0$ and retain the local cut and
    energy neighborhood $I$ chosen in the
    preceding subsection. For nonresonant
    $E\in I$, consider the normalized boundary form
    $\widehat P_E:=\Lambda^{1/2}\mathcal P_E\Lambda^{1/2}$.
	\begin{enumerate}[(1)]
		\item  $\widehat P_E$ 
		extends to a bounded self-adjoint operator on $L^2(\mathbb T)$ and has
		the decomposition
		\begin{equation}\label{n:eq:normalized}
			\widehat P_E=4\Pi_++C_E,
		\end{equation}
		where $C_E$ is compact and locally norm-continuous in $E$. Moreover,
		\[
		C_E:H^t(\mathbb T)\longrightarrow H^{t+1/4}(\mathbb T),
		\qquad t=0,\frac14,
		\]
		with bounds locally uniform on nonresonant energy intervals.

        \item If $E_0=\mu$ is a Neumann eigenvalue of multiplicity $m$, then, for nonresonant $E\in I$ sufficiently close to $\mu$,
		\begin{equation}\label{n:eq:pole}
			\widehat P_E
			=-\frac{2}{E-\mu}
			\sum_{j=1}^m
			(\Lambda^{1/2}h_j)
			\langle\,\cdot\,,\Lambda^{1/2}h_j\rangle
			+4\Pi_++C_{\mathrm{reg}}(E),
		\end{equation}
		where $C_{\mathrm{reg}}(E)$ is compact, extends norm-continuously
		across $\mu$, and satisfies
		\[
		C_{\mathrm{reg}}(E):H^t(\mathbb T)\longrightarrow
		H^{t+1/4}(\mathbb T),
		\qquad t=0,\frac14,
		\]
		with bounds locally uniform near $\mu$.
	\end{enumerate}
\end{lemma}

\begin{proof}
	
(1)	We  begin with the principal part of the Neumann-to-Dirichlet map.
	Let $g$ have zero mean, and let $u_0$ be the harmonic function with
	parametrized Neumann datum $g$ and zero volume mean. If
	$F:\mathbb D\to\Omega$ is the fixed conformal map and
	$U=u_0\circ F$, conformality gives
	\[
	\partial_rU|_{r=1}=g.
	\]
	Writing $h=U|_{\mathbb T}$, the Fourier expansion of the harmonic
	extension yields
	\[
	g_n=|n|h_n,\qquad n\ne0,\qquad g_0=0.
	\]
	Thus
	\[
	u_0\circ\gamma=|D|^{-1}g+\ell(g)\,1,
	\]
	where the constant-output term $g\mapsto\ell(g)\,1$ is a smooth
	rank-one operator and is absorbed into the regularizing remainder.
	For $-\frac12\le q\le0$, the mean-zero harmonic
	Neumann solution operator is bounded from
	\[
	H^q_0(\mathbb T)
	:=\left\{g\in H^q(\mathbb T):
	\langle g,1\rangle=0\right\}
	\]
	to $H^{q+3/2}(\Omega)$, where the solution is
	normalized to have zero volume mean. In particular,
	\[
	\|u_0\|_{H^{q+3/2}(\Omega)}
	\le C_{\Omega,\gamma,q}\|g\|_{H^q(\mathbb T)}.
	\]
	
	Let $\mathcal S_{-1}g$ be the solution of
	\[
	(-\Delta+1)w=0,\qquad
	|\gamma'|\partial_\nu w\circ\gamma=g,
	\]
	and put $\mathcal N(-1)g=(\mathcal S_{-1}g)\circ\gamma$.
	For mean-zero $g$,
	\[
	\mathcal S_{-1}g=u_0-(A_N+1)^{-1}u_0.
	\]
	Elliptic regularity shows that the correction belongs to
	$H^{q+7/2}(\Omega)$, so its boundary trace belongs to
	$H^{q+3}(\mathbb T)$. The constant mode contributes only a smooth
	finite-rank operator. Hence
	\begin{equation}\label{n:eq:Nminusone}
		\mathcal N(-1)=|D|^{-1}+R_{-1},\qquad
		R_{-1}:H^q(\mathbb T)\longrightarrow H^{q+3}(\mathbb T),
		\quad -\frac12\le q\le0.
	\end{equation}
	
	For nonresonant $E>0$, set $w=\mathcal S_{-1}g$. The solution at
	energy $E$ with the same Neumann datum is
	\[
	u_E=w+(E+1)(A_N-E)^{-1}w,
	\]
	since the resolvent term has homogeneous Neumann data and
	$(-\Delta-E)w=-(E+1)w$. Consequently, the Neumann-to-Dirichlet map is 
	\begin{equation}\label{n:eq:N-nonres}
		\mathcal N(E)=\mathcal N(-1)
		+(E+1)\gamma_D(A_N-E)^{-1}\mathcal S_{-1}
		=|D|^{-1}+R_E,
	\end{equation}
	where, locally away from the Neumann spectrum,
	\[
	R_E:H^q(\mathbb T)\longrightarrow H^{q+3}(\mathbb T),
	\qquad -\frac12\le q\le0.
	\]
	
	We next analyze the corrected Volterra term. Put
	\[
	w_E(\theta,s)=\langle W_E(\theta)W_E(s)^*e_0,e_0\rangle.
	\]
	The kernels of $i(\mathcal T_E-\mathcal T_E^*)$ and
	$\mathcal O_EB_E\mathcal O_E^*$ are, respectively,
	\[
	i\operatorname{sgn}(\theta-s)w_E(\theta,s),
	\qquad
	\langle W_E(\theta)B_EW_E(s)^*e_0,e_0\rangle.
	\]
	The periodic kernel of $2D^{-1}$, with $D^{-1}$ zero on constants,
	is
	\[
	i\operatorname{sgn}(\theta-s)-\frac{i}{\pi}(\theta-s),
	\qquad -2\pi<\theta-s<2\pi,
	\]
	by the Fourier series
	\[
	\frac1\pi\sum_{n\ne0}\frac{e^{in(\theta-s)}}n
	=i\operatorname{sgn}(\theta-s)-\frac{i}{\pi}(\theta-s).
	\]
	It follows that
	\[
	R_E^{\mathrm{cut}}
	:=i(\mathcal T_E-\mathcal T_E^*)
	+\mathcal O_EB_E\mathcal O_E^*-2D^{-1}
	\]
	has kernel
	\begin{equation}\label{n:eq:regular-kernel}
		r_E(\theta,s)
		=i\operatorname{sgn}(\theta-s)(w_E(\theta,s)-1)
		+\frac{i}{\pi}(\theta-s)
		+\langle W_E(\theta)B_EW_E(s)^*e_0,e_0\rangle.
	\end{equation}
	
	Unitarity and the absence of a diagonal matrix coefficient in the
	weighted shift give
	\[
	w_E(s,s)=1,\qquad
	\partial_\theta w_E(\theta,s)|_{\theta=s}
	=\partial_s w_E(\theta,s)|_{\theta=s}=0.
	\]
	Thus the first term in \eqref{n:eq:regular-kernel} is continuously
	differentiable across the diagonal. The exact cancellation   is verified in Appendix~\ref{n:app:periodic}.
	In particular, $r_E$ is continuous and periodic, and is $C^2$ on the
	closures of the two triangles separated by the diagonal. Lemma
	\ref{n:app:seam} then gives
	\begin{equation}\label{n:eq:regular-kernel-sobolev}
		r_E\in H^{5/4}(\mathbb T^2).
	\end{equation}
	The estimate is locally uniform and norm-continuous in $E$, since the
	kernel depends continuously on $E$ in the piecewise $C^2$ topology.
	
	Combining \eqref{n:eq:N-nonres} with the definition of
	$R_E^{\mathrm{cut}}$, we obtain
	\[
	\mathcal P_E
	=2|D|^{-1}+2D^{-1}+2R_E+R_E^{\mathrm{cut}}.
	\]
	The principal Fourier multipliers satisfy
	\[
	\frac2{|n|}+\frac2n=
	\begin{cases}
		4/n,&n>0,\\
		0,&n<0,
	\end{cases}
	\]
	so
	\[
	2|D|^{-1}+2D^{-1}=4D_+^{-1}\Pi_+.
	\]
	After Sobolev normalization,
	\[
	\Lambda^{1/2}(4D_+^{-1}\Pi_+)\Lambda^{1/2}
	=4\Pi_++4D_+^{-1}\Pi_+.
	\]
	The last term is compact and gains one derivative.
	
	It remains to record the precise regularity of the two remainders.
	Let $r_{mn}$ be the Fourier coefficients of $r_E$. For
	$t=0,\frac14$, the squared Hilbert--Schmidt norm of
	$\Lambda^{1/2}R_E^{\mathrm{cut}}\Lambda^{1/2}$ as an operator
	$H^t(\mathbb T)\to H^{t+1/4}(\mathbb T)$ is bounded by
	\[
	\sum_{m,n}
	(1+|m|)^{3/2+2t}(1+|n|)^{1-2t}|r_{mn}|^2.
	\]
	The two exponents are nonnegative and sum to $5/2$, whence
	\[
	(1+|m|)^{3/2+2t}(1+|n|)^{1-2t}
	\le C(1+m^2+n^2)^{5/4}.
	\]
	Using \eqref{n:eq:regular-kernel-sobolev}, we conclude that
	\[
	\Lambda^{1/2}R_E^{\mathrm{cut}}\Lambda^{1/2}:
	H^t(\mathbb T)\longrightarrow H^{t+1/4}(\mathbb T)
	\]
	is Hilbert--Schmidt for $t=0,\frac14$, with locally uniform bounds.
	On the other hand, \eqref{n:eq:N-nonres} gives
	\[
	\Lambda^{1/2}R_E\Lambda^{1/2}:
	H^t(\mathbb T)\longrightarrow H^{t+2}(\mathbb T),
	\qquad t=0,\frac14.
	\]
	Therefore
	\[
	\widehat P_E=4\Pi_++C_E,
	\]
	where
	\[
	C_E=4D_+^{-1}\Pi_+
	+2\Lambda^{1/2}R_E\Lambda^{1/2}
	+\Lambda^{1/2}R_E^{\mathrm{cut}}\Lambda^{1/2}.
	\]
	All three terms are compact, and together they give
	\[
	C_E:H^t(\mathbb T)\longrightarrow H^{t+1/4}(\mathbb T),
	\qquad t=0,\frac14.
	\]
	The estimates are locally uniform and norm-continuous in $E$.
	Finally, the self-adjointness of $\mathcal N(E)$,
	$i(\mathcal T_E-\mathcal T_E^*)$, and $B_E$ shows that
	$\widehat P_E$ and $C_E$ are self-adjoint. This proves (1).

(2)	Let $\mu>0$ be a Neumann eigenvalue of multiplicity $m$,
with an orthonormal basis of eigenfunctions
$\phi_1,\ldots,\phi_m$, and let $P_\mu$ be the
orthogonal projection onto the corresponding eigenspace:
\[
P_\mu f
=\sum_{j=1}^m
\langle f,\phi_j\rangle_{L^2(\Omega)}\phi_j.
\]
Since $A_N$ is self-adjoint with compact resolvent, its spectrum is discrete and $\mu$ is an isolated eigenvalue. The spectral theorem (see, e.g., \cite[Chapters~2 and~4]{Davies}) gives the Laurent expansion 
\[
(A_N-E)^{-1}
=-\frac1{E-\mu}P_\mu+R_\mu(E),
\]
where $R_\mu(E)$ extends analytically across $\mu$.

For $g\in X$, put $w=\mathcal S_{-1}g$.
Thus
\[
(-\Delta+1)w=0\quad\text{in }\Omega,
\qquad
|\gamma'|\partial_\nu w\circ\gamma=g.
\]
Green's identity, applied to $w$ and $\phi_j$, gives
\[
\begin{aligned}
	(\mu+1)\langle w,\phi_j\rangle_{L^2(\Omega)}
	 =\langle g,h_j\rangle_{X,X^*},
	\qquad h_j=\phi_j\circ\gamma.
\end{aligned}
\]
Consequently, the parametrized boundary value of the
spectral projection is
\[
(\gamma_D P_\mu w)\circ\gamma
=\frac1{\mu+1}
\sum_{j=1}^m h_j\langle g,h_j\rangle.
\]

Recall that the solution of the Neumann problem at energy
$E$ with datum $g$ is
\[
u_E=w+(E+1)(A_N-E)^{-1}w.
\]
Taking its parametrized Dirichlet trace and using the
resolvent expansion, we obtain
\[
\begin{aligned}
	\mathcal N(E)g
	= \mathcal N(-1)g
	-\frac{E+1}{(E-\mu)(\mu+1)}
	\sum_{j=1}^m h_j\langle g,h_j\rangle +(E+1)(\gamma_D R_\mu(E)w)\circ\gamma.
\end{aligned}
\]
Since $\frac{E+1}{(E-\mu)(\mu+1)}
=\frac1{E-\mu}+\frac1{\mu+1}$ 
we get the decomposition
\begin{equation*}
	\mathcal N(E)
	=-\frac1{E-\mu}
	\sum_{j=1}^m h_j
	\langle\,\cdot\,,h_j\rangle
	+\mathcal N_{\mathrm{reg}}(E),
\end{equation*}
where
\[
\begin{aligned}
	\mathcal N_{\mathrm{reg}}(E)
	= \mathcal N(-1)
	+(E+1)\operatorname{tr}_\gamma
	R_\mu(E)\mathcal S_{-1} -\frac1{\mu+1}
	\sum_{j=1}^m h_j
	\langle\,\cdot\,,h_j\rangle,
\end{aligned}
\]
and we have written $\operatorname{tr}_\gamma u
:=(\gamma_Du)\circ\gamma$ for the parametrized Dirichlet trace.

Finally, recalling \eqref{n:eq:Nminusone}, 
we can write
\[
\mathcal N_{\mathrm{reg}}(E)
=|D|^{-1}+R_{\mathrm{reg}}(E),
\]
where
\[
\begin{aligned}
	R_{\mathrm{reg}}(E)
	=R_{-1}
	+(E+1)\operatorname{tr}_\gamma
	R_\mu(E)\mathcal S_{-1} -\frac1{\mu+1}
	\sum_{j=1}^m h_j
	\langle\,\cdot\,,h_j\rangle.
\end{aligned}
\]
The elliptic estimates for the regular resolvent term,
together with the smoothing properties of the finite-rank
term, imply that
\[
R_{\mathrm{reg}}(E):
H^q(\mathbb T)\longrightarrow H^{q+3}(\mathbb T),
\qquad -\frac12\le q\le0,
\]
locally uniformly and norm-continuously across $\mu$.

	The corrected Volterra term is regular across $\mu$. Repeating the
	Fourier decomposition from part~(1), with $R_E$ replaced by
	$R_{\mathrm{reg}}(E)$, gives
	\[
	\widehat P_E
	=-\frac2{E-\mu}
	\sum_{j=1}^m
	(\Lambda^{1/2}h_j)
	\langle\,\cdot\,,\Lambda^{1/2}h_j\rangle
	+4\Pi_++C_{\mathrm{reg}}(E),
	\]
	where
	\[
	\begin{aligned}
		C_{\mathrm{reg}}(E)= 4D_+^{-1}\Pi_+
		+2\Lambda^{1/2}R_{\mathrm{reg}}(E)\Lambda^{1/2} +\Lambda^{1/2}R_E^{\mathrm{cut}}\Lambda^{1/2}.
	\end{aligned}
	\]
	The estimates in part~(1), together with the corresponding
	regular-resolvent estimate, show that $C_{\mathrm{reg}}(E)$ is compact,
	extends norm-continuously across $\mu$, and satisfies
	\[
	C_{\mathrm{reg}}(E):H^t(\mathbb T)\longrightarrow
	H^{t+1/4}(\mathbb T),
	\qquad t=0,\frac14,
	\]
	with locally uniform bounds. This proves (2).
\end{proof}

\subsection{The projected observation and its exact kernel}

The cut correction also identifies the precise null directions of the
projected observation. The following lemma collects the compactness,
exact-kernel, and annihilation properties needed in the Fredholm reduction.

\begin{lemma}
	\label{n:lem:cut}
	Throughout the energy neighborhood $I$ chosen above,
	the following statements hold.
	\begin{enumerate}[(1)]
		\item The operator $T_E^\sharp$ extends compactly
		from $X$ to $\HH$, and on $L^2(\mathbb T)$,
		\[
		\ker T_E^\sharp
		=\operatorname{ran}
		\bigl(\mathcal J_E:\mathscr A^1\to L^2(\mathbb T)\bigr).
		\]
		
		\item The map $\mathcal J_E:\mathscr A^{1/2}\longrightarrow X$ 
		is injective for $E\in I$ with the admissible
		local cut fixed above.
		
		\item At nonresonant energies, $\mathcal P_E$
		extends to a bounded Hermitian operator $X\to X^*$ and
		\[
		\mathcal P_E\mathcal J_Eh=0,
		\qquad h\in\mathscr A^{1/2}.
		\]
	\end{enumerate}
\end{lemma}

\begin{proof}
	
(1)	Consider
	\[
	F_E=\mathcal O_E\Pi_E^c:
	\HH\longrightarrow L^2(\mathbb T).
	\]
	For $v\in\HH$, the endpoint difference satisfies
	\[
	(F_Ev)(2\pi)-(F_Ev)(0)
	=\langle\Pi_E^cv,c_E\rangle=0.
	\]
	Thus $F_Ev$ has matching endpoint values. The first component
	of the homogeneous transport equation gives
	\[
	(F_Ev)'(\theta)
	=-\frac{ik}{\sqrt2}\gamma'(\theta)
	\langle W_E(\theta)\Pi_E^cv,e_1\rangle.
	\]
	By unitarity of $W_E$ and contractivity of $\Pi_E^c$,
\[
\|F_Ev\|_{H^1(\mathbb T)}^2
\le
2\left(2\pi+\frac{k^2}{2}
\int_0^{2\pi}|\gamma'(\theta)|^2\,d\theta\right)
\|v\|_{\HH}^2.
\]
	Consequently $F_E:\HH\to H^1(\mathbb T)$ is bounded.
	Taking the dual operator gives
	\[
	F_E^*:H^{-1}(\mathbb T)\longrightarrow\HH.
	\]
	On $L^2(\mathbb T)$ it agrees with
	$\Pi_E^c\mathcal O_E^*=T_E^\sharp$. Since
	$H^{-1/2}(\mathbb T)\hookrightarrow H^{-1}(\mathbb T)$
	is compact, $T_E^\sharp$ extends compactly as
	\[
	T_E^\sharp:X=H^{-1/2}(\mathbb T)\longrightarrow\HH.
	\]
	The same estimates and the operator-norm continuity of $W_E$
	and $\Pi_E^c$ give local operator-norm continuity in $E$.
	
	For $h\in\mathscr A^1$, the endpoint identity
	\eqref{n:eq:anti-endpoint} gives $\mathcal O_E^*\mathcal J_Eh=ic_Eh(0)$.  
	Since $\Pi_E^cc_E=0$, we have
	$T_E^\sharp\mathcal J_Eh=0$. By density of
	$\mathscr A^1$ in $\mathscr A^{1/2}$ and boundedness of
	$\mathcal J_E$ and $T_E^\sharp$, this annihilation identity
	also holds for every $h\in\mathscr A^{1/2}$.
	
	For the reverse inclusion in the kernel identity, let
	$g\in L^2(\mathbb T)$ satisfy $T_E^\sharp g=0$.
	Then $\mathcal O_E^*g\in\ker\Pi_E^c
	=\operatorname{span}\{c_E\}$, so
	$\mathcal O_E^*g=\alpha c_E$ for some $\alpha\in\mathbb C$.
	Put $q_E=\mathcal J_E1$. The identity \eqref{n:eq:anti-endpoint} gives
	$\mathcal O_E^*q_E=ic_E$. Hence
	\[
	\widetilde g=g-\frac{\alpha}{i}q_E
	\]
	satisfies $\mathcal O_E^*\widetilde g=0$.
	By Lemma~\ref{n:lem:exact-kernel}, there is
	$h\in\mathscr A^1$, with $h(0)=0$, such that
	$\widetilde g=\mathcal J_Eh$. Therefore
	\[
	g=\mathcal J_E\left(h+\frac{\alpha}{i}\right),
	\]
	where $h+\alpha/i\in\mathscr A^1$. This proves
	the reverse inclusion and hence the exact kernel identity.

(2)	Suppose $h\in\mathscr A^{1/2}$ and $\mathcal J_Eh=0$.
	Put $u=\mathcal V_Eh$. By the mapping properties of the
	transmutation and Lemma~\ref{n:lem:transmutation},
	\[
	u\in H^1(\Omega),\qquad
	(-\Delta-E)u=0,\qquad \partial_\nu u=0
	\]
	in the weak sense. Thus $u$ is zero or a Neumann eigenfunction
	at energy $E$. Since $\Omega$ is smooth, elliptic regularity gives
	$u\in C^\infty(\overline\Omega)$.
	
	By \eqref{n:eq:Vekua-boundary} with $s=1/2$,
	$((\mathcal V_E-I)h)\circ\gamma\in H^{3/2}(\mathbb T)$.
	Since $u\circ\gamma$ is smooth and
	\[
	u\circ\gamma=h\circ\gamma
	+((\mathcal V_E-I)h)\circ\gamma,
	\]
	we obtain $h\circ\gamma\in H^{3/2}(\mathbb T)$.
	In particular, $h\in\mathscr A^1$ and $h(0)$ is well-defined.
	
	The first endpoint identity gives
	\[
	0=\mathcal O_E^*\mathcal J_Eh=ic_Eh(0).
	\]
	Since $c_E\ne0$, we have $h(0)=0$. The second endpoint identity
	then yields $u\circ\gamma=0$. Together with the zero Neumann datum, this gives zero Cauchy data for $u$, so uniqueness for
	the Helmholtz equation implies $u=0$. Finally, injectivity of
	$\mathcal V_E$ gives $h=0$. Thus $\mathcal J_E$ is injective.

(3)	At nonresonant energies, assertion~(1) of
	Lemma~\ref{n:lem:principal} gives the bounded self-adjoint operator
	\[
	\widehat P_E=\Lambda^{1/2}\mathcal P_E\Lambda^{1/2}
	=4\Pi_++C_E
	\]
	on $L^2(\mathbb T)$. Hence
	\[
	\mathcal P_E
	=\Lambda^{-1/2}\widehat P_E\Lambda^{-1/2}:X\to X^*
	\]
	is bounded and Hermitian.
	
	It remains to prove the annihilation identity. Let
	$h\in\mathscr A^1$, put $g=\mathcal J_Eh$, and write
	$h_0=h(\gamma(0))$. The function $\mathcal V_Eh$ solves
	the Helmholtz equation with boundary value
	$(\mathcal V_Eh)\circ\gamma$ and parametrized Neumann datum $g$.
	At a nonresonant energy, uniqueness of the Neumann problem gives
	\[
	\mathcal N(E)g=(\mathcal V_Eh)\circ\gamma.
	\]
	Using \eqref{n:eq:anti-endpoint},
	\[
	\mathcal O_E^*g=ic_Eh_0,
	\qquad
	\mathcal N(E)g=h_0\mathcal O_Ee_0-i\mathcal T_Eg.
	\]
	It follows that
	\[
	\begin{aligned}
		\mathcal A_Eg
		&=2h_0\mathcal O_Ee_0-2i\mathcal T_Eg
		+i(\mathcal T_E-\mathcal T_E^*)g\\
		&=2h_0\mathcal O_Ee_0-i(\mathcal T_E+\mathcal T_E^*)g\\
		&=2h_0\mathcal O_Ee_0-i\mathcal O_E\mathcal O_E^*g\\
		&=h_0\mathcal O_E(2e_0+c_E)
		=h_0\mathcal O_Es_E.
	\end{aligned}
	\]
	Here $2e_0+c_E=(I+V_E^*)e_0=s_E$. On the other hand,
	\[
	\begin{aligned}
		\mathcal O_EB_E\mathcal O_E^*g
		=ih_0\mathcal O_EB_Ec_E
		=ih_0\mathcal O_E(is_E) =-h_0\mathcal O_Es_E.
	\end{aligned}
	\]
	Therefore $\mathcal P_E\mathcal J_Eh=0$ for $h\in\mathscr A^1$.
	By density of $\mathscr A^1$ in $\mathscr A^{1/2}$ and
	boundedness of $\mathcal J_E$ and $\mathcal P_E$, this identity
	extends to every $h\in\mathscr A^{1/2}$. This completes the proof.
\end{proof}

\section{Fredholm reduction and one-sided Cayley estimates}
\label{sec:fredholm-cayley}

The preceding section established the principal Fourier structure of the
corrected boundary form and identified the exact kernel of the projected
observation. We now use these properties to construct a fixed complement
of the resonant directions, prove coercivity on that complement, and transfer the resulting estimate to the Cayley spectrum.

Define the normalized transmutation operator
\[
\widehat J_E
=\Lambda^{-1/2}\mathcal J_E\Lambda^{-1/2}: \mathcal H_{\leq0}\longrightarrow L^2(\mathbb T).
\]
By \eqref{n:eq:Jek-bound}, it has the decomposition
\begin{equation}\label{n:eq:normalized-J}
\widehat J_E 
=\iota_{\le0}+K_E^{\mathrm{tr}},
\end{equation}
where $\iota_{\le0}:
\mathcal H_{\le0}\hookrightarrow L^2(\mathbb T)$ 
is the canonical inclusion,  while $K_E^{\mathrm{tr}}$ is compact and norm-continuous in $E$.
Indeed, the Fourier multiplier $\Lambda^{-1/2}|D|\Lambda^{-1/2}$
differs from the natural inclusion $\iota_{\le0}$ by a compact
diagonal operator, while the remaining term
$\Lambda^{-1/2}(\mathcal J_E-|D|)\Lambda^{-1/2}$ maps
$\mathcal H_{\le0}$ boundedly into $H^1(\mathbb T)$ and is therefore
compact as an operator into $L^2(\mathbb T)$. 

\subsection{Complementary coordinates and resonance constraints}

Fix $E_0>0$ and a local cut as in
Lemma~\ref{n:lem:cut}. Let $\mathcal I$ be a sufficiently
small neighborhood of $E_0$ containing no
other positive Neumann eigenvalue.
Set $m=0$ if $E_0$ is nonresonant; otherwise,
let $m$ be its Neumann multiplicity and put
\[
X_0=\bigcap_{j=1}^m
\ker\bigl[g\mapsto\langle g,h_j\rangle_{X,X^*}\bigr].
\]
For $m=0$, set $X_0=X$.

Let $\iota_+:\mathcal H_+\to L^2(\mathbb T)$ be the natural inclusion
and consider
\[
T_0(a,z)=\widehat J_{E_0}a+\iota_+z,
\qquad
(a,z)\in\mathcal H_{\le0}\oplus\mathcal H_+.
\]
By \eqref{n:eq:normalized-J}, $T_0$ is the identity plus a compact operator, and thus is Fredholm of index zero. 
Let
\begin{equation}\label{eq:n:pi_+proj}
\pi_+:\mathcal H_{\leq 0}\oplus\mathcal H_+
\longrightarrow\mathcal H_+,
\qquad
\pi_+(a,z)=z
\end{equation}
be the canonical coordinate projection.
Since $\widehat J_E$ is injective by Lemma~\ref{n:lem:cut}(2),
the restriction
\[
\pi_+|_{\ker T_0}:\ker T_0\longrightarrow\mathcal H_+
\]
is injective: indeed, if $(a,0)\in\ker T_0$, then
$\widehat J_{E_0}a=0$, hence $a=0$.

Since $T_0$ is Fredholm of index zero, its range is
closed and
\[
\dim\ker T_0
=
\dim(\operatorname{ran}T_0)^\perp<\infty.
\]
Choose an isomorphism $G:\ker T_0\longrightarrow
(\operatorname{ran}T_0)^\perp$. 
Since $\pi_+|_{\ker T_0}$ is injective, we may define
a finite-rank operator $F:\mathcal H_+\longrightarrow
(\operatorname{ran}T_0)^\perp$ by
\[
F(\pi_+x)=Gx,\qquad x\in\ker T_0,
\]
and extend it by zero on the orthogonal complement
of $\pi_+(\ker T_0)$ in $\mathcal H_+$.
Thus
\[
F\pi_+|_{\ker T_0}=G,
\]
so that $F\pi_+$ maps $\ker T_0$ isomorphically
onto $(\operatorname{ran}T_0)^\perp$.

We claim that $T_0+F\pi_+$ is invertible.
To see this, first suppose $(T_0+F\pi_+)(a,z)=0$. 
Since
\[
T_0(a,z)\in\operatorname{ran}T_0,
\qquad
F\pi_+(a,z)\in(\operatorname{ran}T_0)^\perp,
\]
the orthogonality of these two subspaces implies
\[
T_0(a,z)=0,
\qquad
F\pi_+(a,z)=0.
\]
Thus $(a,z)\in\ker T_0$. By the injectivity of
$F\pi_+|_{\ker T_0}$, we conclude that $(a,z)=0$. Thus $T_0+F\pi_+$ is injective. Moreover,
$F\pi_+$ is finite rank, so $T_0+F\pi_+$ is
a finite-rank perturbation of the Fredholm operator
$T_0$ and hence is Fredholm of index zero.
Its injectivity therefore implies surjectivity.
Consequently, $T_0+F\pi_+$ is boundedly invertible.


Since finite Fourier sums are dense in both $\mathcal H_+$
and $L^2(\mathbb T)$, and $F$ has finite rank, we may
approximate $F$ in operator norm by a finite-rank operator
\[
\widetilde F:\mathcal H_+\longrightarrow L^2(\mathbb T)
\]
whose input and output vectors are finite Fourier sums.
Choosing the approximation sufficiently close, the
operator $T_0+\widetilde F\pi_+$ remains invertible. 
Set $R=\iota_++\widetilde F$. 
Then the operator
\[
\mathfrak B_E:
\mathcal H_{\leq0}\oplus\mathcal H_+
\longrightarrow L^2(\mathbb T),\qquad  
\mathfrak B_E(a,z)=\widehat J_Ea+Rz
\]
is invertible at $E=E_0$. Since $\widehat J_E$
depends continuously on $E$ in operator norm,
$\mathfrak B_E$ remains invertible throughout a
sufficiently small neighborhood of $E_0$.
Moreover, $\mathfrak B_E^{-1}$ depends continuously
on $E$ in operator norm.

For nonresonant $E\in \mathcal I$, define the reduced boundary form, and for every $E\in \mathcal I$ define the reduced observation operator, respectively, by
\[
\mathscr R_E=R^*\widehat P_ER,
\qquad
\mathscr S_E=T_E^\sharp\Lambda^{1/2}R.
\]
If $E_0=\mu$ is resonant, put
\[
\eta_j=R^*\Lambda^{1/2}h_j,
\qquad
Z=\{z\in\mathcal H_+:\langle z,\eta_j\rangle=0,
\ 1\le j\le m\}.
\]
If $E_0$ is nonresonant, set $m=0$ and $Z=\mathcal H_+$.
In either case let $\Pi_Z$ denote the orthogonal projection onto $Z$.
 
\begin{lemma}
	\label{n:lem:chart}
	On the neighborhood $\mathcal I$, the following hold.
	 
	\begin{enumerate}[(1)]
						\item For every nonresonant $E\in \mathcal I$,
		\begin{equation}\label{n:eq:reduced-pole}
			\mathscr R_E
			=4I-\frac{2}{E-E_0}
			\sum_{j=1}^m
			\eta_j\langle\,\cdot\,,\eta_j\rangle
			+\mathscr C_E,
		\end{equation}
		where the sum is understood to be empty if
		$E_0$ is nonresonant. The remainder $\mathscr C_E$
		is compact, has the regularizing properties of
		Lemma~\ref{n:lem:principal}, and extends
		norm-continuously across $E_0$.
		
		\item If $E_0=\mu$ is resonant, then
		\[
		\operatorname{codim}Z=m,
		\qquad
		Z^\perp\subset C^\infty(\mathbb T),
		\]
		and the chart identifies the resonance
		compatibility condition with $z\in Z$:
		\[
		\Lambda^{1/2}\mathfrak B_\mu(a,z)\in X_0
		\quad\Longleftrightarrow\quad z\in Z.
		\]
	\end{enumerate}
\end{lemma}

\begin{proof}
	We first record the reduced-operator properties. Since $R$ is the
	positive-mode inclusion plus a finite-rank operator with finite Fourier
	input and output vectors, $R$ and $R^*$ are bounded on every fixed
	Sobolev scale. Using \eqref{n:eq:normalized},
at nonresonant energies,
	\[
	\mathscr R_E=4R^*\Pi_+R+R^*C_ER=4I+\text{compact},
	\]
	where the compact remainder has the stated regularizing properties.
	The same argument applies to the pole-subtracted part at a resonance.
	Also $\mathscr S_E=T_E^\sharp\Lambda^{1/2}R$ is  	norm-continuous, because $T_E^\sharp:X\to\HH$ is  	norm-continuous and $\Lambda^{1/2}R:\mathcal H_+\to X$ is bounded.
	
	Now suppose  $E_0=\mu$ has multiplicity $m$. We  first prove  the
linear 	independence of the $\eta_j$. Let
	\[
	h_\alpha=\sum_{j=1}^m\alpha_jh_j,
	\qquad f_\alpha=\Lambda^{1/2}h_\alpha,
	\]
	and suppose $\sum_j\alpha_j\eta_j=0$. Then $R^*f_\alpha=0$.
	On the other hand, Green's identity at $E_0=\mu$ gives
	\[
	\langle \mathcal J_\mu h,h_\alpha\rangle_{X,X^*}=0,
	\qquad h\in\mathscr A^{1/2}.
	\]
	Equivalently, $f_\alpha$ is orthogonal to
	$\operatorname{ran}\widehat J_\mu$. It is also orthogonal to
	$\operatorname{ran}R$. Since $\mathfrak B_\mu$ is onto,
	$f_\alpha=0$, hence $h_\alpha=0$. The boundary traces of the
	Neumann eigenfunctions are linearly independent, so every $\alpha_j=0$.
	Thus $\dim Z^\perp=m$. Each $\eta_j$ is smooth because
	$h_j$ is smooth and $R^*$ is the positive Fourier projection plus a
	finite-rank operator with finite Fourier vectors.
	
	For $a\in\mathcal H_{\le0}$ and $z\in\mathcal H_+$,
	\[
	\begin{aligned}
		\langle \Lambda^{1/2}\mathfrak B_\mu(a,z),h_j\rangle_{X,X^*}
		=\langle \widehat J_\mu a+Rz,\Lambda^{1/2}h_j\rangle_{L^2} =\langle z,\eta_j\rangle.
	\end{aligned}
	\]
	This gives the coordinate description of $X_0$.
	Finally, applying $R^*(\cdot)R$ to the pole
expansion \eqref{n:eq:pole} in
Lemma~\ref{n:lem:principal}(2), and using
$\eta_j=R^*\Lambda^{1/2}h_j$, yields
\eqref{n:eq:reduced-pole}. If $z\in Z$, every coefficient
	$\langle z,\eta_j\rangle$ vanishes. Hence the pole operator itself
	annihilates $Z$, and the compression $\Pi_Z\mathscr R_E|_Z$
	extends across $\mu$ without taking a singular limit. This completes the proof.
\end{proof}

\subsection{Injectivity on the complementary subspace}

\begin{lemma}
	\label{n:lem:injective-reduced}
	The restriction $\mathscr S_{E_0}|_Z$ is injective.  
\end{lemma}
\begin{proof}
	Let $z\in Z$ satisfy $\mathscr S_{E_0}z=0$, and put
	\[
	g=\Lambda^{1/2}Rz\in X.
	\]
	By Lemma~\ref{n:lem:chart}, $g\in X_0$ when $E_0$ is resonant; at a
	nonresonant energy there is no compatibility restriction. Moreover,
	$T_{E_0}^\sharp g=0$.
	
	For a Herglotz wave of energy $E$, write $g_a(E)$ and $h_a(E)$ for
	its parametrized Neumann datum and boundary value, and let $v_a(E)$
	be its initial transport vector. The endpoint identities and the
	Volterra identity give, away from resonance,
	\[
	\mathcal P_Eg_a(E)=\mathcal O_E\xi_a(E),
	\quad
	\xi_a(E)=\sqrt2\big[(I+V_E^*)+iB_E(V_E^*-I)\big]v_a(E).
	\]
	The vector $\xi_a(E)$ belongs to $c_E^\perp$. Indeed, using
	$B_Ec_E=is_E$ and the linearity in the first slot,
	\[
	\begin{aligned}
		\frac1{\sqrt2}\langle \xi_a(E),c_E\rangle
		&=\langle v_a(E),(I+V_E)c_E\rangle
		+i\langle (V_E^*-I)v_a(E),B_Ec_E\rangle\\
		&=\langle v_a(E),(V_E^*-V_E)e_0\rangle
		+\langle v_a(E),(V_E-V_E^*)e_0\rangle=0.
	\end{aligned}
	\]
	Thus $\mathcal O_E\xi_a(E)$ is periodic and belongs to $H^1(\mathbb T)$.

	If $E_0=\mu$ is a Neumann eigenvalue of
	multiplicity $m$, Lemma~\ref{n:lem:principal}(2)
	gives the operator-norm Laurent expansion
	in $\mathcal L(X,X^*)$:
	\[
	\mathcal P_E
	=-\frac2{E-\mu}
	\sum_{j=1}^m h_j
	\langle\,\cdot\,,h_j\rangle_{X,X^*}
	+\mathcal P_{\mathrm{reg}}(E),
	\]
	where $\mathcal P_{\mathrm{reg}}(E)$ extends
	continuously across $\mu$. 
	The residue is Hermitian. Since $\mathcal P_E$
	is Hermitian for real $E\ne\mu$, the finite-part
	operator $\mathcal P_{\mathrm{reg}}(E)$ is also
	Hermitian for real $E\ne\mu$. Passing to the
	operator-norm limit shows that $
	\mathcal P_{\mathrm{reg}}(\mu):X\longrightarrow X^*$ 
	is Hermitian.
	
	Fix a Herglotz density $a$, and write
	$g_a(E)$ and $u_a(E)$ for its parametrized
	Neumann datum and interior wave, respectively.
	The boundary identity established above gives
	\[
	\mathcal P_Eg_a(E)=\mathcal O_E\xi_a(E),
	\]
	where $\xi_a(E)\in c_E^\perp$. 
	Green's identity gives
	\[
	\langle g_a(E),h_j\rangle_{X,X^*}
	=(\mu-E)
	\langle u_a(E),\phi_j\rangle_{L^2(\Omega)}.
	\]
	Substituting this into the Laurent expansion,
	we obtain
	\[
	\begin{aligned}
		\mathcal P_{\mathrm{reg}}(E)g_a(E)
		= \mathcal O_E\xi_a(E) -2\sum_{j=1}^m
		h_j\langle u_a(E),\phi_j\rangle_{L^2(\Omega)}.
	\end{aligned}
	\]
	All terms depend continuously on $E$ for a fixed
	Herglotz density. Letting $E\to\mu$ gives the
	finite-part identity
	\begin{equation}\label{n:eq:resonant-finite-part}
		\begin{aligned}
			\mathcal P_{\mathrm{reg}}(\mu)g_a(\mu)
			= \mathcal O_\mu\xi_a(\mu) -2\sum_{j=1}^m
			h_j\langle u_a(\mu),\phi_j\rangle_{L^2(\Omega)}.
		\end{aligned}
	\end{equation}
	Moreover, $g_a(\mu)\in X_0$ by the Neumann
	compatibility conditions.
	
	We now use this identity on the compatibility
	space. Let $g\in X_0$ satisfy
	$T_\mu^\sharp g=0$. Pairing
	\eqref{n:eq:resonant-finite-part} with $g$,
	the finite-rank term vanishes because
	$\langle g,h_j\rangle_{X,X^*}=0$. The observation
	term   vanishes since
	\[
	\begin{aligned}
		\langle g,\mathcal O_\mu\xi_a(\mu)\rangle_{X,X^*}
		 =\langle T_\mu^\sharp g,\xi_a(\mu)\rangle_{\mathscr H}
		 =0.
	\end{aligned}
	\]
	Here we used $\xi_a(\mu)\in c_\mu^\perp$. 
	Thus
	\[
	\langle g,\mathcal P_{\mathrm{reg}}(\mu)
	g_a(\mu)\rangle_{X,X^*}=0
	\]
	for every Herglotz density $a$. 
	By the density statement \eqref{n:eq:herglotz-density},
	the compatible Herglotz normal data are dense in
	$X_0$. Since $\mathcal P_{\mathrm{reg}}(\mu)$
	is bounded, we conclude that
    \[
\langle\widetilde g,
\mathcal P_{\mathrm{reg}}(\mu)g\rangle_{X,X^*}
=\overline{\langle g,\mathcal P_{\mathrm{reg}}(\mu)
\widetilde g\rangle_{X,X^*}}=0,
\qquad \widetilde g\in X_0.
\]

At a nonresonant $E_0$, the sum is empty and the formula becomes
\begin{equation}\label{n:eq:physical-regular-nonres}
    \mathcal P_{E_0}g_a(E_0)
    =\mathcal O_{E_0}\xi_a(E_0).
\end{equation}
By setting 
$\mathcal P_{\mathrm{reg}}(E_0):=\mathcal P_{E_0}$ we get the same formula $\langle \widetilde g,\mathcal P_{\mathrm{reg}}(E_0)g\rangle_{X,X^*}=0$ for all $\widetilde g\in X_0$.

In either case, define
\[
\mathscr R_{\mathrm{reg}}(E_0)
:=R^*\Lambda^{1/2}\mathcal P_{\mathrm{reg}}(E_0)
\Lambda^{1/2}R.
\] 
and take $\widetilde g=\Lambda^{1/2}Rw$ for $w\in Z$. 
Lemma~\ref{n:lem:chart}
	implies that $\widetilde g \in X_0$.
	Hence
	\[
	\langle w,\mathscr R_{\mathrm{reg}}(E_0)z\rangle
	=
	\langle\Lambda^{1/2}Rw,
	\mathcal P_{\mathrm{reg}}(E_0)\Lambda^{1/2}Rz
	\rangle_{X,X^*}=0.
	\]
	Consequently, $
	\Pi_Z\mathscr R_{\mathrm{reg}}(E_0)z=0$. 
	 Write $\mathscr R_{\mathrm{reg}}(E_0)=4I+C$. Then
	\begin{equation}\label{n:eq:bootstrap}
		4z=-\Pi_ZCz.
	\end{equation}
	
	By Lemma~\ref{n:lem:principal}(1)--(2),
	$C:H^t\to H^{t+1/4}$ for $t=0,1/4$.
	Since $\Pi_Z-I$ is finite rank with smooth range,
	\eqref{n:eq:bootstrap} implies successively
	$z\in H^{1/4}$ and $z\in H^{1/2}$.
	As $R-\iota_+$ has finite Fourier input and output
	vectors, we conclude that
	\[
	g=\Lambda^{1/2}Rz\in L^2(\T).
	\]

	We may now apply  Lemma~\ref{n:lem:cut}(1) to conclude that $g=\mathcal J_{E_0}h$ for some $h\in\mathscr A^1$. After normalization,
	\[
	Rz=\Lambda^{-1/2}g
	=\widehat J_{E_0}(\Lambda^{1/2}h).
	\]
	Thus $\mathfrak B_{E_0}(\Lambda^{1/2}h,-z)=0$. Since the chart is
	invertible, $z=0$. This proves the lemma.
\end{proof}

\subsection{The one-sided Cayley estimate}

We now combine the preceding lemmas with the
boundary factorization \eqref{n:eq:factor}
to obtain the required one-sided Cayley estimate.

\begin{proposition}
	\label{n:prop:rank-bound}
	If $E_0>0$ is nonresonant, there are $A>0$ and a neighborhood of
	$E_0$ on which $\mathcal K_E\le AI$. If $E_0=\mu>0$ is a Neumann
	eigenvalue of multiplicity $m$, there are $A>0$ and $a>0$ such that
	\begin{equation}\label{n:eq:rank-bound}
		\operatorname{rank}\mathbf1_{(A,\infty)}(\mathcal K_E)\le m,
		\qquad 0<|E-\mu|<a.
	\end{equation}
	Only nonresonant energies occur in the resonant estimate.
\end{proposition}
\begin{proof} 
    Consider 
    \[
    H_0:=\Pi_Z(4I+\mathscr C_{E_0})|_Z,
    \qquad
    S_0:=\mathscr S_{E_0}|_Z.
    \]
    By Lemma~\ref{n:lem:chart}, $H_0=4I+C_0$ with
    $C_0$ compact and self-adjoint, while
    Lemma~\ref{n:lem:injective-reduced} shows that $S_0$ is injective.
    Writing $C_0=(C_0)_+-(C_0)_-$ with compact nonnegative parts,
    we have
    \[
    \langle H_0z,z\rangle+\|(C_0)_-^{1/2}z\|^2
    \ge4\|z\|^2.
    \]
    Thus the form associated with $H_0$ is compactly elliptic.
    The compact-ellipticity theorem of Arendt--ter Elst--Kennedy--Sauter
    \cite[Lemma~4.12]{ArendtTerElstKennedySauter2014} therefore gives
    $A_0>0$ and $\varepsilon>0$ such that
    \[
    H_0+A_0S_0^*S_0\ge\varepsilon I_Z.
    \]
    By norm-continuity of the reduced operators and the fact that the
    resonant pole vanishes identically on $Z$, after shrinking the
    neighborhood of $E_0$ we obtain
    \begin{equation}\label{n:eq:reduced-bound}
		\langle\mathscr R_Ez,z\rangle
		\ge -A_0\|\mathscr S_Ez\|^2,
		\qquad z\in Z,
	\end{equation}
	for all nearby nonresonant energies.

	For $g\in X$, write 
	\[
	(\alpha_E(g),z_E(g))
	:=\mathfrak B_E^{-1}\Lambda^{-1/2}g
	\in\mathcal H_{\leq0}\oplus\mathcal H_+.
	\]
	 By the definition of the chart, we have the
	unique decomposition
	\[
	\Lambda^{-1/2}g
	=\widehat J_E\alpha_E(g)+Rz_E(g).
	\]
	Since $\mathcal P_E\mathcal J_E=0$ and
	$\mathcal P_E$ is Hermitian, the mixed terms vanish, and
	\[
	\langle g,\mathcal P_Eg\rangle_{X,X^*}
	=\langle z_E(g),\mathscr R_Ez_E(g)\rangle,
	\qquad
	T_E^\sharp g=\mathscr S_Ez_E(g).
	\]
	By definition, $z_E(g)=\pi_+\mathfrak B_E^{-1}\Lambda^{-1/2}g$, 
	where $\pi_+$ denotes the projection \eqref{eq:n:pi_+proj}. In particular, the map $z_E:X\longrightarrow\mathcal H_+$ is bounded and onto. 
	Define the $m$ coordinate functionals
	\[
	\ell_{j,E}(g)
	:=\langle z_E(g),\eta_j\rangle,
	\qquad 1\leq j\leq m.
	\]
	Then $z_E(g)\in Z$ if and only if all these functionals
	vanish. They are linearly independent on $X$.
	At the reference energy $E=\mu$ they
	are the Neumann compatibility conditions; for $E\ne\mu$
	they are the fixed-coordinate constraints associated with $Z$. They remain independent on $L^2$: finite Fourier vectors $z$
	give $Rz$ with finite Fourier support, so
	$g=\Lambda^{1/2}Rz$ belongs to $L^2$, and such $z$ are dense in
	$\mathcal H_+$.
	For $g\in L^2$ satisfying these conditions, \,\eqref{n:eq:reduced-bound}
	and $\mathcal P_E=\mathcal A_E+\mathcal O_EB_E\mathcal O_E^*$ give
	\begin{equation}\label{n:eq:boundary-ineq}
		\begin{aligned}
			\langle\mathcal A_Eg,g\rangle
			\ge-A_0\|T_E^\sharp g\|^2
			-\|B_E\|\|\mathcal O_E^*g\|^2 \ge-(A_0+\|B_E\|)\|\mathcal O_E^*g\|^2.
		\end{aligned}
	\end{equation}
	The norms $\|B_E\|$ are uniformly bounded on the chosen neighborhood.
	
	Choose $A>A_0+\sup_E\|B_E\|$. Suppose  for contradiction that
	$\operatorname{rank}\mathbf1_{(A,\infty)}(\mathcal K_E)>m$. 
	Since $\mathcal K_E$ has compact resolvent, its spectral subspace
	above $A$ contains an $(m+1)$-dimensional subspace spanned by
	orthonormal eigenvectors. By the exact range identity in
	\eqref{n:eq:range-K}, each of these eigenvectors has a Herglotz
	normal-data preimage. 
	Choose preimages $g_1,\ldots,g_{m+1}$; they
	are linearly independent because their images under $\mathcal O_E^*$
	are independent. The $m$ complementary-coordinate functionals therefore have a
	nonzero common kernel on their span. Choose a nonzero Herglotz datum
	$g$ in this kernel. Then $z_E(g)\in Z$ and
	$v=\mathcal O_E^*g\ne0$. The factorization gives
	\[
	\langle\mathcal A_Eg,g\rangle
	=-\langle\mathcal K_Ev,v\rangle
	<-A\|v\|^2,
	\]
	contradicting \,\eqref{n:eq:boundary-ineq}. This proves
	\eqref{n:eq:rank-bound}. When $m=0$, the same argument excludes
	all spectrum above $A$ on a neighborhood of $E_0$.
\end{proof}

\section{The phase index}\label{sec:neumann-count}

For $z\in\mathbb S^1\setminus\{1\}$, let
$\Argm z\in(-2\pi,0)$ denote its negative
argument. For nonresonant $E>0$, define
\begin{equation}\label{n:eq:negative-phase-definition}
	\Phi_-(E)=
	\sum_{z\in\sigma_p(U_E)\setminus\{1\}}
	\Argm z,
\end{equation}
where eigenvalues are counted with multiplicity.
By the argument in the proof of
Proposition~\ref{n:prop:abstract-count},
using Proposition~\ref{n:prop:rank-bound},
the sum in
\eqref{n:eq:negative-phase-definition}
converges absolutely. Moreover,
\eqref{n:eq:energy-det} gives
\begin{equation}\label{n:eq:integer-intro}
	M(E)=
	\frac{E|\Omega|/2-\Phi_-(E)}{2\pi}
	\in\mathbb Z.
\end{equation}
It remains to verify the initial-index
condition in Proposition~\ref{n:prop:abstract-count}.

In what follows we fix a conformal boundary parametrization, and set
\[
q_E:=\mathcal J_E1,\qquad
a_E:=\langle \mathcal A_Eq_E,q_E\rangle_{L^2(\mathbb T)},
\]
\begin{lemma}
	\label{lem:n:low-energy-estimate}
There exists  $E_*\in(0,\mu_1(\Omega))$  such that, for
$0<E<E_*$,	
\begin{equation}\label{eq:low-energy-aE}
	a_E=-2E|\Omega|+o(E).
\end{equation}
In particular,  there exists $c_*>0$ such that $a_E\le -c_*E <0$
for all sufficiently small $E>0$.
\end{lemma}
\begin{proof}
	  Put $b_E=\mathcal A_Eq_E$. 	
	Write $c_E=(V_E^*-I)e_0, s_E=(I+V_E^*)e_0$ as in Section \ref{sec:neumann-fredholm}.
	Since $0<E<\mu_1(\Omega)$, the energy $E$ is
	not a Neumann eigenvalue. By \eqref{n:eq:fixed}, $
	\ker(V_E-I)=\{0\}$. 
	Consequently, $c_E\ne0$: otherwise,
	$V_E^*e_0=e_0$, and hence $V_Ee_0=e_0$,
	a contradiction. Thus the cut correction of
	Section~\ref{sec:neumann-fredholm} is well-defined
	for the fixed boundary parametrization.   Then we have  
	\[
	\mathcal O_E^*q_E=ic_E,
	\qquad
	b_E=\mathcal O_Es_E, 
	\]
	where the first equation follows from 	\eqref{n:eq:anti-endpoint}, while the second follows from   Lemma~\ref{n:lem:cut}(3) and \eqref{n:eq:BEcEisE}: 
	\[
	0=\mathcal P_Eq_E
	=\mathcal A_Eq_E+\mathcal O_EB_E\mathcal O_E^*q_E
	=b_E-\mathcal O_Es_E.
	\] 
	Therefore, 
	\[
	\begin{aligned}
		a_E
		=\langle b_E,q_E\rangle
		=\langle s_E,\mathcal O_E^*q_E\rangle
		=\langle (I+V_E^*)e_0,
		i(V_E^*-I)e_0\rangle
		=2\operatorname{Im}\langle V_Ee_0,e_0\rangle.
	\end{aligned}
	\]
	On the other hand, by Proposition~\ref{n:prop:energy}(3),
	\[
	\partial_EV_E\big|_{E=0}
	=-iL_0=-i\frac{|\Omega|}{2}D_2.
	\]
	Since $V_0=I$, we obtain $	V_E=I-\frac{iE|\Omega|}{2}D_2+o(E)$ and thus, in view of   $D_2e_0=2e_0$,
	\begin{equation*}
		a_E= 2 \operatorname{Im}\langle V_Ee_0,e_0\rangle
		=-2E|\Omega|+o(E).
	\end{equation*} 
	This proves the assertion.
\end{proof}

\begin{lemma}
	\label{n:lem:initial}
	For every bounded smooth simply connected planar domain $\Omega$, there exists $E_0>0$ such that for all $0<E<E_0$,
	\begin{equation}\label{n:eq:initial}
		\frac{E|\Omega|/2-\Phi_-(E)}{2\pi}=1.
	\end{equation}
\end{lemma} 
\begin{proof}
Work with $0<E<\mu_1(\Omega)$ and the fixed
conformal boundary parametrization. Put
\[
q_E=\mathcal J_E1,\qquad
b_E=\mathcal A_Eq_E,\qquad
a_E=\langle b_E,q_E\rangle.
\]
By \eqref{eq:low-energy-aE}, we have $a_E<0$ for
sufficiently small $E>0$.

	Since $\mathcal P_E\mathcal J_Eh=0$ for
	$h\in\mathscr A^1$, the same identities \eqref{n:eq:anti-endpoint}  and \eqref{n:eq:BEcEisE} also give
	\[
	\begin{aligned}
		\mathcal A_E\mathcal J_Eh
		=-\mathcal O_EB_E\mathcal O_E^*
		\mathcal J_Eh
		=-i h(0)\mathcal O_EB_Ec_E
		=h(0)\mathcal O_Es_E
		=h(0)b_E.
	\end{aligned}
	\]
	In particular, since $\mathcal A_E$ is self-adjoint,
	\[
	\begin{aligned}
		\langle\mathcal J_Eh,b_E\rangle
		=\langle\mathcal A_E\mathcal J_Eh,q_E\rangle
		=h(0)\langle b_E,q_E\rangle
		=h(0)a_E.
	\end{aligned}
	\] 
	Thus if we define the self-adjoint Schur complement
	\begin{equation}\label{n:eq:small-Schur}
		\mathcal C_E^{\mathrm{sc}}
		=\mathcal A_E-a_E^{-1}
		b_E\langle\,\cdot\,,b_E\rangle,
	\end{equation}
	then we get 
	\[
	\mathcal C_E^{\mathrm{sc}}\mathcal J_Eh=0,
	\qquad h\in\mathscr A^1.
	\]
	In particular, $\mathcal C_E^{\mathrm{sc}}q_E=0$. 
	
	On the other hand, by Lemma~\ref{n:lem:positive-small}, for sufficiently
	small $E>0$,
	\begin{equation}\label{n:eq:small-positive}
		\begin{aligned}
			\langle\mathcal C_E^{\mathrm{sc}}g_+,g_+\rangle
		      =
			\left\langle
			(4I+\mathcal E_E^+)D_+^{-1/2}g_+,
			D_+^{-1/2}g_+
			\right\rangle,  
			\qquad \forall  g_+\in\mathcal H_+,
		\end{aligned}
	\end{equation}
	where $\mathcal E_E^+$ is a bounded self-adjoint operator with	$\|\mathcal E_E^+\|=O(E)$. 
	Thus the quadratic form of $\mathcal C_E^{\mathrm{sc}}$
	is nonnegative on $\mathcal H_+$.
	
\noindent 	{\bf Claim:} The space $\mathcal H_+$ together with a subspace of $\ker\mathcal C_E^{\mathrm{sc}}$ spans  $L^2(\mathbb T)$. 
	
{\sl Proof of claim.}	For any 
	$g_-=\sum_{n<0}g_n\varphi_n\in\mathcal H_-$, 
	define $h_{g_-}\in\mathscr A^1$ by
	\[
	h_{g_-}\circ\gamma
	=
	\sum_{n<0}\frac{g_n}{|n|}
	\bigl(\varphi_n-\varphi_n(0)\bigr).
	\]
	Then $(h_{g_-}\circ\gamma)'=-ig_-$ and thus the map $g_-\mapsto h_{g_-}$ is bounded from $\mathcal H_-$ into
	$\mathscr A^1$. Moreover, 
	\[
	h_{g_-}(0)=0,\qquad
	|D|(h_{g_-}\circ\gamma)=g_-.
	\] 
	Hence, by \eqref{n:eq:Jek-bound},
	\[
	\mathcal J_Eh_{g_-}=g_-+O(E)g_-
	\quad\text{in }L^2(\mathbb T),
	\]
	where the error is uniform on $\mathcal H_-$.
	
	We also need the small $E$ limiting behavior of $q_E$. 
	By the transmutation formula \eqref{n:eq:Vekua}
	and the normalization
	$J^j1=\bar z^j/j!$, we have
	\[
	\begin{aligned}
		\mathcal V_E1(z)
		=\sum_{j=0}^{\infty}
		\frac{(-E/4)^j}{(j!)^2}|z|^{2j}
		=1-\frac E4|z|^2+O(E^2).
	\end{aligned}
	\]
	Since 	$q_E=\mathcal J_E1$ is the parametrized
	Neumann datum of $\mathcal V_E1$,  
	\[
	\frac{q_E}{E}
	\longrightarrow
	-\frac12\operatorname{Im}
	(\overline\gamma\gamma')
	\quad\text{in }L^2(\mathbb T).
	\]
	By the divergence theorem,
	\[
	\begin{aligned}
		\int_0^{2\pi}q_E(\theta)\,d\theta
		=-E\int_\Omega\mathcal V_E1\,dx
		=-E|\Omega|+O(E^2).
	\end{aligned}
	\]
	Writing $\varphi_0=(2\pi)^{-1/2}$ for the
	normalized constant Fourier mode, we therefore have
	\[
	\langle q_E,\varphi_0\rangle
	=-\frac{E|\Omega|}{\sqrt{2\pi}}+O(E^2).
	\]
	In particular, this coefficient is nonzero for
	sufficiently small $E>0$. Set $
	\zeta_E=\frac{q_E}{\langle q_E,\varphi_0\rangle}$. 
	Then $\langle\zeta_E,\varphi_0\rangle=1$, 
	and $\zeta_E$ converges in $L^2(\mathbb T)$
	to a vector $\zeta_0$ satisfying
	\[
	\langle\zeta_0,\varphi_0\rangle=1.
	\]
	
	Write $G_Eg_-:=\mathcal J_Eh_{g_-}$ for $g_-\in \mathcal H_-$. Consider the bounded operator
	\[
	\widetilde B_E
	=
	\Pi_+
	+G_E
	\Pi_-
	+\zeta_E\langle\,\cdot\,,\varphi_0\rangle,
	\]
	Since $\Pi_++\Pi_-=I-\Pi_0$, where $
	\Pi_0g=\langle g,\varphi_0\rangle\varphi_0$, 
	we get  
	\[ \left\|
		\widetilde B_E-
		\left[I+(\zeta_0-\varphi_0)
		\langle\,\cdot\,,\varphi_0\rangle\right]
		\right\|  \le
		\|G_E-I\|_{\mathcal H_-\to L^2}
		+\|\zeta_E-\zeta_0\|_{L^2}
		\longrightarrow0. 
	\]
	So we get 
	$\widetilde B_E\longrightarrow
	I+(\zeta_0-\varphi_0)
	\langle\,\cdot\,,\varphi_0\rangle$ in operator norm. Since $
	\langle\zeta_0-\varphi_0,\varphi_0\rangle=0$, 
	the rank-one operator $
	(\zeta_0-\varphi_0)
	\langle\,\cdot\,,\varphi_0\rangle$ 
	has square zero. In particular, 
	\[
	(I+(\zeta_0-\varphi_0)
	\langle\,\cdot\,,\varphi_0\rangle)^{-1}= I-(\zeta_0-\varphi_0)
	\langle\,\cdot\,,\varphi_0\rangle.
	\]
	It follows that $\widetilde B_E$ is invertible
	for sufficiently small $E>0$, i.e., every
	$g\in L^2(\mathbb T)$ has a unique preimage
	$f=\widetilde B_E^{-1}g$. As a consequence, any $g 
	\in L^2(\mathbb T)$ admits the unique representation
	\[
	g=\Pi_+f+ G_E\Pi_-f+\langle f,\varphi_0\rangle \zeta_E,
	\]
	where $\Pi_+f \in \mathcal H_+$, while  the last two terms belong to
$\ker\mathcal C_E^{\mathrm{sc}}$: write $g_-=\Pi_-f$, then $h_{g_-}(0)=0$ implies $G_Eg_-=\mathcal J_Eh_{g_-} \in\ker\mathcal C_E^{\mathrm{sc}}$; moreover, $q_E=\mathcal J_E1$ gives
$\mathcal C_E^{\mathrm{sc}}q_E=0$, and hence
$\zeta_E\in\ker\mathcal C_E^{\mathrm{sc}}$. 
  	{\sl This finishes the proof of the claim.}
 
	 By self-adjointness of $\mathcal C_E^{\mathrm{sc}}$
	 and the fact that
	 $G_Eg_-,t\zeta_E\in\ker\mathcal C_E^{\mathrm{sc}}$,
	 all mixed terms involving these two components vanish.
	 Thus, writing $g=g_++G_Eg_-+t\zeta_E$, where
$g_\pm=\Pi_\pm f$ and $t=\langle f,\varphi_0\rangle$,
we have
	 \[
	 \begin{aligned}
	 	\langle\mathcal C_E^{\mathrm{sc}}g,g\rangle
	 	=\langle\mathcal C_E^{\mathrm{sc}}g_+,g_+\rangle \geq0
	 \end{aligned}
	 \]
	 by \eqref{n:eq:small-positive}. Hence $
	 \mathcal C_E^{\mathrm{sc}}\geq0$. 
	 
	 Since
	 \[
	 \mathcal A_E
	 =\mathcal C_E^{\mathrm{sc}}
	 +a_E^{-1}b_E\langle\,\cdot\,,b_E\rangle,
	 \qquad a_E<0,
	 \]
	 the quadratic form of $\mathcal A_E$ is nonnegative
	 on the codimension-one subspace
	 \[
	 b_E^\perp
	 =\{f\in L^2(\mathbb T):
	 \langle f,b_E\rangle=0\}.
	 \]
	 Consequently, $\mathcal A_E$ has at most one
	 negative direction. On the other hand, since
	 $b_E=\mathcal A_Eq_E$,
	 \[
	 \langle\mathcal A_Eq_E,q_E\rangle
	 =\langle b_E,q_E\rangle=a_E<0.
	 \]
	 Thus $\mathcal A_E$ has at least one negative
	 direction. Hence we conclude that
	 \begin{equation}\label{n:eq:inertia-one}
	 	n_-(\mathcal A_E)=1.
	 \end{equation}
	 
	We now use the exact range identity
	\eqref{n:eq:range-K} and the factorization
	\eqref{n:eq:factor}. Suppose that
	$\mathcal K_E$ has two orthonormal
	 eigenvectors $v_1,v_2$ associated with positive eigenvalues $\lambda_1, \lambda_2$, i.e. 
	\[
	\mathcal K_Ev_j=\lambda_jv_j,
	\qquad \lambda_j>0,\quad j=1,2.
	\]
	By \eqref{n:eq:range-K}, there exist Herglotz
	normal data $g_1,g_2$ such that $\mathcal O_E^*g_j=v_j$ for $j=1,2$. 
	The vectors $g_1,g_2$ are linearly independent.
	Moreover, for every nonzero
	$g=\alpha_1g_1+\alpha_2g_2$, the factorization
	\eqref{n:eq:factor} gives
	\[
	\begin{aligned}
		\langle\mathcal A_Eg,g\rangle
		=-\langle\mathcal K_E\mathcal O_E^*g,
		\mathcal O_E^*g\rangle 
		=-\lambda_1|\alpha_1|^2
		-\lambda_2|\alpha_2|^2<0.
	\end{aligned}
	\]
	Thus $\mathcal A_E$ is strictly negative
	on 
	$\operatorname{span}\{g_1,g_2\}$, contradicting
	$n_-(\mathcal A_E)=1$. Hence
	\[
	\dim\mathbf1_{(0,\infty)}(\mathcal K_E)\mathscr H
	\leq1.
	\]
	
	To prove the reverse inequality, observe that
	the transmutation formula \eqref{n:eq:Vekua}
	and the normalization
	$J^j1=\overline z^{\,j}/j!$ give
	\[
	\begin{aligned}
		\mathcal V_E1(z)
		=\sum_{j=0}^\infty
		\frac{(-E/4)^j}{(j!)^2}|z|^{2j}
		=J_0(\sqrt E\,|z|)
		=\frac1{2\pi}\int_0^{2\pi}
		e^{-i\sqrt E\,\operatorname{Re}(ze^{-i\phi})}
		\,d\phi.
	\end{aligned}
	\]
	Thus $\mathcal V_E1$ is the Herglotz wave
	with constant density, and $q_E=\mathcal J_E1$
	is its parametrized Neumann datum. By
	\eqref{n:eq:anti-endpoint},
	\[
	\mathcal O_E^*q_E=ic_E.
	\]
	Moreover, $c_E\ne0$, since otherwise
	$V_Ee_0=e_0$, contradicting \eqref{n:eq:fixed}
	for $0<E<\mu_1(\Omega)$. 
	Applying the factorization \eqref{n:eq:factor}
	to $q_E$ gives
	\[
	\begin{aligned}
		\langle\mathcal K_E\mathcal O_E^*q_E,
		\mathcal O_E^*q_E\rangle
		=-\langle\mathcal A_Eq_E,q_E\rangle 
		=-a_E>0.
	\end{aligned}
	\]
	Thus the positive spectral subspace of $\mathcal K_E$
	is nontrivial. Since $\mathcal K_E$ has compact
	resolvent, it follows that it has a positive
	eigenvalue. Combining this with the preceding
	upper bound, we obtain
	\begin{equation}\label{n:eq:one-positive-cayley}
		\dim\mathbf1_{(0,\infty)}(\mathcal K_E)\mathscr H=1.
	\end{equation}
	
	We now compute the phase sum. By
	Proposition~\ref{n:prop:energy}(2) and $U_0=I$,
	\[
	\|U_E-I\|_{\mathcal S_1}\longrightarrow0
	\qquad(E\downarrow0).
	\]
	For sufficiently small $E>0$, we have
	$\|U_E-I\|<1$. Hence $
	\sigma(U_E)\subset\{z:|z-1|<1\}$, 
	so the principal logarithm $\log U_E$ is
	well-defined by holomorphic functional calculus.
	Since $\log z/(z-1)$ extends holomorphically
	across $z=1$, the factorization
	\[
	\log U_E=(U_E-I)\frac{\log U_E}{U_E-I}
	\]
	shows that $\log U_E$ is trace class and depends continuously on $E$ in trace-norm. 	
	By the Fredholm determinant identity and
	\eqref{n:eq:energy-det},
	\[
	\exp(\operatorname{tr}\log U_E)
	=\det\nolimits_F U_E
	=e^{iE|\Omega|/2}.
	\]
	Thus
	\[
	\operatorname{tr}\log U_E
	=iE|\Omega|/2+2\pi i k(E),
	\qquad k(E)\in\mathbb Z.
	\]
	The function $k(E)$ is continuous for sufficiently
	small $E\geq0$ and satisfies $k(0)=0$.
	Hence $k(E)=0$. Let $e^{i\theta_\ell}$, with
$\theta_\ell\in(-\pi,\pi)$, be the eigenvalues
of $U_E$ different from $1$, counted with
multiplicity. Then
\[
\operatorname{tr}\log U_E
=iE|\Omega|/2,
\qquad
\sum_\ell\theta_\ell=E|\Omega|/2.
\]
	  
	 Under the Cayley correspondence, positive principal eigenphases are exactly the phases associated with positive eigenvalues of $\mathcal K_E$. By
	 \eqref{n:eq:one-positive-cayley}, there is
	 exactly one positive principal eigenphase,
	 counted with multiplicity. 
	 For a negative principal eigenphase, the
	 principal argument agrees with $\operatorname{Arg}_-$.
	 For a positive principal eigenphase, passing
	 to $\operatorname{Arg}_-$ subtracts $2\pi$.
	 Thus exactly one subtraction occurs, and
	 \[
	 \begin{aligned}
	 	\Phi_-(E) =\sum_\ell\theta_\ell-2\pi =\frac{E|\Omega|}{2}-2\pi.
	 \end{aligned}
	 \]
	 This proves \eqref{n:eq:initial}.
\end{proof}

\section{Proof of the main theorem }\label{n:sec:lipschitz}

Now let $\Omega$ be a  Lipschitz Jordan domain. Choose a positively oriented rescaled 
arclength parametrization $\gamma:[0,2\pi]\to\partial\Omega$, based at zero. The coefficient in \eqref{n:eq:transport} lies in $L^\infty$, so the transport equation has a unique absolutely continuous unitary solution. Orientation-preserving bi-Lipschitz reparametrizations leave $V_E$ unchanged, while changing the base point conjugates $V_E$ by a unitary transport matrix. Hence $\|U_E-I\|$ is independent of these choices.
 
\begin{lemma}
	\label{n:lem:lipschitz-fixed}
	For every bounded simply connected Lipschitz domain and every $E>0$,
	\begin{equation}\label{n:eq:lipschitz-fixed}
		\dim\ker(V_E-I)
		\le\dim\ker(-\Delta_\Omega^N-E)<\infty.
	\end{equation}
	In particular, $V_E\ne I$.
\end{lemma}
\begin{proof}
	We first show  $\mathcal O_E$ is injective for a Lipschitz parametrization.  If $f=W_Ev$ and $f_0=0$, the first transport
	row and $|\gamma'|>0$ almost everywhere give $f_1=0$ almost everywhere.
	Absolute continuity and the successive component equations then give
	$f_n=0$ for every $n$, hence $v=0$.
	
	Now suppose $V_Ev=v$ and set $f=W_Ev$. Then $f$ is periodic and
	$f_0\in W^{1,\infty}(\mathbb T)$. Pairing $f$ with   
	the derivative sequence of a Herglotz wave and integrating the skew-adjoint
	transport identity over one period gives
	\[
	\int_0^{2\pi}\overline{f_0(\theta)}g_a(\theta)\,d\theta=0
	\qquad\text{for every Herglotz density }a.
	\]
	Equivalently, $\int_{\partial\Omega}\overline{f_0}\,\partial_\nu u_a\,ds=0$. 
	Expanding the Herglotz waves into plane waves, and then conjugating
	and reversing the direction, gives
	\[
	\int_{\partial\Omega}f_0(y)\,
	\partial_{\nu_y}e^{-ik\omega\cdot y}\,ds_y=0,
	\qquad \omega\in\mathbb S^1.
	\] 
	For $k=\sqrt E$, let $\Phi_k$ be the outgoing
	fundamental solution of $-\Delta-k^2$. The
	double-layer potential 
	\[
	(Hf_0)(x)=\int_{\partial\Omega}
	\partial_{\nu_y}\Phi_k(x-y)f_0(y)\,ds_y 
	\]
	has  large-distance expansion 
	\[
	(Hf_0)(r\omega)
	=c_k\frac{e^{ikr}}{\sqrt r}
	\int_{\partial\Omega}f_0(y)\,
	\partial_{\nu_y}e^{-ik\omega\cdot y}\,ds_y
	+O(r^{-3/2}),
	\]
	where $c_k\ne0$. 

Since $f_0\in W^{1,\infty}(\mathbb T)$ and
$\gamma$ is a rescaled arclength parametrization,
we have
$f_0\in H^{1/2}(\partial\Omega)$.
The standard mapping properties and jump relations
for the double-layer potential on Lipschitz
boundaries (see \cite[Theorem~6.11]{McLean})
therefore apply. In particular, the restrictions
of $Hf_0$ to the interior and exterior belong to
$H^1_{\mathrm{loc}}$ on the corresponding sides,
their Dirichlet traces belong to
$H^{1/2}(\partial\Omega)$, and their weak Neumann
traces belong to $H^{-1/2}(\partial\Omega)$.
Moreover, the jump relations, with the outward
normal of $\Omega$, are
\[
(Hf_0)_--(Hf_0)_+=-f_0
\quad\text{in }H^{1/2}(\partial\Omega),
\]
and
\[
\partial_\nu(Hf_0)_-
-\partial_\nu(Hf_0)_+=0
\quad\text{in }H^{-1/2}(\partial\Omega).
\]

Since the far-field coefficient of $Hf_0$
vanishes in every direction, Rellich's uniqueness
theorem for the exterior Helmholtz problem gives $
Hf_0=0$ in $\mathbb R^2\setminus\overline\Omega$. 
Here we use that the exterior of a simply connected domain
is connected and that the double-layer potential
satisfies the Sommerfeld radiation condition. 
Consequently, its exterior Dirichlet and weak
Neumann traces vanish. The jump relations then
give
\[
(Hf_0)_-=-f_0,
\qquad
\partial_\nu(Hf_0)_-=0.
\]
Thus $u:=-Hf_0|_\Omega$ 
belongs to $H^1(\Omega)$, satisfies $
(-\Delta-E)u=0$  in $\Omega$, 
and has boundary traces $\gamma_Du=f_0$, $\gamma_Nu=0$. 
In particular,
\[
u\in\ker(-\Delta_\Omega^N-E).
\]
Thus it is	a Neumann eigenfunction at energy $E$.
	
	Finally the map $v\mapsto-Hf_0|_\Omega$ is injective:
	if its value is zero, its Dirichlet trace gives
	$f_0=\mathcal O_Ev=0$, and the injectivity of
	$\mathcal O_E$ implies $v=0$. Since the Neumann
	eigenspace is finite-dimensional by the compact
	embedding $H^1(\Omega)\hookrightarrow L^2(\Omega)$,
	this proves \eqref{n:eq:lipschitz-fixed}.
	Since $\mathscr H$ is infinite-dimensional,
	$V_E$ cannot be the identity.
\end{proof}

The following lemma establishes norm continuity of the
monodromy under uniform convergence of boundary curves
with uniformly bounded lengths.

\begin{lemma}
	\label{n:lem:curve-continuity}
	Let $\gamma_n,\gamma:[0,2\pi]\to\mathbb C$ be closed Lipschitz
	curves based at zero, and let $U_\gamma(E)=V_\gamma(E)^*$ denote the
	adjoint monodromy of the transport along $\gamma$. Suppose that
	$\gamma_n\to\gamma$ uniformly,
	that $\sup_n\int_0^{2\pi}|\gamma_n'|<\infty$, and that
	$E_n\to E>0$. Then
	\begin{equation}\label{n:eq:curve-continuity}
		\|U_{\gamma_n}(E_n)-U_\gamma(E)\|\longrightarrow0.
	\end{equation}
\end{lemma}
\begin{proof}
	Write $\gamma_n=x_n+iy_n$, $\gamma=x+iy$, and
	$k_n=\sqrt{E_n}$, $k=\sqrt E$. Set
	\[
	G_x=-\frac i2(S_{\mathrm N}+S_{\mathrm N}^*),
	\qquad
	G_y=\frac12(S_{\mathrm N}^*-S_{\mathrm N}),
	\]
	and define
	\[
	C_n=k_n(x_n'G_x+y_n'G_y),
	\quad C=k(x'G_x+y'G_y),
	\]
	\[
	F_n=k(xG_x+yG_y)-k_n(x_nG_x+y_nG_y).
	\]
	Then $F_n'=C-C_n$ almost everywhere,
	$F_n(0)=F_n(2\pi)=0$, and $\|F_n\|_{L^\infty}\to0$.
	Let $W_n'=C_nW_n$ and $W'=CW$, with $W_n(0)=W(0)=I$.
	Since the coefficients are integrable and skew-adjoint, both propagators
	are absolutely continuous and unitary. Set
$V_n=W_n(2\pi)$ and $V=W(2\pi)$.
Differentiating $W_n^*W$ gives
	\[
	V_n^*V-I=\int_0^{2\pi}W_n^*F_n'W\,d\theta.
	\]
	Since the operator-valued functions are absolutely continuous, integration by parts yields
	\[
	V_n^*V-I
	=\int_0^{2\pi}W_n^*(C_nF_n-F_nC)W\,d\theta.
	\]
	Consequently,
	\[
	\|V_n^*V-I\|
	\le\|F_n\|_{L^\infty}
	\int_0^{2\pi}(\|C_n\|+\|C\|)\,d\theta\longrightarrow0,
	\]
	because the total variations of the curves are uniformly bounded
	and $k_n$ remains bounded. Since
	$\|V_n^*V-I\|=\|V_n-V\|=\|U_{\gamma_n}(E_n)-U_\gamma(E)\|$,
	this proves \eqref{n:eq:curve-continuity}. 
\end{proof}

\begin{proof}[Proof of Theorem~\ref{n:thm:main}]
	\emph{\bf Smooth case.} 	
	By Remark~\ref{n:rem:four-inputs}, all hypotheses of
	Proposition~\ref{n:prop:abstract-count} have been
	verified, with $a=|\Omega|/2$ and
	$m(\mu)=\dim\ker(-\Delta_\Omega^N-\mu)$. 
	Since the zero Neumann eigenvalue is simple,
	the abstract counting function equals $N_N^{<}(E)$.
	Thus \eqref{n:eq:intro-quantitative} follows.
	Taking $E=\mu_j$ and using
	$N_N^{<}(\mu_j)\le j$, we obtain
	\begin{equation}\label{n:eq:quantitative-eigen}
		|\Omega|\mu_j(\Omega)
		+2\|U_{\mu_j(\Omega)}-I\|
		\le 4\pi j,\qquad j\ge1.
	\end{equation}
	By Lemma~\ref{n:lem:Cauchy}(2),
	$U_E\ne I$ for every $E>0$.
	Hence the inequality is strict for
	smooth domains.
	
		\medskip
	\noindent\emph{\bf Lipschitz case.}
	Let $\Omega\subset \mathbb R^2$ be a bounded simply connected
	Lipschitz domain. Choose a sequence
	$\varepsilon_n>0$ with $\varepsilon_n\downarrow0$. By Ball--Zarnescu
	\cite[Theorem~5.1 and Remark~5.3]{BZ},
	there exist smooth simply connected domains
	$\Omega_n$  and orientation-preserving uniformly bi-Lipschitz
	maps $f_n:\overline\Omega\longrightarrow
	\overline{\Omega_n}$
	such that $f_n\to\operatorname{id}$
	uniformly and $f_n=\operatorname{id}$
	outside a  boundary collar whose width tends to zero.
	
 	We first show that
	$\mu_j(\Omega_n)\to\mu_j(\Omega)$.
	Define 
	\[
	\rho_n=|\det Df_n|,\qquad
	A_n=\rho_n
	Df_n^{-1}Df_n^{-T}.
	\]
	The uniform bi-Lipschitz bounds give uniform ellipticity  and uniform $L^\infty$ bounds.  Because $f_n$ is the identity outside a shrinking boundary collar, every fixed compact subset of $\Omega$ is eventually fixed pointwise.  Thus $A_n\to I$ and $\rho_n\to1$ almost everywhere in $\Omega$, with uniform $L^\infty$ bounds. For $u\in H^1(\Omega)$, consider the pulled-back
	Neumann forms
	\[
	q_n[u]
	=\int_\Omega A_n\nabla u\cdot
	\overline{\nabla u},
	\qquad
	m_n[u]
	=\int_\Omega\rho_n|u|^2.
	\]
	Dominated convergence and the min--max
	principle therefore give
	\[
\limsup_{n\to\infty}\mu_j(\Omega_n)\le \mu_j(\Omega).
	\]

		For the reverse inequality, choose a subsequence,
		still denoted by $n$, such that
		\[
		\mu_j(\Omega_n)\longrightarrow
		L:=\liminf_{n\to\infty}\mu_j(\Omega_n).
		\]
		For each $n$, choose orthonormal Neumann
		eigenfunctions $u_{0,n},\ldots,u_{j,n}$ 
		on $\Omega_n$, corresponding to the first
		$j+1$ eigenvalues. Let $\widetilde u_{\ell,n}
		:=u_{\ell,n}\circ f_n$ ($0\le\ell\le j$) be their pull-back to $\Omega$. 		The change-of-variables formula gives the
		weighted orthonormality relations
		\begin{equation}\label{n:eq:lipschitz-weighted-orth}
			\int_\Omega
			\rho_n\widetilde u_{\ell,n}
			\overline{\widetilde u_{r,n}}
			=\delta_{\ell r}.
		\end{equation}
		Moreover, $
		q_n[\widetilde u_{\ell,n}]
		=\mu_\ell(\Omega_n)
		\le\mu_j(\Omega_n)$. 
		Uniform ellipticity and boundedness of
		$\mu_j(\Omega_n)$ imply uniform $H^1(\Omega)$
		bounds. Passing to a further subsequence one gets 
		\[
		\widetilde u_{\ell,n}\rightharpoonup u_\ell
		\quad\text{in }H^1(\Omega),
		\qquad
		\widetilde u_{\ell,n}\longrightarrow u_\ell
		\quad\text{in }L^2(\Omega).
		\]
		 Pass to the limit in
		 \eqref{n:eq:lipschitz-weighted-orth} one gets $\int_\Omega u_\ell\overline{u_r}
		 =\delta_{\ell r}$. 
		 Thus $u_0,\ldots,u_j$ are orthonormal and,
		 in particular, linearly independent.
		 
		 For arbitrary coefficients
		 $a_0,\ldots,a_j\in\mathbb C$, put $
		 \widetilde u_n^a
		 =\sum_{\ell=0}^j a_\ell\widetilde u_{\ell,n}$ and 
		 $u^a=\sum_{\ell=0}^j a_\ell u_\ell$. 
		 The eigenfunction expansion gives
		 \[
		 \begin{aligned}
		 	q_n[\widetilde u_n^a]
		 	=\sum_{\ell=0}^j
		 	\mu_\ell(\Omega_n)|a_\ell|^2
		 	\le\mu_j(\Omega_n)
		 	\sum_{\ell=0}^j|a_\ell|^2.
		 \end{aligned}
		 \]
		 Now fix a compact subset $K\Subset\Omega$.
		 For all sufficiently large $n$, $f_n$ is the
		 identity on a neighborhood of $K$, so
		 $A_n=I$ there. Weak lower semicontinuity gives
		 \[
		 \begin{aligned}
		 	\int_K|\nabla u^a|^2
		 	\le\liminf_{n\to\infty}
		 	\int_K|\nabla\widetilde u_n^a|^2
		 	\le\liminf_{n\to\infty}
		 	q_n[\widetilde u_n^a]
		 	\le L\sum_{\ell=0}^j|a_\ell|^2.
		 \end{aligned}
		 \]
		 Exhausting $\Omega$ by compact subsets yields
		 \[
		 \int_\Omega|\nabla u^a|^2
		 \le L\sum_{\ell=0}^j|a_\ell|^2
		 =L\|u^a\|_{L^2(\Omega)}^2.
		 \]
		 The min--max principle applied to the
		 $(j+1)$-dimensional space
		 $\operatorname{span}\{u_0,\ldots,u_j\}$
		 therefore gives
		 \[
		 \mu_j(\Omega)\le L.
		 \]
		 Combining the two inequalities, we obtain
		 \[
		 \mu_j(\Omega_n)\longrightarrow\mu_j(\Omega).
		 \]
		 Also, by dominated convergence, $|\Omega_n|
		 =\int_\Omega\rho_n
		 \longrightarrow|\Omega|$.

	It remains to pass the monodromy term to the limit.
	Let $\gamma$ be a positively oriented rescaled
	arclength parametrization of $\partial\Omega$,
	based at zero, and define
	\[
	\gamma_n(\theta)
	=f_n(\gamma(\theta))-f_n(\gamma(0)).
	\]
	These are positively oriented parametrizations
	of translated copies of $\partial\Omega_n$,
	based at zero. Moreover,
	\[
	\|\gamma_n-\gamma\|_{L^\infty}\longrightarrow0,
	\qquad
	\sup_n\int_0^{2\pi}|\gamma_n'(\theta)|\,d\theta
	<\infty.
	\]
	
	Notice that the transport coefficient depends only on the
	derivative of the curve, so translation does not
	change the propagator. If
	$\widetilde\gamma=\gamma\circ\psi$, where
	$\psi$ is an increasing bi-Lipschitz
	reparametrization fixing the endpoints, then
	the transport equation and uniqueness give $
	W_{\widetilde\gamma}(\theta)
	=W_\gamma(\psi(\theta))$. 
	Thus the terminal monodromy is unchanged.
	Consequently, the monodromy associated with
	$\gamma_n$ is the one used for $\Omega_n$,
	up to the allowed unitary change of boundary
	base point.
	
	Applying Lemma~\ref{n:lem:curve-continuity}, we obtain
	\[
	U_{\gamma_n}(\mu_j(\Omega_n))
	\longrightarrow
	U_\gamma(\mu_j(\Omega))
	\quad\text{in operator norm}.
	\]
	Passing the smooth-domain estimate
	\eqref{n:eq:quantitative-eigen} to the limit
	gives
	\begin{equation}\label{n:eq:lipschitz-remainder}
		|\Omega|\mu_j(\Omega)
		+2\|U_\gamma(\mu_j(\Omega))-I\|
		\le4\pi j,\qquad j\ge1.
	\end{equation}
	By Lemma~\ref{n:lem:lipschitz-fixed},
	the norm term is strictly positive. Therefore
	\[
	|\Omega|\mu_j(\Omega)<4\pi j,
	\qquad j\ge1.
	\]
	This proves \eqref{n:eq:main}.
	
	Finally, if $m=N_N^{<}(E)$, then
	$m\ge1$ and $E\le\mu_m(\Omega)$, whence
	\[
	E\le\mu_m(\Omega)
	<\frac{4\pi m}{|\Omega|}.
	\]
	This proves \eqref{n:eq:polya} and completes
	the proof.
\end{proof}

\appendix
\section{Generalized Helmholtz traces}
\label{n:app:traces}

The exact-kernel argument starts with an $L^2$ distributional solution
whose boundary value is known only in $H^1$. The following lemma gives
the regularity upgrade and the boundary identities needed to reconstruct
its complex derivatives.

\begin{lemma}\label{n:lem:generalized-traces}
	Let $\Omega$ have smooth boundary and fix $E>0$.
	Suppose $w\in L^2(\Omega)$ satisfies
	$(-\Delta-E)w=0$ distributionally, with
	generalized Dirichlet trace $
	h=(\gamma_Dw)\circ\gamma\in H^1(\mathbb T)$. 
	Then: 
	\begin{enumerate}[(1)]
		\item $w\in H^{3/2}(\Omega)$, and its
		parametrized Neumann datum $g=|\gamma'|(\gamma_Nw)\circ\gamma$
		belongs to $L^2(\mathbb T)$.
		
		\item The following Cauchy estimate holds:
		\begin{equation}\label{n:eq:app-cauchy-estimate}
			\|w\|_{H^{3/2}(\Omega)}
			\le C_{\Omega,E,\gamma}
			\bigl(
			\|h\|_{H^1(\mathbb T)}
			+\|g\|_{L^2(\mathbb T)}
			\bigr).
		\end{equation}
		
		\item The generalized Dirichlet traces of
		$\partial w$ and $\bar\partial w$
		have $L^2$ representatives satisfying
		\begin{equation}\label{n:eq:generalized-identities}
			\begin{aligned}
				(\gamma_D(\partial w))\circ\gamma
				=\frac{h'+ig}{2\gamma'},\qquad 
				(\gamma_D(\bar\partial w))\circ\gamma
                =\frac{h'-ig}{2\overline{\gamma'}}.
			\end{aligned}
		\end{equation}
	\end{enumerate}
\end{lemma}

\begin{proof}
	(1)  On the maximal Laplacian domain
    $\{w\in L^2(\Omega):\Delta w\in L^2(\Omega)\}$, the generalized Dirichlet trace is defined by
    transposition through Green's identity. Its continuity, the trace
    theorem, and the elliptic regularity results used below are standard;
    see \cite{LM} and \cite[\S3.8 and Chapter~4]{McLean}.
    Let $w_b$ be the harmonic extension of the boundary value $h$.
    Dirichlet regularity gives
    \[
    \|w_b\|_{H^{3/2}(\Omega)}
    \le C_{\Omega,\gamma}\|h\|_{H^1(\mathbb T)}.
    \]
    Then $v=w-w_b$ has zero generalized Dirichlet trace and satisfies 
    $-\Delta v=Ew\in L^2(\Omega)$. The standard transposition theorem
    for the zero-Dirichlet problem implies that $v$ is the unique
    $H^2(\Omega)\cap H_0^1(\Omega)$ solution of
    $-\Delta v=Ew$. In particular,
    \[
    \|v\|_{H^2(\Omega)}\le C_{\Omega}E\|w\|_{L^2(\Omega)}.
    \]
    It follows that
	\begin{equation}\label{n:eq:app-preliminary-estimate}
		\|w\|_{H^{3/2}(\Omega)}
		\le C_{\Omega,E,\gamma}
		\bigl(\|h\|_{H^1(\mathbb T)}+\|w\|_{L^2(\Omega)}\bigr).
	\end{equation}
	Moreover, the weak normal derivative belongs to $L^2(\partial\Omega)$:
	the harmonic Dirichlet-to-Neumann map sends $H^1(\partial\Omega)$
	continuously to $L^2(\partial\Omega)$~\cite[Chapter~8]{McLean}, and $v\in H^2$ has normal
	trace in $H^{1/2}(\partial\Omega)$. Thus the parametrized datum $g$
	is well-defined in $L^2(\mathbb T)$.
	
	(2) We prove by contradiction. If
	\eqref{n:eq:app-cauchy-estimate} failed, homogeneity would give
	solutions $w_n$ such that
	\[
	\|w_n\|_{H^{3/2}(\Omega)}=1,
	\qquad
	\|h_n\|_{H^1(\mathbb T)}+\|g_n\|_{L^2(\mathbb T)}\to0.
	\]	
The preliminary estimate
\eqref{n:eq:app-preliminary-estimate}
implies that $\|w_n\|_{L^2}$ is bounded
away from zero. After passing to a subsequence,
	\[
	w_n\rightharpoonup w\quad\text{in }H^{3/2}(\Omega),
	\qquad
	w_n\to w\quad\text{in }L^2(\Omega),
	\]
	where $w\ne0$ and $(-\Delta-E)w=0$. Continuity of the Dirichlet
	trace gives $\gamma_Dw=0$.
    To identify the limiting Neumann trace, write
    $w_n=w_{b,n}+v_n$ as above. Since $h_n\to0$ in $H^1(\partial\Omega)$,
    continuity of the harmonic Dirichlet-to-Neumann map
    $H^1(\partial\Omega)\to L^2(\partial\Omega)$ \cite[Chapter~8]{McLean} gives
    $\partial_\nu w_{b,n}\to0$ in $L^2$. Moreover,
    $v_n$ is the zero-Dirichlet solution of $-\Delta v_n=Ew_n$;
    the bounded solution operator $L^2(\Omega)\to H^2(\Omega)\cap H_0^1(\Omega)$
    and $w_n\to w$ in $L^2$ imply $v_n\to v$ in $H^2$, where
    $-\Delta v=Ew$. Thus $\partial_\nu v_n\to\partial_\nu v$ in
    $H^{1/2}(\partial\Omega)\hookrightarrow L^2(\partial\Omega)$.
    Since $g_n\to0$, the weak Neumann trace of $w=v$ vanishes.
	Thus $w$ has zero Dirichlet and Neumann data. Boundary Cauchy
	uniqueness for the Helmholtz equation gives $w=0$, a contradiction.
	This proves \eqref{n:eq:app-cauchy-estimate}.

   (3) Finally, write $w=w_b+v$ as above. Since $v\in H^2(\Omega)$,
    its first derivatives have $H^{1/2}$ boundary traces. For the harmonic
    extension $w_b$, the tangential derivative is $h'\in L^2$ and its
    normal derivative belongs to $L^2$ by boundedness of the harmonic
    Dirichlet-to-Neumann map $H^1(\partial\Omega)\to L^2(\partial\Omega)$ \cite[Chapter~8]{McLean}.
    Thus both first derivatives of $w$ have $L^2$ boundary traces.
    The classical tangential and normal identities, first for smooth data
    and then by approximation, give
    \[
    \begin{aligned}
    \frac{d}{d\theta}(w\circ\gamma)
    &=\gamma'\partial w\circ\gamma
    +\overline{\gamma'}\bar\partial w\circ\gamma,\\
    |\gamma'|\partial_\nu w\circ\gamma
    &=-i\gamma'\partial w\circ\gamma
    +i\overline{\gamma'}\bar\partial w\circ\gamma.
    \end{aligned}
    \]
    These identities yield \eqref{n:eq:generalized-identities}. 
\end{proof}

\section{Sobolev regularity of piecewise smooth periodic kernels}
\label{n:app:periodic}

\begin{lemma}\label{n:app:seam}
	Let $K$ be continuous and periodic on
	$[0,2\pi]^2$, and suppose that its
	restrictions to the two triangles
$\overline{T_+}=\{(\theta,s):\theta\ge s\}$ and
$\overline{T_-}=\{(\theta,s):\theta\le s\}$
	extend as $C^2$ functions to their
	closures. Then $K\in H^{5/4}(\mathbb T^2)$, and 
	\[
	\|K\|_{H^{5/4}(\mathbb T^2)}
	\le C\left(
	\|K\|_{C^2(\overline{T_+})}
	+\|K\|_{C^2(\overline{T_-})}
	\right).
	\]
\end{lemma}

\begin{proof} 	
	Since $K$ is continuous across the diagonal and
	across the periodically identified boundary segments, the jump terms 
	in the distributional differentiation vanish.
	Thus the distributional first derivatives of $K$
	coincide with its piecewise classical derivatives.
	These derivatives are therefore piecewise bounded and Lipschitz. A bounded piecewise-Lipschitz function on $\mathbb T^2$ belongs to $H^\delta$ for every $\delta<1/2$: away from the interfaces this follows from the Lipschitz bound; near an interface, flattening the interface reduces the estimate to 
	\[
	C\int_0^1 r^{-2\delta}\,dr<\infty
	\qquad(\delta<1/2).
	\]
	The finitely many intersection points are handled in the same way. Taking $\delta=1/4$ proves the lemma.
\end{proof}

For the kernel $r_E$ in \eqref{n:eq:regular-kernel}, the diagonal identities
\[
w_E(s,s)=1,\qquad
\partial_\theta w_E(\theta,s)|_{\theta=s}
=\partial_s w_E(\theta,s)|_{\theta=s}=0
\]
show that the factor
$\operatorname{sgn}(\theta-s)(w_E(\theta,s)-1)$ is continuously
differentiable across the diagonal. To check the periodic seams, put
\[
\beta_E(s)=\langle W_E(s)s_E,e_0\rangle-2,
\qquad s_E=(I+V_E^*)e_0.
\]
The jumps, from $\theta=0$ to $\theta=2\pi$, of the three summands
in \eqref{n:eq:regular-kernel} are respectively
\[
i\overline{\beta_E(s)},\qquad 2i,\qquad
-i\bigl(\overline{\beta_E(s)}+2\bigr),
\]
and therefore cancel. The jumps on the other pair of edges cancel by
Hermitian symmetry of the kernel. Thus $r_E$ is continuous and periodic;
on each of the two closed triangles it has a $C^2$ extension.
Lemma~\ref{n:app:seam} applies and gives
$r_E\in H^{5/4}(\mathbb T^2)$. These estimates are locally uniform
and norm-continuous in $E$, since the piecewise $C^2$ norms of the
kernel depend continuously on $E$.

\section{The low-energy positive Fourier block}
\label{n:app:small}

Fix a bounded smooth simply connected domain and its conformal
boundary parametrization. Let $\mathcal C_E^{\mathrm{sc}}$ be
the Schur complement in \eqref{n:eq:small-Schur}.  

\begin{lemma}
	\label{n:lem:positive-small}
	There exist $E_0>0$ and $C>0$, depending only on the fixed domain and boundary parametrization, such that for $0<E<E_0$ there is a bounded
	self-adjoint operator $\mathcal E_E^+$ such that
	\[
	\langle\mathcal C_E^{\mathrm{sc}}g,g\rangle
	=
	\langle(4I+\mathcal E_E^+)D_+^{-1/2}g,D_+^{-1/2}g\rangle,
	\qquad g\in\mathcal H_+,
	\]
	with $\|\mathcal E_E^+\|\le CE$.
\end{lemma}

\begin{proof}
	We first establish the low-energy estimate for the
	Neumann-to-Dirichlet map. Let
	$g\in H^{-1/2}(\mathbb T)$ have zero mean, and let $u_0$
	be the harmonic Neumann solution with datum $g$,
	normalized by $\int_\Omega u_0=0$. For sufficiently small $E>0$, let $u_E$ be the solution of
	\[
	(-\Delta-E)u_E=0\quad\text{in }\Omega,
	\qquad
	|\gamma'|\partial_\nu u_E\circ\gamma=g.
	\]
	Integrating the equation over $\Omega$ and using the
	zero-mean condition on $g$,   $u_E$ also has zero mean.
	
	Let $A_N$ denote the Neumann Laplacian, restricted
	when necessary to the orthogonal complement of constants.
	Then $u_E-u_0$ has homogeneous Neumann data and
	satisfies $
	(A_N-E)(u_E-u_0)=Eu_0$. 
	Consequently,
	\[
	u_E-u_0
	=E(A_N|_{\mathbf1^\perp}-E)^{-1}u_0.
	\]
	The spectral gap on $\mathbf1^\perp$, the Neumann elliptic
	estimate, and the boundedness of the harmonic Neumann
	solution operator give
	\[
	\begin{aligned}
		\|u_E-u_0\|_{H^2(\Omega)}
		\le CE\|u_0\|_{L^2(\Omega)} 
		\le CE\|g\|_{H^{-1/2}(\mathbb T)}.
	\end{aligned}
	\]
	Taking boundary traces yields
	\[
	\|(\mathcal N(E)-\mathcal N_{\rm harm})g\|_{H^{3/2}(\mathbb T)}
	\le CE\|g\|_{H^{-1/2}(\mathbb T)},
	\]
	where $\mathcal N_{\rm harm}$ is the harmonic
	Neumann-to-Dirichlet map on mean-zero data.
	
	In particular, for a finite positive Fourier sum
	$f\in\mathcal H_+$,  the function  $D_+^{1/2}f$ has zero mean and $ 
	\|D_+^{1/2}f\|_{H^{-1/2}(\mathbb T)}
	\le C\|f\|_{L^2(\mathbb T)}$. 
    Together with $\|D_+^{1/2}\Pi_+v\|_{L^2(\mathbb T)}
	\le C\|v\|_{H^{3/2}(\mathbb T)} 
	$
	we obtain 
	\[
	\left\|
	D_+^{1/2}\Pi_+
	(\mathcal N(E)-\mathcal N_{\rm harm})
	\Pi_+D_+^{1/2}
	\right\|\le CE.
	\]
	By density of finite positive Fourier sums, this estimate
	extends to all of $\mathcal H_+$.

	We next establish the low-energy estimates for the
	rank-one Schur term. By  \eqref{eq:low-energy-aE},
	\[
	a_E=-2E|\Omega|+o(E).
	\]
	In particular, there exists $c>0$ such that $|a_E|\geq cE$ for all sufficiently small $E>0$.
	Recall from Appendix~\ref{n:app:periodic} that $
	\beta_E(\theta)
	=\langle W_E(\theta)s_E,e_0\rangle-2.$ 
	We claim that
	\begin{equation}\label{n:eq:betaEC1}
	\|\beta_E\|_{C^1([0,2\pi])}\leq CE.
	\end{equation}
	To see this, write
	\[
	C_\theta=\sqrt E\,A_\theta,
	\qquad
	A_\theta=x'(\theta)G_x+y'(\theta)G_y,
	\qquad
	\Xi(\theta)=\int_0^\theta A_\tau\,d\tau.
	\]
	Since $G_xe_0$ and $G_ye_0$ are orthogonal to $e_0$, we have $\langle A_\theta e_0,e_0\rangle=\langle\Xi(\theta)e_0,e_0\rangle=0$.
	By the Picard series for the propagator
	$W_E$, established in the proof of
	Proposition~\ref{n:prop:energy}, and its
	differentiated form, we have uniformly on $[0,2\pi]$, 
	\[
	W_E(\theta)
	=I+\sqrt E\,\Xi(\theta)+O_{C^1_\theta}(E).
	\]
	Since $V_E=W_E(2\pi)$ and
	$V_E^*=W_E(2\pi)^*$, we obtain
	\[
	s_E
	=2e_0-\sqrt E\,\Xi(2\pi)e_0+O(E).
	\]
	Consequently,
	\[
	W_E(\theta)s_E
	=
	2e_0+\sqrt E
	\bigl(2\Xi(\theta)-\Xi(2\pi)\bigr)e_0
	+O_{C^1_\theta}(E).
	\]
	Taking the $e_0$-component  
	shows $\beta_E(\theta)=O(E)$ 	uniformly. Furthermore,
	\[
	\begin{aligned}
		\beta_E'(\theta)
		=\sqrt E\,
		\langle A_\theta W_E(\theta)s_E,e_0\rangle =\sqrt E\,
		\langle A_\theta
		(W_E(\theta)s_E-2e_0),e_0\rangle
		=O(E).
	\end{aligned}
	\]
	This gives the asserted $C^1$ estimate \eqref{n:eq:betaEC1}.

	We now derive the exact positive Fourier compression
	of the Schur complement. By definition,
	\[
	\mathcal C_E^{\mathrm{sc}}
	=
	2\mathcal N(E)
	+i(\mathcal T_E-\mathcal T_E^*)
	-a_E^{-1}b_E\langle\,\cdot\,,b_E\rangle.
	\] 	
	Put $
	w_E(\theta,s)
	=\langle W_E(\theta)W_E(s)^*e_0,e_0\rangle.$ 
	The integral kernel of
	$i(\mathcal T_E-\mathcal T_E^*)$ is $
	i\operatorname{sgn}(\theta-s)w_E(\theta,s)$. 
	On the other hand, the Fourier series of $2D^{-1}$,
	with $D^{-1}$ equal to zero on constants, gives
	\[
	2D^{-1}(\theta,s)
	=
	i\operatorname{sgn}(\theta-s)
	-\frac{i}{\pi}(\theta-s),
	\qquad -2\pi<\theta-s<2\pi.
	\]
	Therefore
	\[
	\begin{aligned}
		i\operatorname{sgn}(\theta-s)w_E(\theta,s)
		=2D^{-1}(\theta,s)
		+i\operatorname{sgn}(\theta-s)
		(w_E(\theta,s)-1)
		+\frac{i}{\pi}(\theta-s).
	\end{aligned}
	\]
	The last term vanishes after compression to positive
	Fourier modes since $\Pi_+(\theta-s)\Pi_+=0$. 
	
	Define the integral kernel
	\[
	K_E^{\mathrm{sc}}(\theta,s)
	=
	i\operatorname{sgn}(\theta-s)
	(w_E(\theta,s)-1)
	-\frac{\beta_E(\theta)\overline{\beta_E(s)}}{a_E},
	\]
	and also write $K_E^{\mathrm{sc}}$ for the corresponding
	integral operator. The preceding calculations give the
	following exact operator identity on $\mathcal H_+$:
	\begin{equation}\label{eq:n:exactoperatoridentity} 
		\begin{aligned}
			\Pi_+\mathcal C_E^{\mathrm{sc}}\Pi_+
			=2\Pi_+\mathcal N(E)\Pi_+
			+2D_+^{-1}
			+\Pi_+K_E^{\mathrm{sc}}\Pi_+.
		\end{aligned} 
	\end{equation}
	
	We next prove that $K_E^{\mathrm{sc}}$ is a periodic
	$H^1(\mathbb T^2)$ kernel with norm $O(E)$.
	The Picard series gives
	\[
	W_E(\theta)W_E(s)^*
	=
	I+\sqrt E\bigl(\Xi(\theta)-\Xi(s)\bigr)
	+O_{C^1_{\theta,s}}(E).
	\]
	Taking the $e_0$-matrix coefficient and using $
	\langle A_\tau e_0,e_0\rangle=0$ 
	shows that
	\[
	\|w_E-1\|_{C^1([0,2\pi]^2)}\le CE.
	\]
	Moreover, unitarity and the vanishing diagonal
	matrix coefficient give
	\[
	w_E(s,s)=1,\qquad
	\partial_\theta w_E(\theta,s)|_{\theta=s}
	=\partial_s w_E(\theta,s)|_{\theta=s}=0.
	\]
	Thus $w_E-1$ and its first derivatives vanish
	along the diagonal. It follows that the function 
	\[
	r_E^0(\theta,s) =i\operatorname{sgn}(\theta-s)(w_E(\theta,s)-1)
	\]
	extends to a $C^1$ function across the diagonal,
	with piecewise $C^1$ norm bounded by $CE$.
	
	We now check the periodicity. Since
	$W_E(0)=I$ and $W_E(2\pi)=V_E$, we have
	\[
	\begin{aligned}
		w_E(2\pi,s)+w_E(0,s)
		=\langle (V_E+I)W_E(s)^*e_0,e_0\rangle
		=\overline{\langle W_E(s)s_E,e_0\rangle}
		=\overline{b_E(s)}.
	\end{aligned}
	\]
	Consequently, the difference between the boundary values of the
first term at $\theta=2\pi$ and $\theta=0$ is
\[
r_E^0(2\pi,s)-r_E^0(0,s)
=i\overline{\beta_E(s)}.
\]

For the rank-one term, the endpoint identities give
\[
\begin{aligned}
	\beta_E(2\pi)-\beta_E(0)
	=\langle (V_E-I)s_E,e_0\rangle
	=\langle s_E,(V_E^*-I)e_0\rangle
	=\langle s_E,c_E\rangle
	=ia_E.
\end{aligned}
\]
Here the last equality follows from
$\mathcal O_E^*q_E=ic_E$ and
$a_E=\langle b_E,q_E\rangle$.
Consequently, the difference between the boundary
values of the rank-one term is
\[
-\frac{(\beta_E(2\pi)-\beta_E(0))
	\overline{\beta_E(s)}}{a_E}
=-i\overline{\beta_E(s)}.
\]
The two differences cancel, so the boundary values
of $K_E^{\mathrm{sc}}$ at $\theta=0$ and
$\theta=2\pi$ agree. The corresponding equality
at $s=0$ and $s=2\pi$ follows from the Hermitian
symmetry of the kernel.

We have therefore shown that
$K_E^{\mathrm{sc}}$ extends periodically to
$\mathbb T^2$ and is piecewise $C^1$, with matching
values across the diagonal and along the opposite
boundary pairs. Since $
	\|\beta_E\|_{C^1}\le CE,
	  |a_E|\ge cE$, 
	the rank-one kernel satisfies
	\[
	\left\|
	\frac{\beta_E(\theta)\overline{\beta_E(s)}}{a_E}
	\right\|_{C^1([0,2\pi]^2)}
	\le CE.
	\]
	Together with the estimate for $w_E-1$, this yields 
	\[
		\|K_E^{\mathrm{sc}}\|_{H^1(\mathbb T^2)}
		\le CE. 
	\]
	
	Next let $(K_E^{\mathrm{sc}})_{mn}
	=
	\langle K_E^{\mathrm{sc}}\varphi_n,\varphi_m
	\rangle_{L^2(\mathbb T)}$ 
	denote the Fourier matrix coefficients of the
	integral operator. Parseval's identity gives
	\[
	\begin{aligned}
		\|D_+^{1/2}\Pi_+K_E^{\mathrm{sc}}
		\Pi_+D_+^{1/2}\|_{\mathcal S_2}^2
		\!=\!\!\!
		\sum_{m,n>0}\!\!mn
		|(K_E^{\mathrm{sc}})_{mn}|^2
		\!\le\!
		\frac12\!\!\sum_{m,n>0}\!\!(m^2\!+\!n^2)
		|(K_E^{\mathrm{sc}})_{mn}|^2
		\!\le\!
		C\|K_E^{\mathrm{sc}}\|_{\dot H^1(\mathbb T^2)}^2
		\!\le\! CE^2.
	\end{aligned}
	\]
	Consequently,
	\[
	\|D_+^{1/2}\Pi_+K_E^{\mathrm{sc}}
	\Pi_+D_+^{1/2}\|\le CE.
	\]
	
	We now combine the two estimates. On positive Fourier
	modes, the harmonic Neumann-to-Dirichlet map is
	$D_+^{-1}$. Hence $
	2\Pi_+\mathcal N_{\rm harm}\Pi_+
	=2D_+^{-1}$. 
	Define
	\[
	\begin{aligned}
		\mathcal E_E^+
		= D_+^{1/2}\Pi_+
		\bigl[
		2(\mathcal N(E)-\mathcal N_{\rm harm})
		+K_E^{\mathrm{sc}}
		\bigr] \cdot\Pi_+D_+^{1/2},
	\end{aligned}
	\]
	where $K_E^{\mathrm{sc}}$ denotes its integral operator.
	The resolvent estimate and the preceding
	Hilbert--Schmidt estimate show that
	\[
	\|\mathcal E_E^+\|\le CE.
	\]
	Moreover, $\mathcal E_E^+$ is self-adjoint, since
	both $\mathcal N(E)-\mathcal N_{\rm harm}$ and
	$K_E^{\mathrm{sc}}$ are self-adjoint.
	
	Finally, using the exact positive-block identity \eqref{eq:n:exactoperatoridentity} 
	we obtain, for every $g\in\mathcal H_+$,
	\[
	\begin{aligned}
		\langle\mathcal C_E^{\mathrm{sc}}g,g\rangle
		=4\langle D_+^{-1}g,g\rangle
		+
		\left\langle
		\bigl[
		2(\mathcal N(E)-\mathcal N_{\rm harm})
		+K_E^{\mathrm{sc}}
		\bigr]g,g
		\right\rangle
		=\langle(4I+\mathcal E_E^+)D_+^{-1/2}g,D_+^{-1/2}g\rangle.
	\end{aligned}
	\]
	This proves the lemma.
\end{proof}

\end{document}